\documentclass[11pt,a4paper]{article}
\usepackage[T1]{fontenc}
\usepackage[margin=28mm]{geometry}
\usepackage{lmodern}
\usepackage{amsmath,amssymb,amsthm,mathtools,mathrsfs}
\usepackage{enumitem}
\usepackage{microtype}
\usepackage{indentfirst}

\usepackage{color}
\definecolor{linkink}{rgb}{0.06,0.21,0.42}
\definecolor{citeink}{rgb}{0,0.35,0.33}
\usepackage[colorlinks=true,linkcolor=linkink,citecolor=citeink,urlcolor=linkink]{hyperref}
\numberwithin{equation}{section}
\newtheorem{theorem}{Theorem}[section]
\newtheorem{lemma}[theorem]{Lemma}
\newtheorem{proposition}[theorem]{Proposition}

\theoremstyle{definition}

\newtheorem{remark}[theorem]{Remark}
\DeclareMathOperator{\supp}{supp}

\DeclareMathOperator{\Var}{Var}

\newcommand{\E}{\mathbb E}
\newcommand{\R}{\mathbb R}
\newcommand{\Z}{\mathbb Z}

\newcommand{\one}{\mathbf1}
\hypersetup{pdftitle={Critical stochastic heat flow for planar directed polymers with non-summable spatial correlations}}
\title{Critical stochastic heat flow for planar directed polymers with non-summable spatial correlations}
\hypersetup{pdfauthor={Junjie Cao, Guanglin Rang, Jiang-Lun Wu}}
\author{%
  \textnormal{Junjie Cao}%
  \thanks{Junjie Cao: Department of Mathematical Sciences, Beijing Normal-Hong Kong Baptist University, \texttt{caojunjie@bnbu.edu.cn}}%
  \and
  \textnormal{Guanglin Rang}%
  \thanks{Guanglin Rang: School of Mathematics and Statistics, Wuhan University, \texttt{glrang.math@whu.edu.cn}}%
  \and
  \textnormal{Jiang-Lun Wu}%
  \thanks{Jiang-Lun Wu: Department of Mathematical Sciences, Beijing Normal-Hong Kong Baptist University, \texttt{jianglunwu@bnbu.edu.cn}}%
}
\date{}
\ifdefined\XeTeXversion
  \DeclareFontShape{T1}{lmr}{m}{it}{<->ec-lmri10}{}
\DeclareMathSizes{9}{8}{6}{5}
\fi
\begin{document}
\begingroup
\makeatletter \let\papertitle\@title \renewcommand{\@title}{\vspace{-1.4em}\papertitle}
\renewcommand{\@fnsymbol}[1]{\ensuremath{\ifcase#1\or *\or \dagger\or \ddagger\else\@ctrerr\fi}}
\makeatother
\maketitle\vspace{-1.4em}
\endgroup
\begin{abstract}
We study planar directed polymers in a Gaussian environment with
independent time layers and nonnegative spatial covariance
$h(x)=|x|^{-2}(\log |x|)^a(1+o(1))$ as~\mbox{$|x|\to\infty$}, where~\mbox{$a>-1$}.
For $q>0$, we choose the inverse temperature $\beta_N(q)$ so that
the second moment of the normalized point-to-plane partition function
has exponential growth rate $q/N$.
We prove that the diffusively rescaled point-to-point kernels converge
in law to the standard critical two-dimensional stochastic heat flow
(SHF) with parameter $\log q$, jointly over finitely many time intervals
in the vague topology. The corresponding moment operators converge
strongly at every fixed integer order.

We determine the critical window by tracking the principal eigenvalue
and eigenvector of a two-walk operator.
A unit increase in the SHF parameter corresponds to a relative increase
of $(a+2)/\log N+o(1/\log N)$ in the squared inverse temperature.
The factor $a+2$ cancels in the limiting many-particle resolvent.
Below and above the window, the limits on positive-length intervals
are the free heat kernel and the zero measure, respectively.

The leading tail of $h$ alone need not determine the location of the window.
At the inverse temperature $\beta_N(q)$ chosen for $h$,
a summable covariance perturbation of nonzero mass $D$ on the even
sublattice preserves the limit for $a>0$, shifts the SHF parameter
by $2D/\pi$ for $a=0$, and moves the model outside the window
for~\mbox{$-1<a<0$}. In the last regime, we construct a covariance for which
zero-mass perturbations of arbitrarily small $\ell^1$ norm on the
even sublattice can produce any prescribed shift in the SHF parameter.
\end{abstract}
\begingroup
\let\savedaddvspace\addvspace
\renewcommand{\addvspace}[1]{\savedaddvspace{0.28em}}
\tableofcontents
\endgroup

\bigskip
{\small
\noindent\textbf{AI declaration.}
After reading Berger and Cottini~\cite[Section~1.3.3]{BC2026}, we expected
long-range correlations to affect the critical SHF limit only through
its parameter. We asked GPT-6.0~Astra to adapt the discrete moment
semigroup method from the short-range setting and identify the limit
using Tsai's axiomatic characterization~\cite[Theorem~1.9]{Tsai2026}.
The model generated initial proofs of Theorems~\ref{conj:main}
and~\ref{overview:partial-main}. With AI assistance, we simplified these
proofs and reduced the manuscript from 100 pages to 69.
In subsequent discussions with GPT-6.3~Astra, we developed the extensions
in Theorems~\ref{thm:trichotomy}, \ref{auditroot:common-temperature}
and~\ref{thm:tail-shift}. The model supplied initial proofs of these results. With its
help, we substantially simplified the arguments and rewrote the manuscript,
shortening it to 53 pages.
We continue to refine the presentation of the proofs and take full
responsibility for the paper.\par
}

\clearpage

\section{Introduction}\label{sec:target}

The critical two-dimensional stochastic heat flow (SHF) arises as the
scaling limit of planar directed polymers in a space-time i.i.d.\
environment~\cite[Theorem~1.1]{CSZ2023}. The same limit has since
been obtained for a class of discrete-time polymers with finite-range
spatial dependence~\cite[Theorems~1.9 and~5.4]{DHP2026} and for
continuous-time polymers with summable spatial covariance satisfying
a logarithmic moment condition~\cite[Proposition~1.2]{Sur2026}.

Does the SHF limit persist when the spatial covariance is not
summable? If so, how much information about the covariance is
needed to locate the critical window?

We consider covariances whose mass in a ball of radius $R$ grows
like $(\log R)^{a+1}$, with $a>-1$. For a class of such covariances
with an additional factorization assumption (see Section~\ref{intro:related}),
Cosco, Cottini and Donadini~\cite{CCD2025} identified the leading
critical scale and its Bessel constant. Berger and
Cottini~\cite[Section~1.3.3]{BC2026} predicted the standard SHF
in a suitable window around this scale.

We locate the window by prescribing the exponential growth rate
of the second moment of the partition function.
Theorems~\ref{conj:main}, \ref{overview:partial-main} and~\ref{thm:trichotomy} identify the limiting
kernels inside and outside this window. Theorems~\ref{auditroot:common-temperature}
and~\ref{thm:tail-shift} show why the leading scale alone is
insufficient. At a common inverse temperature, two covariances with
the same leading tail can yield different SHF parameters, or even
place the two models in different regimes.

\subsection{The model and the choice of inverse temperature}

Let $S$ be the simple symmetric nearest-neighbor random walk on $\Z^2$.
Its one-step covariance matrix is $I/2$. Write $\mathrm P_{m,u}$ and
$\mathrm E_{m,u}$ for its law and expectation when started at $u$ at
time $m$, and set
\[
 p_n(x,y)=\mathrm P_{0,x}(S_n=y)=p_n(y-x),\qquad
 p_n(z)=\mathrm P_{0,0}(S_n=z).
\]
Let the environment $\omega=(\omega(n,x))$ be a centered Gaussian field and write
$\E$ for expectation over the environment. The covariance is given by
\begin{equation}\label{eq:environment-covariance}
 \E[\omega(n,x)\omega(m,y)]
 =\one_{\{n=m\}}h(x-y),
 \qquad h(0)=1,\qquad h(x)\ge0.
\end{equation}
Thus different time layers are independent. We assume that, for a fixed $a>-1$,
\begin{equation}\label{eq:tail}
 h(x)=\frac{(\log |x|)^a}{|x|^2}\bigl(1+o(1)\bigr),\qquad |x|\longrightarrow\infty.
\end{equation}
Nonnegativity is an assumption, and Cauchy--Schwarz gives $h\le1$.
We call a covariance
satisfying \eqref{eq:environment-covariance} and \eqref{eq:tail}
\emph{admissible}.

For integers $0\le m<n$ and inverse temperature $\beta\ge0$, define
the normalized point-to-point partition function
\begin{equation}\label{eq:target-Zin}
 Z_{m,n}^{\beta,+}(u,v)
 =\mathrm E_{m,u}\!\left[
 \exp\!\left\{\sum_{j=m+1}^{n}
      \left(\beta\omega(j,S_j)-\frac{\beta^2}{2}\right)\right\}
 \one_{\{S_n=v\}}\right].
\end{equation}
The sign $+$ means that the environment at time $n$ is included.
By the Markov
property, the $+$ convention gives the Chapman--Kolmogorov relation
\begin{equation}\label{eq:partition-flow}
 Z_{m,n}^{\beta,+}(u,v)
 =
 \sum_{w\in\Z^2}
 Z_{m,k}^{\beta,+}(u,w)
 Z_{k,n}^{\beta,+}(w,v),
 \qquad m<k<n,
\end{equation}
for every realization of the environment. We also consider $Z^{\beta,-}_{m,n}$, obtained by replacing the upper summation limit by $n-1$. At $m=n$ both kernels mean the identity kernel.

\paragraph{The second moment.}
Write $\mathcal W_N^\beta=\sum_v Z_{0,N}^{\beta,+}(0,v)$ for the
normalized point-to-plane partition function. Then $\E[\mathcal W_N^\beta]=1$. If $\widetilde S$ is an
independent copy of $S$, averaging over the Gaussian environment gives
\begin{equation}\label{eq:intro-two-walk-interaction}
 \E\big[(\mathcal W_N^\beta)^2\big]
 =
 \mathrm E_{0,0}^{\otimes2}\!
 \left[
   \exp\left\{
     \beta^2\sum_{n=1}^{N}h(S_n-\widetilde S_n)
   \right\}
 \right].
\end{equation}
For i.i.d.\ disorder, $h=\one_{\{0\}}$ and the sum counts collisions
of the two walks. Under \eqref{eq:tail}, the walks can interact even
when they are far apart. We therefore keep track of their difference
$X_n=S_n-\widetilde S_n$. By symmetry its increments have law $p_2$,
so its state space and transition kernel are
\begin{equation}\label{intro:difference-transition}
 E=\{x\in\Z^2:x_1+x_2\in2\Z\},\qquad
 P(x,y)=p_2(y-x),\quad x,y\in E.
\end{equation}

The same pair potential enters every higher integer moment
(see \eqref{intro:gaussian-calculation}). For fixed $\beta>0$, let
$\lambda_\beta$ denote the exponential growth rate of the second moment,
\begin{equation}\label{intro:laplace-threshold}
 \lambda_\beta=\lim_{m\to\infty}\frac1m
 \log\E[(\mathcal W_m^\beta)^2].
\end{equation}
Lemma~\ref{spec:second-moment-growth} shows that this limit exists
and is positive. It also identifies $\lambda_\beta$ as the convergence
threshold of the discrete Laplace transform. For $\lambda>0$,
\[
 \mathcal L_\beta(\lambda)
 :=\sum_{m\ge0}e^{-\lambda m}\E[(\mathcal W_m^\beta)^2]
 <\infty
 \quad\Longleftrightarrow\quad \lambda>\lambda_\beta.
\]

To express $\lambda_\beta$ in terms of $h$, set
$V_\beta(x)=e^{\beta^2h(x)}-1$. Let $M_f$ denote multiplication
by $f$ on $\ell^2(E)$ and put
\begin{equation}\label{intro:pair-operators}
 R_\lambda=\sum_{k\ge1}e^{-\lambda k}P^k=P(e^\lambda I-P)^{-1},
 \qquad
 B_\lambda^\beta=M_{\sqrt{V_\beta}}R_\lambda M_{\sqrt{V_\beta}}.
\end{equation}
With $x_0=0$, \eqref{eq:intro-two-walk-interaction} and the Markov
property give
\[
\begin{aligned}
 \mathcal L_\beta(\lambda)
 &=\sum_{m\ge0}e^{-\lambda m}\,
   \mathrm E_{0,0}^{\otimes2}\!
   \left[\prod_{n=1}^m\bigl(1+V_\beta(X_n)\bigr)\right]\\
 &=\frac{1}{1-e^{-\lambda}}
   \left[1+\sum_{r\ge1}\sum_{x_1,\ldots,x_r\in E}
   \prod_{j=1}^r\left(\sum_{k\ge1}e^{-\lambda k}
   P^k(x_{j-1},x_j)V_\beta(x_j)\right)\right]\\
 &=\frac{1}{1-e^{-\lambda}}
   \left[1+\sum_{r\ge1}\sum_{y\in E}
   (R_\lambda M_{V_\beta})^r(0,y)\right]\\
 &=\frac{1}{1-e^{-\lambda}}
   \left[1+\sum_{y\in E}\sum_{r\ge1}
   \Bigl(R_\lambda M_{\sqrt{V_\beta}}(B_\lambda^\beta)^{r-1}
   M_{\sqrt{V_\beta}}\Bigr)(0,y)\right]\\
 &=\frac{1}{1-e^{-\lambda}}
   \left[1+\sum_{y\in E}
   \Bigl(R_\lambda M_{\sqrt{V_\beta}}(I-B_\lambda^\beta)^{-1}
   M_{\sqrt{V_\beta}}\Bigr)(0,y)\right].
\end{aligned}
\]
The last equality holds when the spectral radius $\rho(B_\lambda^\beta)$
is less than one. By Lemma~\ref{spec:second-moment-growth},
\[
 \mathcal L_\beta(\lambda)<\infty
 \quad\Longleftrightarrow\quad \rho(B_\lambda^\beta)<1
 \quad\Longleftrightarrow\quad \lambda>\lambda_\beta,
 \qquad \rho(B_{\lambda_\beta}^\beta)=1.
\]

\paragraph{Choosing the inverse temperature.}
On the time scale $t=m/N$, we write $z=N\lambda$ for the Laplace
variable, so that $e^{-\lambda m}=e^{-zt}$. For $z>0$, the preceding
criterion becomes
\[
 \mathcal L_\beta(z/N)
 =\sum_{m\ge0}e^{-zm/N}\E[(\mathcal W_m^\beta)^2]<\infty
 \quad\Longleftrightarrow\quad z>N\lambda_\beta.
\]
For fixed $\beta>0$, the threshold $N\lambda_\beta$ tends to infinity.
We fix $q>0$ and choose the inverse temperature $\beta_N(q)$ so that
the rescaled transform is finite precisely for $z>q$. This gives the
equivalent conditions
\begin{equation}\label{eq:tuning}
 \lambda_{\beta_N(q)}=q/N
 \qquad\Longleftrightarrow\qquad
 \rho\big(B_{q/N}^{\beta_N(q)}\big)=1 .
\end{equation}
For each $N\ge2$, Theorem~\ref{spec:main} gives a unique solution
$\beta_N(q)>0$. We also write $\beta_{h,N}(q)$ to indicate the
dependence on the covariance and call $\beta_{h,N}(1)$ the spectral center.
For fixed $q>0$ with $q\ne1$, the two squared inverse temperatures
$\beta_N(q)^2$ and $\beta_N(1)^2$ differ by a relative amount of
order $1/\log N$ (Theorem~\ref{overview:partial-main}). Theorem~\ref{conj:main}
shows that this change shifts the SHF parameter from $0$ to $\log q$.

\begin{remark}\label{rem:iid-cutoff}
For comparison, in the i.i.d.\ case \eqref{eq:tuning} reduces to
$(e^{\beta_N(q)^2}-1)R_{q/N}(0,0)=1$.
This recovers the critical window in~\cite[equation~(1.11)]{CSZ2023}
with $\vartheta=\log q+\gamma_{\rm EM}$. The shift by Euler's constant
comes from replacing the finite-time cutoff in the collision sum
with an exponential cutoff,
\[
 \mathfrak R_N=\sum_{m=1}^N p_{2m}(0)
 \qquad\longmapsto\qquad
 R_{q/N}(0,0)=\sum_{m=1}^{\infty}e^{-qm/N}p_{2m}(0).
\]
\end{remark}

\subsection{Scaling and the critical kernel limit}
For $d\ge1$, let $C_b(\R^d)$ be the space of bounded continuous
functions from $\R^d$ to $\R$ and $C_c(\R^d)$ its subspace of
compactly supported functions.
Let $\mathcal M_+(\R^4)$ denote the space of nonnegative
locally finite Radon measures on $\R^4$.
For $\mu\in\mathcal M_+(\R^4)$ and $F\in C_c(\R^4)$, write
\[
 \mu(F):=\int_{\R^4}F(x,y)\,\mu(dx,dy).
\]
We equip $\mathcal M_+(\R^4)$ with the vague topology:
\[
 \mu_n\longrightarrow\mu
 \quad\Longleftrightarrow\quad
 \int_{\R^4}F\,d\mu_n\longrightarrow\int_{\R^4}F\,d\mu
 \quad\text{for every }F\in C_c(\R^4).
\]
For $r\ge1$, the Cartesian product
$\mathcal M_+(\R^4)^r$ is equipped with the product topology.

Put
\begin{equation}
\label{intro:diffusive-scaling}
m_N(t)=2\lfloor Nt/2\rfloor,
\qquad d_N=\sqrt{2/N}.
\end{equation}
Here $\lfloor r\rfloor$ denotes the greatest integer not
exceeding $r$. The scaled even lattice is
\[
 d_NE=\{d_Nu:u\in E\}.
\]
For each $u\in E$, define the half-open spatial cell
\begin{equation}\label{intro:cells}
 C_{N,u}
 :=
 \left\{
 d_N\bigl(u+r_1(1,1)+r_2(1,-1)\bigr):
 r_1,r_2\in[-\tfrac12,\tfrac12)
 \right\}.
\end{equation}
These cells form a disjoint partition of $\R^2$, and
\[
 |C_{N,u}|=2d_N^2=\frac4N.
\]
Define random measures in $\mathcal M_+(\R^4)$ by
\begin{equation}\label{intro:kernel-measure}
 \mathcal Z^{q,\pm}_{N;s,t}
 =\frac4N\sum_{u,v\in E}
 Z^{\beta_N(q),\pm}_{m_N(s),m_N(t)}(u,v)
 \delta_{(d_Nu,d_Nv)},
 \qquad 0\le s\le t.
\end{equation}
With these choices, the rescaled walk
$(d_NS_{m_N(t)})_{t\ge0}$ converges to standard planar
Brownian motion, whose generator is $\Delta/2$.
The mass factor $4/N$ in \eqref{intro:kernel-measure}
is the area of the cells $C_{N,u}$.
When $s=t$, the measures converge in the vague topology
to the identity kernel $dx\,\delta_x(dy)$.

Let $\mathscr Z^\eta$, also denoted by $\mathrm{SHF}(\eta)$,
be the stochastic heat flow of \cite[Definition~1.2]{Tsai2026},
whose existence is established in \cite[Proposition~1.5]{Tsai2026}.
We write $\eta$ for the parameter $\theta$ therein.
In the notation of \cite{CSZ2023}, $\vartheta=\eta+\gamma_{\rm EM}$
(see Remark~\ref{rem:iid-cutoff}).
For $s<t$, its mean is
\begin{equation}
\label{heat-kernel}
\E\mathscr Z^\eta_{s,t}(dx,dy)
=g_{t-s}(y-x)\,dx\,dy,
\qquad
g_t(z)=\frac1{2\pi t}e^{-|z|^2/(2t)}.
\end{equation}
Its second moment involves the time kernel \cite[(2.4)]{Tsai2026}
\begin{equation}\label{intro:jeta}
 j_\eta(t)
 :=\int_0^\infty
 \frac{e^{\eta u}t^{u-1}}{\Gamma(u)}\,du,
 \qquad t>0.
\end{equation}
Integrating first in $t$, we obtain
\[
 \int_0^\infty e^{-zt}j_\eta(t)\,dt
 =\int_0^\infty e^{-(\log z-\eta)u}\,du
 =\frac{1}{\log z-\eta},
 \qquad z>e^\eta.
\]
The integral diverges for $0<z\le e^\eta$.
Comparing this threshold with $q$ in \eqref{eq:tuning} suggests
that the limiting flow should be $\mathscr Z^{\log q}$.

\begin{theorem}\label{conj:main}
Assume \eqref{eq:environment-covariance} and \eqref{eq:tail} with $a>-1$.
Fix $q>0$ and choose $\beta_N(q)$ by \eqref{eq:tuning}.
For any $r\ge1$, let $0\le s_i\le t_i<\infty$ and $\sigma_i\in\{+,-\}$
for $1\le i\le r$. Then the measures in \eqref{intro:kernel-measure} satisfy
\[
 \bigl(\mathcal Z^{q,\sigma_i}_{N;s_i,t_i}\bigr)_{i=1}^r
 \ \Rightarrow\
 \bigl(\mathscr Z^{\log q}_{s_i,t_i}\bigr)_{i=1}^r
 \qquad\text{in }\mathcal M_+(\R^4)^r,
\]
where $\Rightarrow$ denotes convergence in distribution
with respect to the product vague topology.
\end{theorem}

For product tests $(X_0\otimes f)(x,y)=X_0(x)f(y)$ with
$X_0,f\in C_c(\R^2)$, the theorem gives joint convergence of the
corresponding integrals. Proposition~\ref{sub:bounded-initial} extends
this conclusion to $X_0\in C_b(\R^2)$ and $f\in C_c(\R^2)$.

\subsection{The window and the moment operators}
We next state the asymptotics of $\beta_N(q)$ and the strong
convergence of the discrete moment operators $Q_N^{(k)}(s,t)$
to the SHF moment operators $Q^{(k),\log q}(t-s)$.
Using the cells $C_{N,u}$ defined in \eqref{intro:cells}, set
\begin{equation}
\label{intro:cell-measure}
\mu_{N;s,t}(dx,dy)=K_{N;s,t}(x,y)\,dx\,dy,
\end{equation}
where
\begin{equation}
\label{intro:cell-density}
K_{N;s,t}(x,y)
=
\frac N4
Z^{\beta_N(q),+}_{m_N(s),m_N(t)}(u,v),
\qquad x\in C_{N,u},\quad y\in C_{N,v}.
\end{equation}
By \eqref{eq:partition-flow}, for $0\le s\le t\le u$,
\begin{equation}\label{bridge:cell-flow}
 \int_{\R^2}K_{N;s,t}(x,z)K_{N;t,u}(z,y)\,dz
 =K_{N;s,u}(x,y).
\end{equation}

For $k\ge1$, put $\mathcal H_k=L^2((\R^2)^k)$.
The discrete moment operator $Q_N^{(k)}(s,t)$ is characterized
by
\begin{equation}
\label{intro:moment-operator}
\left\langle
  \bigotimes_{i=1}^k f_i,\,
  Q_N^{(k)}(s,t)\bigotimes_{i=1}^k g_i
\right\rangle
=
\E\!\left[
  \prod_{i=1}^k\mu_{N;s,t}(f_i\otimes g_i)
\right],
\qquad f_i,g_i\in C_c(\R^2).
\end{equation}
Here $\bigotimes_{i=1}^k f_i$ denotes the function
$\mathbf x\mapsto\prod_{i=1}^k f_i(x_i)$, and
$\langle\cdot,\cdot\rangle$ is the inner product on
$\mathcal H_k$.

Similarly, let $Q^{(k),\eta}(t)$ be the moment operator
of $\mathrm{SHF}(\eta)$, characterized by
\[
 \left\langle
   \bigotimes_{i=1}^k f_i,\,
   Q^{(k),\eta}(t)\bigotimes_{i=1}^k g_i
 \right\rangle
 =
 \E\!\left[
   \prod_{i=1}^k
   \mathscr Z^\eta_{0,t}(f_i\otimes g_i)
 \right],
 \qquad t>0.
\]
These operators form the delta-Bose semigroup described in
\cite[Section~2.1]{Tsai2026}.

\begin{theorem}
\label{overview:partial-main}
Assume \eqref{eq:environment-covariance} and \eqref{eq:tail} with \mbox{$a>-1$}.
Fix $q>0$ and choose $\beta_N(q)$ by \eqref{eq:tuning}.

Let $z_a$ be the first positive zero of the Bessel function
of the first kind $J_{-1/(a+2)}$. As $N\to\infty$,
\begin{equation}\label{overview:temperature-asymptotics}
 \beta_N(q)^2
 =\frac{2^{a-1}(a+2)^2z_a^2}{(\log N)^{a+2}}\bigl(1+o(1)\bigr),
 \qquad
 \frac{\beta_N(q)^2}{\beta_N(1)^2}
 =
 1+\frac{(a+2)\log q}{\log N}
 +o\!\left(\frac1{\log N}\right).
\end{equation}

For each integer $k\ge1$ and $0\le s<t<\infty$, the moment operators
in \eqref{intro:moment-operator} converge strongly in the sense that
\begin{equation}\label{overview:moment-convergence}
 \left\|
 Q_N^{(k)}(s,t)F
 -
 Q^{(k),\log q}(t-s)F
 \right\|_{\mathcal H_k}
 \longrightarrow0
 \qquad\text{for every }F\in\mathcal H_k.
\end{equation}
Moreover,
\begin{equation}\label{overview:uniform-operator-bounds}
 \sup_{N\ge2}
 \|Q_N^{(k)}(s,t)\|_{\mathcal H_k\to\mathcal H_k}
 <\infty.
\end{equation}
\end{theorem}

\begin{remark}\label{rem:spectral-center-asymptotics}
The two asymptotics in \eqref{overview:temperature-asymptotics}
serve different purposes. The first determines the leading scale.
The second gives the relative displacement of $\beta_N(q)^2$
from the spectral center $\beta_N(1)^2$.
The assumption \eqref{eq:tail} supplies no rate of convergence, so
replacing that center by its leading equivalent need not preserve
the limiting parameter. The next result includes displacements larger
than the window itself.
\end{remark}

For any $\beta_N>0$ and either endpoint convention $\sigma\in\{+,-\}$, let
$\widehat\mu^\sigma_{N;s,t}$ and $\mu^\sigma_{N;s,t}$ denote the atomic
measure \eqref{intro:kernel-measure} and the cell measure
\eqref{intro:cell-measure}--\eqref{intro:cell-density}, respectively,
both formed from $Z^{\beta_N,\sigma}$. The cell measure distributes
each atom's mass uniformly over the corresponding product cell.
For both signs, the estimate in \eqref{bridge:atomic-error} gives
\[
 \E\bigl|\widehat\mu^\sigma_{N;s,t}(F)-\mu^\sigma_{N;s,t}(F)\bigr|
 \xrightarrow{N\to\infty}0
 \qquad\text{for every } F\in C_c(\R^4).
\]

\begin{theorem}
\label{thm:trichotomy}
Assume \eqref{eq:environment-covariance} and \eqref{eq:tail} with $a>-1$.
Let $\beta_{h,N}(1)$ solve \eqref{eq:tuning} with $q=1$.
For any sequence $\beta_N>0$, set
\begin{equation}\label{eq:window-coordinate}
 \tau_N=\frac{\log N}{a+2}
 \left(\frac{\beta_N^2}{\beta_{h,N}(1)^2}-1\right).
\end{equation}
For $0\le s<t<\infty$, put $P_{s,t}(dx,dy)=g_{t-s}(y-x)\,dx\,dy$.
Then, in the product vague topology and jointly over any finite
collection of such intervals,
\[
 \bigl(\widehat\mu^+_{N;s,t},\mu^+_{N;s,t},
       \widehat\mu^-_{N;s,t},\mu^-_{N;s,t}\bigr)
 \ \Rightarrow\
 \begin{cases}
  (P_{s,t},P_{s,t},P_{s,t},P_{s,t}), & \tau_N\to-\infty,\\
  (\mathscr Z^\eta_{s,t},\mathscr Z^\eta_{s,t},
   \mathscr Z^\eta_{s,t},\mathscr Z^\eta_{s,t}), & \tau_N\to\eta\in\R,\\
  (0,0,0,0), & \tau_N\to+\infty.
 \end{cases}
\]
In the two outer regimes convergence holds in probability.
\end{theorem}

\subsection{Sensitivity of the critical window to covariance perturbations}\label{sec:covariance-comparison}
Let $h,h'$ be admissible covariances with the same exponent $a>-1$.
On the lattice $E$ in \eqref{intro:difference-transition}, write
$\Delta=(h'-h)|_E$ and, when $\Delta\in\ell^1(E)$, set
$D=\sum_{r\in E}\Delta(r)$. For $-1<a<0$ we will use the condition
\begin{equation}\label{covnew:logmoment}
 \sum_{r\in E}|\Delta(r)|\,\big(1+\log(1+|r|)\big)^{-a}<\infty .
\end{equation}

For $g\in\{h,h'\}$ and $\sigma\in\{+,-\}$, let
$\widehat\mu^{g,\sigma}_{N;s,t}$ and $\mu^{g,\sigma}_{N;s,t}$
denote the atomic and cell measures of Theorem~\ref{thm:trichotomy}
with covariance $g$ and endpoint convention $\sigma$.

\begin{theorem}
\label{auditroot:common-temperature}
Suppose $\Delta\in\ell^1(E)$. Fix $q>0$ and use $\beta_{h,N}(q)$
for both models. For $0\le s<t<\infty$ and either sign $\sigma$,
\[
 (\widehat\mu^{h,\sigma}_{N;s,t},\mu^{h,\sigma}_{N;s,t})
 \Rightarrow (\mathscr Z^{\log q}_{s,t},\mathscr Z^{\log q}_{s,t})
 \qquad\text{for all }a>-1.
\]
For $h'$ we obtain the following limits.
\[
 (\widehat\mu^{h',\sigma}_{N;s,t},\mu^{h',\sigma}_{N;s,t})
 \Rightarrow (\nu_{s,t},\nu_{s,t}),\qquad
 \nu_{s,t}=
 \begin{cases}
  \mathscr Z^{\log q}_{s,t}, & a>0,\\
  \mathscr Z^{\log q+2D/\pi}_{s,t}, & a=0,\\
  0, & -1<a<0,\ D>0,\\
  P_{s,t}, & -1<a<0,\ D<0,\\
  \mathscr Z^{\log q}_{s,t}, & -1<a<0,\ D=0,\ \mbox{\eqref{covnew:logmoment} holds}.
 \end{cases}
\]
For each covariance separately, convergence holds jointly for both
signs and any finite collection of intervals in the product vague
topology. Convergence to $0$ or $P_{s,t}$ holds in probability.
\end{theorem}

\begin{remark}\label{rem:window-displacement}
In Theorem~\ref{auditroot:common-temperature}, let $\tau_N^g$ denote
the coordinate \eqref{eq:window-coordinate} of $\beta_{h,N}(q)$
for covariance $g\in\{h,h'\}$. By \eqref{overview:temperature-asymptotics},
$\tau_N^h\to\log q$. Measuring the change in the spectral center
in units of the relative window width $(a+2)/\log N$, we obtain
from Proposition~\ref{auditnew:finite-center} at $q=1$
\[
 \tau_N^{h'}-\tau_N^h
 =\frac{\beta_{h,N}(q)^2}{\beta_{h',N}(1)^2}
  \frac{1-\beta_{h',N}(1)^2/\beta_{h,N}(1)^2}{(a+2)/\log N}
 =\bigl(c_a D+o(1)\bigr)(\log N)^{-a},
\]
where $c_a>0$ depends only on $a$ and $c_0=2/\pi$.
Thus the SHF parameter is unchanged for $a>0$ and shifts by $2D/\pi$
for $a=0$. For $-1<a<0$, $\tau_N^{h'}$ tends to $+\infty$ if $D>0$
and to $-\infty$ if $D<0$. By Theorem~\ref{thm:trichotomy}, the
limits are the zero measure and the free heat kernel, respectively.

In the last case of Theorem~\ref{auditroot:common-temperature},
$-1<a<0$ and $D=0$. The estimate above gives only
$\tau_N^{h'}-\tau_N^h=o((\log N)^{-a})$. Since $(\log N)^{-a}\to\infty$,
this does not imply that the shift vanishes. Condition
\eqref{covnew:logmoment} ensures that it does. The next theorem
shows that without this condition, an arbitrarily small zero-mass
perturbation in $\ell^1(E)$ can produce any prescribed shift.
\end{remark}

\begin{theorem}\label{thm:tail-shift}
Fix $-1<a<0$. There exists an admissible covariance $h$ with exponent
$a$ such that, for every $\delta\in\R$ and $\varepsilon>0$, one can
choose an admissible covariance $h'$ with the same exponent satisfying
\begin{gather*}
 D=0,\qquad \|\Delta\|_{\ell^1(E)}<\varepsilon,\\
 \sum_{r\in E}|\Delta(r)|\,\big(1+\log(1+|r|)\big)^p<\infty
 \qquad\text{for every }0\le p<-a.
\end{gather*}
For this choice of $h'$, take any fixed $q>0$ and use $\beta_{h,N}(q)$
for both models. Then for $0\le s<t<\infty$ and either sign~$\sigma$,
\begin{align*}
 (\widehat\mu^{h,\sigma}_{N;s,t},\mu^{h,\sigma}_{N;s,t})
 &\Rightarrow (\mathscr Z^{\log q}_{s,t},\mathscr Z^{\log q}_{s,t}),\\
 (\widehat\mu^{h',\sigma}_{N;s,t},\mu^{h',\sigma}_{N;s,t})
 &\Rightarrow (\mathscr Z^{\log q+\delta}_{s,t},\mathscr Z^{\log q+\delta}_{s,t}).
\end{align*}
Convergence is joint as in Theorem~\ref{auditroot:common-temperature}, separately for each covariance.
\end{theorem}

Thus the exponent $-a$ in \eqref{covnew:logmoment} cannot be
lowered, even for arbitrarily small perturbations in $\ell^1(E)$.

\subsection{Relation to earlier work}\label{intro:related}

For i.i.d.\ Gaussian disorder, take $\beta_N=\widehat\beta/\sqrt{\mathfrak R_N}$
with $\mathfrak R_N$ as in Remark~\ref{rem:iid-cutoff}.
Caravenna, Sun and Zygouras~\cite[Theorem~2.8]{CSZ17b} showed that
the partition function has a log-normal limit
for $0<\widehat\beta<1$ and tends to zero in probability for
$\widehat\beta\ge1$. At $\widehat\beta=1$, however, averaging over
the starting point on the diffusive scale gives a nondegenerate
limit. Indeed, this choice lies in the critical window
\begin{equation}\label{eq:iid-critical-window}
 (e^{\beta_N^2}-1)\mathfrak R_N
 =1+\frac{\vartheta+o(1)}{\log N},\qquad \vartheta\in\R,
\end{equation}
with $\vartheta=\pi/2$, since $\mathfrak R_N=(1+o(1))\log N/\pi$.
Bertini and Cancrini~\cite[(2.6) and Theorem~3.2]{BC98}
identified the limiting covariance for the spatially mollified
two-dimensional stochastic heat equation (SHE). Their result holds
in a critical window analogous to \eqref{eq:iid-critical-window}.
For polymers,
Caravenna, Sun and Zygouras computed the limiting second and third
moments of spatial averages~\cite{CSZ2019} and subsequently proved
convergence of the rescaled point-to-point kernels to the
SHF~\cite[equation~(1.11) and Theorem~1.1]{CSZ2023}.
In the quasi-critical regime below this window, spatial averages
have Gaussian fluctuations after centering and rescaling
\cite[Theorem~1.1]{CCR2025}. Above the window, they converge to
zero in probability~\cite[Theorem~2.2 and (2.18)]{BCT2025}.

For spatially correlated disorder, Cosco, Cottini and
Donadini~\cite[equation~(7) and Theorem~1.2]{CCD2025} studied the
partition function. In addition to
\eqref{eq:environment-covariance} and \eqref{eq:tail}, they assumed
that $h(x)=\sum_{y\in\Z^2}h_0(y)h_0(y+x)$ for some $h_0\ge0$.
With
\begin{equation}\label{eq:ccd-scale}
 \beta_N^{\mathrm{CCD}}(\widehat\beta)
 =\frac{2^{(a-1)/2}(a+2)\widehat\beta}{(\log N)^{(a+2)/2}},
\end{equation}
they proved that the partition function has a log-normal limit
for $0<\widehat\beta<z_a$ and tends to zero in probability for
$\widehat\beta\ge z_a$, where $z_a$ is the Bessel zero in
Theorem~\ref{overview:partial-main}. Under the same assumptions,
Berger and Cottini~\cite[Assumption~1 and Theorem~1.5]{BC2026}
summed over the endpoint and averaged over the starting point on
the diffusive scale. They obtained Lebesgue measure for
$\widehat\beta<z_a$ and the zero measure for $\widehat\beta>z_a$.

The limit of the spatial averages at $\widehat\beta=z_a$ remained open.
Cosco, Cottini and Donadini~\cite[Section~7]{CCD2025} conjectured
a nontrivial limit and reported evidence from work in progress by
Xue-Mei Li and Te-Chun Wang that the limit should be the standard
SHF. Berger and Cottini~\cite[Section~1.3.3]{BC2026} predicted that,
in a suitably chosen window, both the flow and its moment kernels
would be the same as for i.i.d.\ disorder.

Theorems~\ref{conj:main} and~\ref{overview:partial-main} confirm this
prediction under \eqref{eq:environment-covariance} and \eqref{eq:tail} alone.
The spectral condition \eqref{eq:tuning} selects a sequence
$\beta_{h,N}(q)$ for each $q>0$. All these sequences have leading
term $\beta_N^{\mathrm{CCD}}(z_a)$, yet they yield the entire family
of flows $\mathscr Z^{\log q}$, with strong convergence of the
corresponding moment operators. Even the free heat kernel and the
zero measure can occur at this leading scale (Theorem~\ref{thm:trichotomy}).

For the mollified SHE, Gu, Quastel and Tsai~\cite[(1.8) and Theorem~1.1]{GQT2021}
showed how the choice of mollifier shifts the parameter of the limiting
moment semigroup. For continuous-time polymers, Surendranath~\cite[Theorem~1.1]{Sur2026}
computed the corresponding shift in terms of the spatial covariance
and the jump law. Here we compare two covariances with
the same leading tail at the common inverse temperature $\beta_{h,N}(q)$.
For $-1<a<0$, a summable perturbation of nonzero mass moves the
model out of the window (Theorem~\ref{auditroot:common-temperature}).
Even a perturbation of zero mass and arbitrarily small $\ell^1(E)$
norm can produce any prescribed finite shift (Theorem~\ref{thm:tail-shift}).

Gu, Quastel and Tsai~\cite[Proposition~1.4]{GQT2021} adapted the
resolvent method of Dimock and Rajeev~\cite[Theorem~3]{DR2004} to
the mollified SHE. We combine this method with Tsai's characterization
of the flow by moments~\cite[Theorem~1.9]{Tsai2026}. In the continuous-time model of
Surendranath
\cite[equations~(1.3), (2.17) and~(2.18)]{Sur2026}, summability
allows a fixed projection onto the square root of the covariance.
Here $\sqrt h\notin\ell^2(E)$, so no such projection exists.
We project instead onto a principal eigenvector that varies with
$N$ (Proposition~\ref{spec:eigenpairs}). Its profile depends on the
logarithmic separation of the walks, a variable that also enters the
two-point law for a semilinear SHE in~\cite[Theorem~1.5]{CD2026}.

One can recover this profile from the subcritical second moments
in \cite{CCD2025}. Under the assumptions of that paper,
put $W_N(x)=\sum_y Z_{0,N}^{\beta,+}(x,y)$
with $\beta$ given by \eqref{eq:ccd-scale}.
For $x_N\in E$ with $|x_N|=N^{u/2+o(1)}$, $0<u<1$, and fixed
$0<\widehat\beta<z_a$, dividing (15) by (13) in
\cite[Theorem~1.5]{CCD2025} gives
\[
 \lim_{N\to\infty}
 \frac{\E[W_N(0)W_N(x_N)]}{\E[W_N(0)^2]}
 =\widetilde J_\alpha\bigl(\widehat\beta\,u^{(a+2)/2}\bigr),
 \qquad \alpha=-\frac{1}{a+2},
\]
where $\widetilde J_\alpha(z)=\Gamma(\alpha+1)(z/2)^{-\alpha}J_\alpha(z)$.
Letting $\widehat\beta\uparrow z_a$ on the right gives precisely
the principal eigenfunction $\phi(u)$ in \eqref{spec:phi}.

The same eigenfunction plays a central role in determining the width
of the critical window. In Proposition~\ref{spec:eigenpairs}, we
identify the asymptotic profile of the principal eigenvector and
establish a spectral gap. This allows us to compute the first-order
change in the principal eigenvalue as the Laplace parameter varies
from $1/N$ to $q/N$. The identity in Proposition~\ref{prop:normalization}
then yields the coefficient $a+2$ in the critical window
\eqref{overview:temperature-asymptotics}.

\subsection{Guide to the proofs}\label{intro:strategy}
Section~\ref{sec:moment-framework} introduces the transfer operators
in \eqref{intro:two-transfers} and states the SHF convergence criterion
(Theorem~\ref{minbridge:main}, proved in Section~\ref{minbridge:proof}).
Section~\ref{spec:section} studies two interacting walks.
Its main result, Theorem~\ref{spec:main}, locates the critical window
and determines its width.
Section~\ref{multi:section} establishes uniform moment bounds
(Theorem~\ref{multi:all-moment-bound}). For $k=5$, the operator bound
\eqref{multi:all-q-bound} gives the fifth-moment estimate \eqref{multi:fifth-moment}
required in
Theorem~\ref{minbridge:main}(ii).
For the auxiliary operator in \eqref{intro:two-transfers},
Section~\ref{multires:section} proves the resolvent limit
(Theorem~\ref{multires:theorem}) and Section~\ref{timerec:section}
deduces convergence of the even powers.

\smallskip
\begingroup
\small
\setlength{\tabcolsep}{4pt}
\renewcommand{\arraystretch}{1.10}
\noindent\begin{tabular*}{\linewidth}{@{\extracolsep{\fill}}lll@{}}
\hline
\textit{Theorem} & \textit{Key step} & \textit{Proof} \\
\hline
\ref{overview:partial-main}\quad Window and moments
 & Pass to the full moment operators using \eqref{intro:moment-comparison}
 & Section~\ref{intro:proof-moments} \\
\ref{conj:main}\quad Joint kernel limit
 & Apply Theorem~\ref{minbridge:main} using Theorem~\ref{overview:partial-main} and \eqref{multi:fifth-moment}
 & Section~\ref{intro:proof-moments} \\
\ref{thm:trichotomy}\quad Three regimes
 & Compare inverse temperatures by Gaussian coupling
 & Section~\ref{sec:window-motion} \\
\ref{auditroot:common-temperature}\quad Summable changes
 & Compare the spectral centers (Proposition~\ref{auditnew:finite-center})
 & Section~\ref{auditnew:spectral-stability-section} \\
\ref{thm:tail-shift}\quad Arbitrary shifts
 & Perturb a Gaussian mixture and apply Lemma~\ref{covnew:profile}
 & Section~\ref{sec:tail-motion} \\
\hline
\end{tabular*}
\endgroup
\par\smallskip
In Sections~\ref{auditnew:spectral-stability-section} and~\ref{sec:tail-motion}
we compare the spectral centers to locate $\beta_{h,N}(q)$ relative to
each window. Theorem~\ref{thm:trichotomy} then gives the
limiting kernel for each covariance.

\smallskip\noindent\textbf{Notation.}\enspace
Unless stated otherwise, $k$, $a$ and $q$ are fixed as $N\to\infty$.
Constants may depend on $h$, the fixed parameters, the specified
compact parameter sets and the test functions.

\section{Moment operators and the identification criterion}
\label{sec:moment-framework}\label{bridge:section}\label{minbridge:section}

Several pairs of walks can interact at the same time.
We compare the full transfer operator with one that allows at most
one interacting pair per step. Theorem~\ref{minbridge:main}
specifies which moment estimates suffice to identify the limiting flow.

\subsection{The two transfer operators}
For the polymer model, $N\ge2$ is an integer.
Fix $k\ge1$, $q>0$ and write $\beta_N=\beta_N(q)$.
For $\mathbf x=(x_1,\ldots,x_k)\in(\Z^2)^k$, the Gaussian expectation
over one time layer gives
\begin{equation}\label{intro:gaussian-calculation}
 \E\exp\left\{\beta_N\sum_{i=1}^k\omega(n,x_i)-\frac{k\beta_N^2}{2}\right\}
 =\exp\left\{\beta_N^2\sum_{i<j}h(x_i-x_j)\right\}.
\end{equation}
The $k$ diagonal terms cancel the normalization since $h(0)=1$.
Let $\mathsf P_k$ be the one-step transition operator of $k$ independent
walks, with kernel
\begin{equation}\label{intro:joint-transition}
 \mathsf P_k(\mathbf x,\mathbf y)
 =\prod_{i=1}^k p_1(x_i,y_i),
 \qquad \mathbf x,\mathbf y\in(\Z^2)^k.
\end{equation}
Thus $\mathsf P_k$ tracks all $k$ positions, whereas $P$ in
\eqref{intro:difference-transition} tracks the difference of two walks.
Set
\begin{equation}\label{intro:pair-potential}
 H_k(\mathbf x)=\sum_{i<j}h(x_i-x_j).
\end{equation}
With $V_\beta(x)=e^{\beta^2h(x)}-1$,
\begin{equation}\label{intro:pair-factorization}
 e^{\beta_N^2H_k(\mathbf x)}
 =
 \prod_{i<j}
 \bigl(1+V_{\beta_N}(x_i-x_j)\bigr).
\end{equation}
The transfer operator $T_{k,N}$ uses the full product.
The auxiliary operator $S_{k,N}(q)$ retains only the constant
and linear terms in \eqref{intro:pair-factorization}. Thus
\begin{equation}\label{intro:two-transfers}
 T_{k,N}
 =\mathsf P_k M_{e^{\beta_N^2H_k}},
 \qquad
 S_{k,N}(q)
 =\mathsf P_k
 M_{1+\sum_{i<j}V_{\beta_N}(x_i-x_j)}.
\end{equation}

Applying \eqref{intro:gaussian-calculation} independently at each time
in \eqref{eq:target-Zin} gives, for $m<n$,
\begin{equation}\label{intro:lattice-moments}
 \E\!\left[
   \prod_{i=1}^k Z_{m,n}^{\beta_N,+}(u_i,v_i)
 \right]
 =
 T_{k,N}^{\,n-m}(\mathbf u,\mathbf v),
 \quad \mathbf u,\mathbf v\in(\Z^2)^k.
\end{equation}
For $k=1,2$ we have $S_{k,N}(q)=T_{k,N}$, since there is at most one pair.
For $k\ge3$, increasing $q$ compensates for the omitted products in
\eqref{intro:pair-factorization}. For every fixed $\varepsilon>0$ and all
sufficiently large $N$, we have the entrywise comparison
\begin{equation}\label{intro:moment-comparison}
 S_{k,N}(q)^m
 \le T_{k,N}^m
 \le S_{k,N}(qe^\varepsilon)^m,
 \qquad m\ge0.
\end{equation}
Set $b=\beta_N(q)^2$ and $b'=\beta_N(qe^\varepsilon)^2$.
Since $a>-1$, \eqref{overview:temperature-asymptotics} (see Theorem~\ref{spec:main}) gives
\[
 b=o(1/\log N),\qquad
 \frac{b'}b=1+\frac{(a+2)\varepsilon}{\log N}+o(1/\log N).
\]
Write $h_{ij}=h(x_i-x_j)\in[0,1]$ and $H=H_k(\mathbf x)\le\binom{k}{2}$.
Then $e^{bH}=1+o(1/\log N)\le b'/b$ uniformly in $\mathbf x$ for large $N$.
Since powers preserve entrywise order for nonnegative kernels,
\eqref{intro:moment-comparison} follows from \eqref{intro:two-transfers} and
\[
 \sum_{i<j}(e^{bh_{ij}}-1)
 \le e^{bH}-1\le be^{bH}H\le b'H
 \le\sum_{i<j}(e^{b'h_{ij}}-1).
\]

Fix $0\le s<t$ and put $m=m_N(t)-m_N(s)$ as in
\eqref{intro:diffusive-scaling}. By \eqref{intro:cell-density},
\eqref{intro:moment-operator} and \eqref{intro:lattice-moments}, the
moment operator of $\mu_{N;s,t}$ has kernel
\begin{equation}\label{intro:moment-kernel-transfer}
 Q_N^{(k)}(s,t;\mathbf x,\mathbf y)
 =
 \left(\frac N4\right)^k
 T_{k,N}^{\,m}(\mathbf u,\mathbf v),
 \qquad
 x_i\in C_{N,u_i},\quad y_i\in C_{N,v_i}.
\end{equation}
To express this kernel as an operator on $\mathcal H_k$,
define the cell isometry $J_{E,N}^{(k)}:\ell^2(E^k)\to\mathcal H_k$ by
\begin{equation}\label{bridge:cell-isometry}
 (J_{E,N}^{(k)}f)(\mathbf x)
 =\left(\frac N4\right)^{k/2}f(\mathbf u),
 \qquad x_i\in C_{N,u_i},\quad 1\le i\le k.
\end{equation}
Each cell has area $4/N$. A single step changes the parity of every
walk, but $m$ is even, so $T_{k,N}^m$ preserves $\ell^2(E^k)$.
Thus \eqref{intro:moment-kernel-transfer} becomes
\[
 Q_N^{(k)}(s,t)=J_{E,N}^{(k)}
 (T_{k,N}^{m}|_{E^k})(J_{E,N}^{(k)})^* .
\]

\subsection{The first-moment operator}
\label{bridge:discrete}
\begin{lemma}
\label{bridge:exact-flow-lemma}
For $0\le s\le t$, the first-moment operator has integral kernel
\begin{equation}\label{bridge:mean-kernel}
 Q_N^{(1)}(s,t;x,y)
 =\E[K_{N;s,t}(x,y)]
 =\frac N4 p_{m_N(t)-m_N(s)}(v-u),
 \qquad x\in C_{N,u},\quad y\in C_{N,v}.
\end{equation}
It is a nonnegative self-adjoint contraction on $L^2(\R^2)$.
For fixed $0\le s<t$,
\begin{equation}\label{bridge:first-moment-limit}
 Q_N^{(1)}(s,t)\longrightarrow Q^{(1),\log q}(t-s)
 \quad\text{strongly on }L^2(\R^2).
\end{equation}
The limit is independent of the SHF parameter. By \eqref{heat-kernel},
\begin{equation}\label{bridge:first-moment-semigroup}
 \bigl(Q^{(1),\eta}(\tau)f\bigr)(x)
 =\int_{\R^2}g_\tau(y-x)f(y)\,dy,
 \qquad \eta\in\R,\quad \tau>0.
\end{equation}
\end{lemma}

\begin{proof}
Put $n_N=m_N(t)-m_N(s)$. Since $T_{1,N}=\mathsf P_1$,
\eqref{intro:moment-kernel-transfer} gives \eqref{bridge:mean-kernel},
also at $s=t$ with $p_0=\one_{\{0\}}$. For $x\in C_{N,u}$, set
\[
 (\Pi_N f)(x)=\frac N4\int_{C_{N,u}} f(y)\,dy,\qquad
 (\mathcal P_N f)(x)=\mathrm E_{0,0}[f(x+d_NS_{n_N})].
\]
The translations in $\mathcal P_N$ permute the cells because $n_N$
is even. Hence $\mathcal P_N$ commutes with the orthogonal projection
$\Pi_N$, and \eqref{bridge:mean-kernel} gives
\[
 Q_N^{(1)}(s,t)=\mathcal P_N\Pi_N=\Pi_N\mathcal P_N.
\]
The Fourier multiplier of $\mathcal P_N$ is
\[
 \psi_N(\xi)=
 \left(\frac{\cos(d_N\xi_1)+\cos(d_N\xi_2)}2\right)^{n_N}\in[0,1].
\]
Thus $\mathcal P_N$ and $Q_N^{(1)}(s,t)$ are nonnegative self-adjoint
contractions.

For $s<t$, $n_N/N\to t-s$ and $d_N^2=2/N$, so
$\psi_N(\xi)\to e^{-(t-s)|\xi|^2/2}$. Plancherel's theorem and
dominated convergence give $\mathcal P_N f\to g_{t-s}*f$ in $L^2$.
As the cell diameters tend to zero, $\Pi_N f\to f$ in $L^2$,
first for $f\in C_c(\R^2)$ by uniform continuity and then for all
$f\in L^2$ by density. Hence
\[
 \|Q_N^{(1)}(s,t)f-g_{t-s}*f\|_2
 \le \|\Pi_N f-f\|_2+\|\mathcal P_N f-g_{t-s}*f\|_2\longrightarrow0.\qedhere
\]
\end{proof}

\subsection{The identification criterion}
\label{minbridge:input}

The first two moments control composition of the limiting kernels.
For the third and fourth moments, convergence on tensor products
suffices. The fifth-moment bound gives uniform integrability.

\begin{theorem}\label{minbridge:main}
Fix $\eta\in\R$ and let $\beta_N>0$ tend to zero.
Use the measures of Theorem~\ref{thm:trichotomy} at inverse temperature
$\beta_N$. Write $\mu_{N;s,t}=\mu^+_{N;s,t}$ and denote its density
and moment operators by $K_{N;s,t}$ and $Q_N^{(k)}(s,t)$ as in
\eqref{intro:cell-density} and \eqref{intro:moment-operator}.
Suppose that for every $0\le s<t<\infty$ the following hold.
\begin{enumerate}[label=(\roman*)]
\item For $k=1,2$,
\[
 Q_N^{(k)}(s,t)
 \longrightarrow Q^{(k),\eta}(t-s)
 \qquad\text{strongly on }\mathcal H_k.
\]

\item For every nonnegative $f,g\in C_c(\R^2)$,
\begin{equation}\label{bridge:assumption-b}
 \sup_N
 \E\!\left[\mu_{N;s,t}(f\otimes g)^5\right]
 <\infty.
\end{equation}

\item For $k=3,4$ and tensors $F=\bigotimes_{i=1}^k f_i$,
$G=\bigotimes_{i=1}^k g_i$ with $f_i,g_i\in C_c(\R^2)$,
\begin{equation}\label{minbridge:weak-input}
 \langle F,Q_N^{(k)}(s,t)G\rangle
 \longrightarrow \langle F,Q^{(k),\eta}(t-s)G\rangle.
\end{equation}
\end{enumerate}

Then for any finite collection of intervals $0\le s\le t<\infty$,
\[
 \bigl(\widehat\mu^+_{N;s,t},\mu^+_{N;s,t},
       \widehat\mu^-_{N;s,t},\mu^-_{N;s,t}\bigr)
 \ \Rightarrow\
 \bigl(\mathscr Z^\eta_{s,t},\mathscr Z^\eta_{s,t},
       \mathscr Z^\eta_{s,t},\mathscr Z^\eta_{s,t}\bigr)
\]
jointly in distribution in the product vague topology.
\end{theorem}

We prove Theorem~\ref{minbridge:main} in Section~\ref{minbridge:proof}.
In Section~\ref{intro:proof-moments} we verify (i)--(iii) for
$\beta_N=\beta_N(q)$ and $\eta=\log q$ to obtain Theorem~\ref{conj:main}.

\section{The critical mode and the two-particle interaction}\label{spec:section}

We first determine the critical window from the spectrum of
$B_\lambda^\beta$ on $\ell^2(E)$. We then use the principal eigenvector to
compute the interaction term in the relative-coordinate resolvent.

\subsection{Spectral asymptotics and the critical window}

Here $N\ge2$ may be real. Recall the difference transition $P$
from \eqref{intro:difference-transition}. The spectral argument
uses only the following bounds and tail assumption on $E$.
\begin{equation}\label{spec:h}
 0\le h(x)\le1,\quad h(0)=1,\quad
 h(x)=\frac{(\log|x|)^a}{|x|^2}\bigl(1+o(1)\bigr)\quad(|x|\to\infty),
 \qquad a>-1.
\end{equation}

For $\lambda,\beta>0$, recall \eqref{intro:pair-operators} and set
\begin{align}
 R_\lambda
 &=\sum_{n\ge1}e^{-\lambda n}P^n,
 &H_\lambda
 &=M_{\sqrt h}R_\lambda M_{\sqrt h},
 \label{spec:operators1}\\
 V_\beta(x)
 &=e^{\beta^2h(x)}-1,
 &B_\lambda^\beta
 &=M_{\sqrt{V_\beta}}R_\lambda M_{\sqrt{V_\beta}}.
 \label{spec:operators2}
\end{align}
Replacing $V_\beta$ by $\beta^2 h$ in \eqref{spec:operators2}
gives $\beta^2 H_\lambda$. By \eqref{spec:nonlinear-root}, the resulting
relative error in $\beta_N(q)^2$ is $o(1/\log N)$. To determine
the width of the window, we therefore track the largest eigenvalue
of $H_\lambda$ as $\lambda$ moves from $1/N$ to $q/N$. Set
\begin{equation}\label{spec:constants}
 \alpha=-\frac1{a+2},
 \qquad
 z_a=j_{\alpha,1},
 \qquad
 \kappa_a=\left(\frac{(a+2)z_a}{2}\right)^2,
\end{equation}
where $j_{\alpha,1}$ denotes the first positive zero of the Bessel function
of the first kind  $J_\alpha$.

\begin{theorem}\label{spec:main}
Assume \eqref{spec:h}. For every real $N\ge2$ and $q>0$, there is a unique $\beta_N(q)>0$
such that
\begin{equation}\label{spec:tuning}
 \rho(B_{q/N}^{\beta_N(q)})=1.
\end{equation}
As $N\to\infty$, uniformly for $z,q$ in any fixed compact subinterval of $(0,\infty)$,
\begin{align}
 \|H_{1/N}\|
 &=\frac{(\log N)^{a+2}}{2^{a-1}(a+2)^2z_a^2}\bigl(1+o(1)\bigr),
 \label{spec:b-leading}\\
 \frac{\|H_{q/N}\|}{\|H_{1/N}\|}
 &=1-\frac{(a+2)\log q}{\log N}
   +o((\log N)^{-1}),
 \label{spec:b-window}\\
 \beta_N(q)^2
 &=\frac{2^{a-1}(a+2)^2z_a^2}{(\log N)^{a+2}}\bigl(1+o(1)\bigr),
 \label{spec:beta-leading}\\
 \frac{\beta_N(q)^2}{\beta_N(1)^2}
 &=1+\frac{(a+2)\log q}{\log N}
   +o((\log N)^{-1}),
 \label{spec:beta-window}\\
 \rho(B_{z/N}^{\beta_N(q)})
 &=1-\frac{(a+2)\log(z/q)}{\log N}
   +o((\log N)^{-1}).
 \label{spec:rho-window}
\end{align}
\end{theorem}

\subsubsection{Spectral properties and second-moment growth}

\begin{lemma}\label{spec:basic}
For $\lambda>0$ and $\beta>0$, the operators $H_\lambda$
and $B_\lambda^\beta$ are compact, nonnegative and self-adjoint.
Their largest eigenvalues are positive and simple,
and the corresponding eigenvectors may be chosen
strictly positive on $\{h>0\}$.
Equation~\eqref{spec:tuning} has a unique solution
$\beta_N(q)>0$, and $\beta_N(q)\to0$ for every fixed $q>0$.
\end{lemma}

\begin{proof}
Since $P$ is the restriction of $\mathsf P_1^2$ to $\ell^2(E)$
and $\mathsf P_1$ is a self-adjoint contraction, $0\le P\le I$. By spectral calculus,
$0\le R_\lambda=P(e^\lambda I-P)^{-1}\le(e^\lambda-1)^{-1}I$.
For $f=\sqrt h$ or $\sqrt{V_\beta}$, the finite-rank truncations
of $M_f$ converge in norm by \eqref{spec:h},
\begin{equation}
\bigl\|M_f-M_{f\mathbf1_{\{|x|\le r\}}}\bigr\|
=
\sup_{\substack{x\in E\\|x|>r}}|f(x)|
\longrightarrow0
\qquad(r\to\infty).
\label{compact-proof}
\end{equation}
Thus $A=M_fR_\lambda M_f$ is compact, nonnegative and self-adjoint.
Irreducibility of $P$ gives $R_\lambda(x,y)>0$ throughout $E^2$.
Hence $A(x,y)>0$ on $E_h^2$, where $E_h=\{x\in E:h(x)>0\}$,
and $A$ vanishes off $E_h^2$.

Let $g$ be a real unit eigenvector for $\mu=\|A\|>0$.
Writing $g=g_+-g_-$ gives
\[
 \mu\ge\langle |g|,A|g|\rangle
 =\mu+4\langle g_+,Ag_-\rangle.
\]
Strict positivity on $E_h^2$ forces $g$ to have one sign.
Choosing $g\ge0$, the equation $g=\mu^{-1}Ag$ gives $g>0$
on $E_h$. Two such eigenvectors cannot be orthogonal, so $\mu$
is simple.

For fixed $\lambda>0$, $\rho(B_\lambda^\beta)=\|B_\lambda^\beta\|$
is continuous in $\beta$, tends to zero as $\beta\downarrow0$ and
is bounded below by $(e^{\beta^2}-1)R_\lambda(0,0)$.
For $\beta_2>\beta_1>0$, monotonicity of $(e^t-1)/t$ gives
$V_{\beta_2}\ge(\beta_2/\beta_1)^2V_{\beta_1}$.
Comparing the kernels on the nonnegative unit principal eigenvector
of $B_\lambda^{\beta_1}$ yields
\[
 \rho(B_\lambda^{\beta_2})\ge
 (\beta_2/\beta_1)^2\rho(B_\lambda^{\beta_1})>\rho(B_\lambda^{\beta_1}).
\]
This proves existence and uniqueness in \eqref{spec:tuning}.
At the root, the same lower bound gives
\[
 0<\beta_N(q)^2
 \le\log\left(1+\frac1{R_{q/N}(0,0)}\right)
 \longrightarrow0,
\]
since recurrence implies $R_{q/N}(0,0)\to\infty$.
\end{proof}

\paragraph{The Laplace transform of the second moment.}
For a potential $h$ satisfying \eqref{spec:h}, define
\begin{equation}\label{discrete-Laplace-two-moment}
 F_m=\mathrm E_{0,0}^{\otimes2}\!
 \left[\exp\left\{\beta^2\sum_{n=1}^m h(X_n)\right\}\right],
 \qquad \mathcal L_\beta(\lambda)=\sum_{m\ge0}e^{-\lambda m}F_m.
\end{equation}
For a covariance, $F_m$ is the second moment in
\eqref{eq:intro-two-walk-interaction}. Tonelli's theorem justifies
the expansion following \eqref{intro:pair-operators}. Since
$\sqrt{V_\beta}\notin\ell^2(E)$, norm convergence of the geometric
series alone does not control the sum over the final position.
We bound $F_m$ directly.

\begin{lemma}\label{spec:second-moment-growth}
For each $\beta>0$, the limit $\lambda_\beta=\lim_{m\to\infty}m^{-1}\log F_m$
exists, is positive and is the unique solution of
$\rho(B_\lambda^\beta)=1$ for $\lambda>0$.
For every $\lambda>0$,
\[
 \mathcal L_\beta(\lambda)<\infty
 \quad\Longleftrightarrow\quad
 \rho(B_\lambda^\beta)<1
 \quad\Longleftrightarrow\quad
 \lambda>\lambda_\beta.
\]
\end{lemma}

\begin{proof}
Fix $\beta>0$. The spectral radius $\rho(B_\lambda^\beta)$
is continuous in $\lambda$ and decreases from infinity to zero
by recurrence and the bound on $\|R_\lambda\|$. For $s>0$, each $P^n$ in \eqref{spec:operators1} is nonnegative
as a quadratic form, so $B_{\lambda+s}^\beta\le e^{-s}B_\lambda^\beta$.
This gives strict decrease.
Let $\lambda_*>0$ be the unique value with $\rho(B_{\lambda_*}^\beta)=1$.

The transfer operator of the difference walk is similar to a
nonnegative self-adjoint operator,
\begin{equation}\label{spec:symmetric-transfer}
 T_\beta=P M_{1+V_\beta}
 =M_{e^{-\beta^2h/2}}\mathcal A_\beta M_{e^{\beta^2h/2}},
 \qquad \mathcal A_\beta=M_{e^{\beta^2h/2}}P M_{e^{\beta^2h/2}}.
\end{equation}
Set $U=R_\lambda M_{\sqrt{V_\beta}}$ and $V=M_{\sqrt{V_\beta}}$.
Then $VU=B_\lambda^\beta$ and
\begin{equation}\label{spec:transfer-factorization}
 e^\lambda I-T_\beta=(e^\lambda I-P)(I-UV),\qquad
 (I-UV)^{-1}=I+U(I-VU)^{-1}V.
\end{equation}
The first identity holds for all $\lambda>0$. The second holds
whenever $I-VU$ is invertible. For $\lambda>\lambda_*$,
$\rho(VU)<1$, so $e^\lambda$ lies outside the spectrum of $T_\beta$.
At $\lambda=\lambda_*$ take a nonnegative principal eigenvector $f$
of $B_{\lambda_*}^\beta$ from Lemma~\ref{spec:basic}. Then
\begin{equation}\label{spec:BS}
 \psi=Uf,\qquad V\psi=f,\qquad T_\beta\psi=e^{\lambda_*}\psi.
\end{equation}
The kernel of $R_{\lambda_*}$ is strictly positive, so $\psi>0$.
By similarity and nonnegativity of $\mathcal A_\beta$,
\begin{equation}\label{spec:transfer-power}
 \|\mathcal A_\beta\|=e^{\lambda_*},\qquad
 \|T_\beta^m\|\le e^{\beta^2/2}e^{m\lambda_*}.
\end{equation}
Normalize $\|\psi\|_\infty=1$. By the Markov property,
$F_m=\sum_yT_\beta^m(0,y)$, with at most $C(m+1)^2$ terms since
the walk moves at most two units per step. Positivity and
Cauchy--Schwarz give
\[
 e^{m\lambda_*}\psi(0)=(T_\beta^m\psi)(0)
 \le F_m\le C(m+1)\|T_\beta^m\|\le C_\beta(m+1)e^{m\lambda_*}.
\]
Thus $\lambda_\beta=\lambda_*$, and the Laplace series converges
precisely for $\lambda>\lambda_*$. Strict monotonicity of the
spectral radius gives the remaining equivalence.
\end{proof}

\subsubsection{Uniform estimates for the kernel of $R_\lambda$}

The estimate for $R_{1/N}$ below is used to identify
the limiting operator $\mathcal T_a$ in \eqref{spec:limit-operator} and prove \eqref{spec:b-leading}.
The estimate for $R_{1/N}-R_{q/N}$ is used to compute
the change in the principal eigenvalue in \eqref{spec:b-window}.
Write $R_\lambda(z)=R_\lambda(0,z)$.

\begin{lemma}\label{spec:green}
There is a constant $C$ such that, for all $N\ge2$ and $z\in E$,
\begin{equation}\label{spec:green-log}
 \left|R_{1/N}(z)-\frac1\pi
       [\log N-\log(1+|z|^2)]_+\right|\le C.
\end{equation}
\end{lemma}

\begin{proof}
By the uniform local central limit theorem
\cite[Eq.~(3.21)]{CSZ2023},
\begin{equation}\label{spec:lclt}
 \sup_{z\in E}
 \left|p_{2n}(z)-\frac1{\pi n}e^{-|z|^2/(2n)}\right|
 \le Cn^{-2},\qquad n\ge1.
\end{equation}
Since $P^n(0,z)=p_{2n}(z)$, summing the errors in
\eqref{spec:lclt} costs $O(1)$. Replacing the exponential cutoff
by the cutoff at $N$ also costs $O(1)$, since
\[
 \sum_{n\le N}\frac{1-e^{-n/N}}n
 +\sum_{n>N}\frac{e^{-n/N}}n
 \le 1+\int_{1/2}^\infty\frac{e^{-t}}t\,dt.
\]
Thus, uniformly in $N\ge2$ and $z\in E$,
\[
 R_{1/N}(z)=\frac1\pi\sum_{1\le n\le N}
 \frac{e^{-|z|^2/(2n)}}n+O(1).
\]

Put $r=1+|z|^2$.
For $r\ge2$, the inequality $e^{-v}\le v^{-1}$ gives
\[
 \sum_{1\le n\le r}\frac1n e^{-|z|^2/(2n)}
 \le\frac{2r}{|z|^2}
 =\frac{2r}{r-1}\le4.
\]
For $1\le r<2$, the sum is at most $1$.
Moreover, $1-e^{-v}\le v$ gives
\[
 \sum_{n>r}\frac{1-e^{-|z|^2/(2n)}}n
 \le\frac{|z|^2}{2}\sum_{n>r}\frac1{n^2}
 \le C\frac{|z|^2}{r}\le C.
\]
We can therefore replace $e^{-|z|^2/(2n)}$ in the sum by
$\one_{\{n>r\}}$ at a uniformly bounded cost. Thus
\[
 R_{1/N}(z)=\frac1\pi\sum_{r<n\le N}\frac1n+O(1)
 =\frac1\pi\left[\log\frac Nr\right]_++O(1),
\]
including the case $r\ge N$. This proves \eqref{spec:green-log}.
\end{proof}

\begin{lemma}\label{spec:green-diff}
Fix $q>1$. On $\ell^2(E)$ let $\Delta_N=R_{1/N}-R_{q/N}$
and write $\Delta_N(z)=\Delta_N(0,z)$ for its convolution kernel.
There is a constant $C_q$ such that, for all $N\ge2$ and $z\in E$,
\begin{equation}\label{spec:d-bound}
 0\le\Delta_N(z)\le\Delta_N(0)\le C_q.
\end{equation}
For every $\varepsilon>0$,
\begin{equation}\label{spec:d-limit}
 \sup_{\substack{z\in E\\|z|\le2N^{(1-\varepsilon)/2}}}
 \left|\Delta_N(z)-\frac{\log q}{\pi}\right|
 \longrightarrow0.
\end{equation}
The operator $\Delta_N$ is nonnegative and self-adjoint,
with norm at most $N$.
\end{lemma}

\begin{proof}
For $n\ge1$ and $z\in E$,
\[
\begin{aligned}
 p_{2n}(z)
 &=\sum_{y\in\Z^2}p_n(y)p_n(z-y)\le
 \left(\sum_y p_n(y)^2\right)^{1/2}
 \left(\sum_y p_n(z-y)^2\right)^{1/2}
 =p_{2n}(0).
\end{aligned}
\]
Multiplying by $e^{-n/N}-e^{-qn/N}\ge0$ and summing gives
$0\le\Delta_N(z)\le\Delta_N(0)$.

By \eqref{spec:lclt} and $1-e^{-v}\le v$,
\[
 \left|p_{2n}(z)-\frac1{\pi n}\right|
 \le
 \left|p_{2n}(z)-\frac1{\pi n}e^{-|z|^2/(2n)}\right|
 +\frac1{\pi n}\left(1-e^{-|z|^2/(2n)}\right)
 \le C\frac{1+|z|^2}{n^2}.
\]
Using the identity
\[
 \sum_{n\ge1}\frac{e^{-n/N}-e^{-qn/N}}n
 =\log\frac{1-e^{-q/N}}{1-e^{-1/N}}
\]
and the bound
$e^{-n/N}-e^{-qn/N}\le C_q\min\{n/N,1\}$, we obtain
\[
 \Delta_N(z)
 -\frac1\pi\log\frac{1-e^{-q/N}}{1-e^{-1/N}}
 =
 \sum_{n\ge1}
 \bigl(e^{-n/N}-e^{-qn/N}\bigr)
 \left(p_{2n}(z)-\frac1{\pi n}\right).
\]
Hence,
\[
 \left|\Delta_N(z)
 -\frac1\pi\log\frac{1-e^{-q/N}}{1-e^{-1/N}}\right|
 \le C_q(1+|z|^2)\frac{\log N}{N}.
\]
The logarithmic term tends to $\log q/\pi$ as $N\to\infty$
and is bounded for $N\ge2$.
Taking $z=0$ proves \eqref{spec:d-bound}.
For $|z|\le2N^{(1-\varepsilon)/2}$, the error bound is
$O(N^{-1}\log N+N^{-\varepsilon}\log N)$,
which tends to zero. This proves \eqref{spec:d-limit}.

Finally, since $0\le P\le I$, \eqref{spec:operators1} gives
\[
 0\le R_{1/N}-R_{q/N}\le R_{1/N},
 \qquad
 \|R_{1/N}-R_{q/N}\|
 \le(e^{1/N}-1)^{-1}\le N.
\]
The difference is also self-adjoint, proving the last assertion.
\end{proof}

\subsubsection{Sums of $h$ over balls and operator truncation}

The mass of $h$ in the diffusive ball grows as $(\log N)^{a+1}$.
After normalization, its distribution over logarithmic radii has
a finite limit. We use this limit in the Green kernel approximation
\eqref{spec:HS-limit}. We also estimate the error of truncation to
the ball, both for $H_{1/N}$ and at the finer scale needed for
$H_{1/N}-H_{q/N}$.

\begin{lemma}\label{spec:measure-convergence}
For every $F\in C([0,1])$,
\begin{equation}\label{spec:measure-limit}
 \frac{2^{a+1}}{\pi(\log N)^{a+1}}
 \sum_{\substack{x\in E\\|x|\le\sqrt N}}
 h(x)F\left(\frac{2\log(|x|\vee1)}{\log N}\right)
 \longrightarrow
 \int_0^1 F(u)u^a\,du.
\end{equation}
\end{lemma}

\begin{proof}
For $r\ge2$, set $A(r)=\#\{x\in E:|x|\le r\}$ and
$f(r)=(\log r)^a/r^2$. Since $A(r)=\pi r^2/2+O(r)$,
summation by parts gives
\[
 \sum_{\substack{x\in E\\2\le|x|\le R}}f(|x|)
 =\pi\int_2^R rf(r)\,dr+O(1)
 =\frac{\pi}{a+1}(\log R)^{a+1}+O(1).
\]
The error is bounded because $Rf(R)$ is bounded and
$\int_2^\infty r|f'(r)|\,dr<\infty$. By \eqref{spec:h},
for every $\varepsilon>0$ we have $|h(x)-f(|x|)|\le\varepsilon f(|x|)$
outside a fixed ball. The contribution of the ball is bounded
independently of $R$. Taking $R=N^{v/2}$ therefore gives
\[
 \frac{2^{a+1}}{\pi(\log N)^{a+1}}
 \sum_{\substack{x\in E\\|x|\le N^{v/2}}} h(x)
 \longrightarrow \frac{v^{a+1}}{a+1}
 =\int_0^v u^a\,du,\qquad 0\le v\le1,
\]
where the case $v=0$ follows directly. This proves
\eqref{spec:measure-limit} for indicators of $[0,v]$ and hence
for step functions. The case $v=1$ bounds the total mass, so
uniform approximation gives the result for continuous $F$.
\end{proof}

For the operator estimates, set
\begin{equation}\label{spec:radial-measures}
 \mathcal D_N=\{x\in E:|x|\le\sqrt N\}.
\end{equation}

Write $A_{ii},A_{io},A_{oi},A_{oo}$ for the blocks of an operator
$A$ on $\ell^2(E)$ corresponding to $\mathcal D_N$ (inside)
and $E\setminus\mathcal D_N$ (outside). We extend $A_{ii}$
by zero and denote the extension by $A_{ii}\oplus0$.

\begin{lemma}\label{spec:tails}
For $H=H_{1/N}$, as $N\to\infty$,
\begin{gather}
 \|H_{ii}\|=O((\log N)^{a+2}),\quad
 \|H_{oo}\|=O((\log N)^a),\quad
 \|H_{io}\|=O((\log N)^{a+1}), \label{spec:h-blocks}\\
 \|H-(H_{ii}\oplus0)\|=O((\log N)^{a+1}). \label{spec:h-trunc}
\end{gather}
For fixed $q>1$, put
\begin{equation}\label{spec:difference-operator}
 D_q=H_{1/N}-H_{q/N}
 =M_{\sqrt h}(R_{1/N}-R_{q/N})M_{\sqrt h}.
\end{equation}
Then
\begin{gather}
 \|D_q\|=O((\log N)^{a+1}),\qquad
 \|D_{q,io}\|=O((\log N)^{a+1/2}), \label{spec:d-blocks}\\
 \|D_q-(D_{q,ii}\oplus0)\|=o((\log N)^{a+1}). \label{spec:d-trunc}
\end{gather}
\end{lemma}

\begin{proof}
Write $A=M_{\sqrt h}KM_{\sqrt h}$, taking $(K,b)=(R_{1/N},1)$
for $H$ and $(K,b)=(\Delta_N,0)$ for $D_q$. In both cases
$0\le K\le NI$ and $K(0)=O((\log N)^b)$ by
Lemmas~\ref{spec:basic}, \ref{spec:green} and~\ref{spec:green-diff}.
By \eqref{spec:measure-limit} and \eqref{spec:h},
\[
 \begin{aligned}
 \|A_{ii}\|&\le\operatorname{Tr} A_{ii}
 =K(0)\sum_{x\in\mathcal D_N}h(x)=O((\log N)^{a+1+b}),\\
 \|A_{oo}\|&\le N\sup_{x\notin\mathcal D_N}h(x)=O((\log N)^a).
 \end{aligned}
\]
Applying Cauchy--Schwarz to $A^{1/2}f,A^{1/2}g$ with $f,g$ supported
inside and outside $\mathcal D_N$, respectively, gives
\begin{equation}\label{spec:positive-block}
 \|A_{io}\|^2\le\|A_{ii}\|\,\|A_{oo}\|.
\end{equation}
Thus $\|A_{io}\|=O((\log N)^{a+(1+b)/2})$. The remaining bounds
follow from $\|A-(A_{ii}\oplus0)\|\le2\|A_{io}\|+\|A_{oo}\|$.
\end{proof}

\subsubsection{The spectrum on logarithmic distance scales}\label{spec:log-radii}
For sites on different logarithmic scales the larger radius
determines their separation to leading order. The Green estimate
\eqref{spec:green-log} therefore suggests a kernel depending only
on the larger logarithmic radius. We justify this approximation
in Hilbert--Schmidt norm.
For $x\in\mathcal D_N$, write
\[
  u_N(x)=\frac{2\log(|x|\vee1)}{\log N},
\]
and put $k(u,v)=1-\max(u,v)$ for $u,v\in[0,1]$.
To study the largest eigenvalue of $H_{1/N}$ and its
eigenvector, define
\begin{equation}\label{spec:limit-operator}
  (\mathcal T_aF)(u)
  =\int_0^1 k(u,v)F(v)v^a\,dv
  \quad\text{on }L^2([0,1],u^a\,du).
\end{equation}
The operator $\mathcal T_a$ is compact, nonnegative and self-adjoint.
Let $\phi$ be its principal eigenfunction with $\phi(0)=1$.
For $r\in\mathcal D_N$ define
\begin{equation}
e_N^\circ(r)
=
\frac{\sqrt{h(r)}\,\phi(u_N(r))}
{\left(
  \sum_{\substack{w\in E\\|w|\le\sqrt N}}
  h(w)\phi(u_N(w))^2
\right)^{1/2}},
\qquad |r|\le\sqrt N,
\label{e-approximation}
\end{equation}
with $e_N^\circ(r)=0$ outside this ball.

\begin{proposition}\label{spec:eigenpairs}
Let $\lambda_j(H_{1/N})$ be the positive eigenvalues of $H_{1/N}$
in nonincreasing order, counted with multiplicity. For $\alpha=-1/(a+2)$,
let $j_{\alpha,j}$ be the $j$th positive zero of $J_\alpha$.
For each fixed integer $j\ge1$,
\begin{equation}\label{spec:index-limit}
 \frac{2^{a+1}}{(\log N)^{a+2}}\lambda_j(H_{1/N})
 \longrightarrow \mu_j
 :=\left(\frac{2}{(a+2)j_{\alpha,j}}\right)^2 .
\end{equation}
In particular, \eqref{spec:b-leading} holds and there exists
$c>0$ such that, for all sufficiently large $N$,
\[
  \lambda_1(H_{1/N})-\lambda_2(H_{1/N})
  \ge c(\log N)^{a+2}.
\]
Let $e_N$ be the nonnegative unit principal eigenvector
of $H_{1/N}$. For $e_N^\circ$ defined in
\eqref{e-approximation},
\begin{equation}\label{spec:eigenvector-weighted}
  \|e_N-e_N^\circ\|_{\ell^2(E)}
  \xrightarrow{N\to\infty}0.
\end{equation}
\end{proposition}

\begin{proof}
Let $\mu_1$ be the largest eigenvalue of $\mathcal T_a$.
Since $k(u,v)>0$ for $u,v<1$, the Perron--Frobenius
theorem for compact integral operators implies that
$\mu_1$ is simple and has a positive eigenfunction
$\phi$ on $[0,1)$ with $\phi(0)=1$.
Differentiating $\mathcal T_a\phi=\mu_1\phi$ shows that
$\phi\in C^1[0,1]$ and
\begin{equation}\label{spec:ODE}
  \phi''(u)+\mu_1^{-1}u^a\phi(u)=0,
  \qquad 0<u<1,
  \qquad\phi'(0)=0,\qquad\phi(1)=0.
\end{equation}

Recall $\alpha,z_a,\kappa_a$ from
\eqref{spec:constants}, and define
\[
  \widetilde J_\alpha(z)
  =\Gamma(\alpha+1)(z/2)^{-\alpha}J_\alpha(z),
  \qquad\widetilde J_\alpha(0)=1.
\]
The solution of \eqref{spec:ODE} satisfying
$\phi(0)=1$ and $\phi'(0)=0$ is
\[
  \phi(u)=\widetilde J_\alpha\left(
    \frac{2}{(a+2)\sqrt{\mu_1}}u^{(a+2)/2}
  \right).
\]
Since $\phi(u)>0$ for $0\le u<1$ and $\phi(1)=0$,
we have $2/((a+2)\sqrt{\mu_1})=z_a$.
Thus
\begin{equation}\label{spec:phi}
  \mu_1=\kappa_a^{-1},\qquad
  \phi(u)=\widetilde J_\alpha
    \bigl(z_a u^{(a+2)/2}\bigr).
\end{equation}
For any positive eigenvalue $\mu$ the same differentiation gives
\eqref{spec:ODE} with $\mu_1$ replaced by $\mu$. A nonzero solution
has nonzero value at zero, by uniqueness for the integral equation
\[
 f(u)=f(0)-\mu^{-1}\int_0^u(u-v)v^af(v)\,dv .
\]
Here $v^a$ is integrable at zero. After normalization the Bessel
formula above therefore applies to every eigenfunction. Conversely,
each positive zero gives a solution of the boundary problem, and two
integrations recover $\mathcal T_a f=\mu f$. Thus the positive
eigenvalues are precisely the simple numbers $\mu_j$ in
\eqref{spec:index-limit}, in decreasing order.

\paragraph{Reduction to a radial kernel.}
We next compare $2^{a+1}H_{ii}/(\log N)^{a+2}$
with the operator $\widehat H_N$ defined on
$\ell^2(\mathcal D_N)$ by the kernel
\[
  \frac{2^{a+1}}{\pi(\log N)^{a+1}}
  \sqrt{h(x)h(y)}\,k(u_N(x),u_N(y)).
\]
The operator $\widehat H_N$ is nonnegative and self-adjoint.
The squared Hilbert--Schmidt norm of their difference
is $2^{2a+2}/\pi^2$ times the expression on the left
below. We prove that
\begin{equation}\label{spec:HS-limit}
  \frac1{(\log N)^{2a+2}}
  \sum_{x,y\in\mathcal D_N}h(x)h(y)
  \left|
    \frac{\pi R_{1/N}(x-y)}{\log N}
    -k(u_N(x),u_N(y))
  \right|^2
  \xrightarrow{N\to\infty}0.
\end{equation}
Set
\[
 p_{N,x}=\frac{2^{a+1}h(x)}{\pi (\log N)^{a+1}},\qquad
 \nu_N=\sum_{x\in\mathcal D_N}p_{N,x}\,\delta_{u_N(x)} .
\]
By \eqref{spec:measure-limit}, $\nu_N$ converges weakly to the
atomless measure $\nu(du)=u^a\,du$ on $[0,1]$.
Fix $\varepsilon>0$. On $|u_N(x)-u_N(y)|>\varepsilon$ the smaller
of $|x|\vee1$ and $|y|\vee1$ is at most $N^{-\varepsilon/2}$
times the larger. Hence
\[
 \log(1+|x-y|^2)=(\log N)\max\{u_N(x),u_N(y)\}+O(1)
\]
uniformly there, and \eqref{spec:green-log} bounds the absolute
difference in \eqref{spec:HS-limit} by $C/\log N$. On the remaining
strip it is bounded by a constant. Since $\nu_N\otimes\nu_N$
converges weakly to $\nu\otimes\nu$, the limsup of the squared
Hilbert--Schmidt error is bounded by
\[
 C(\nu\otimes\nu)\{(u,v):|u-v|\le\varepsilon\}.
\]
The diagonal has zero mass, so letting $\varepsilon\downarrow0$
proves \eqref{spec:HS-limit}.

By \eqref{spec:h-trunc}, restoring the outer blocks costs
$O(1/\log N)$ after rescaling. Since the Hilbert--Schmidt norm
bounds the operator norm, \eqref{spec:HS-limit} gives
\begin{equation}\label{spec:operator-approx}
 \left\|\frac{2^{a+1}}{(\log N)^{a+2}}H_{1/N}
          -(\widehat H_N\oplus0)\right\|\longrightarrow0.
\end{equation}

\paragraph{Factorization on a fixed space.}
With the weights just defined, introduce
$U_N:\ell^2(\mathcal D_N)\to L^2([0,1],dt)$ by
\[
 (U_N f)(t)=\sum_{x\in\mathcal D_N}
 \sqrt{p_{N,x}}\,\one_{\{u_N(x)\le t\}}f(x).
\]
The identity
\[
 k(u,v)=\int_0^1\one_{\{u\le t\}}\one_{\{v\le t\}}\,dt
\]
gives $\widehat H_N=U_N^*U_N$. In the reverse order, $U_NU_N^*$ has
kernel
\[
 K_N(s,t)=\sum_{u_N(x)\le\min(s,t)}p_{N,x}
 \longrightarrow \frac{\min(s,t)^{a+1}}{a+1}.
\]
The sum is over $\mathcal D_N$. Convergence is uniform on $[0,1]^2$,
since \eqref{spec:measure-limit} gives weak convergence of the
underlying finite measures to $u^a\,du$, whose distribution function
is continuous. Indeed, a finite partition on which its increments are
small reduces the assertion by monotonicity to convergence at the
partition points.

Define $U:L^2([0,1],u^a\,du)\to L^2([0,1],dt)$ by
$Uf(t)=\int_0^t f(u)u^a\,du$. The limiting kernel is that of $UU^*$,
and $U^*U=\mathcal T_a$. Thus $U_NU_N^*\to UU^*$ in Hilbert--Schmidt
norm. The two products of a compact operator and its adjoint have
the same nonzero eigenvalues, counting multiplicities. The min--max
principle, first on $L^2([0,1],dt)$ and then in
\eqref{spec:operator-approx}, proves \eqref{spec:index-limit}.
In particular,
\begin{equation}\label{spec:eigenvalue-limit}
 \frac{2^{a+1}}{(\log N)^{a+2}}\lambda_1(H_{1/N})\to\mu_1=\kappa_a^{-1}.
\end{equation}
Since $\mu_1>\mu_2$, for some $\gamma>0$ and all sufficiently large
$N$,
\begin{equation}\label{spec:second-eigenvalue-gap}
 \frac{2^{a+1}}{(\log N)^{a+2}}\lambda_2(H_{1/N})\le\mu_1-\gamma .
\end{equation}

\paragraph{Recovery of the lattice eigenvector.}
We now show that \(e_N^\circ\) is an approximate eigenvector of \(\widehat H_N\) with eigenvalue \(\mu_1\). Set \( I=\int_0^1u^a\phi(u)^2\,du>0. \)
By \eqref{spec:measure-limit}
\[
  \frac{2^{a+1}}{\pi(\log N)^{a+1}}
  \sum_{x\in\mathcal D_N}h(x)\phi(u_N(x))^2
  \xrightarrow{N\to\infty}I.
\]
For the continuous functions $v\mapsto k(u,v)\phi(v)$,
\eqref{spec:measure-limit} gives
\[
  \sup_{u\in[0,1]}
  \left|
  \frac{2^{a+1}}{\pi(\log N)^{a+1}}
  \sum_{y\in\mathcal D_N}h(y)
  k(u,u_N(y))\phi(u_N(y))
  -\mu_1\phi(u)
  \right|\xrightarrow{N\to\infty}0,
\]
where uniformity in $u\in[0,1]$ follows from the compactness of $[0,1]$ and the bound $|k(u,v)-k(u',v)|\le|u-u'|$. By \eqref{e-approximation}, these limits imply
\[
  \|(\widehat H_N-\mu_1)e_N^\circ\|_{\ell^2(\mathcal D_N)}
  \xrightarrow{N\to\infty}0.
\]
Together with \eqref{spec:operator-approx}, this also gives
\begin{equation}\label{spec:approx-eigen}
  \left\|
  \left(\frac{2^{a+1}}{(\log N)^{a+2}}H_{1/N}
        -\mu_1\right)e_N^\circ
  \right\|_{\ell^2(E)}\xrightarrow{N\to\infty}0.
\end{equation}
Let $A_N=2^{a+1}H_{1/N}/(\log N)^{a+2}$ and decompose
$e_N^\circ=\theta_N e_N+w_N$ with $w_N\perp e_N$. Since $e_N^\circ$ and $e_N$ are
nonnegative, $0\le\theta_N\le1$. On $e_N^\perp$,
$\mu_1-A_N\ge\gamma\,\mathrm{Id}$ by \eqref{spec:second-eigenvalue-gap}.
Orthogonal projection of the residual gives
\begin{equation}\label{calc:radial-projection-error}
 \|e_N^\circ-e_N\|_2
 \le\sqrt2\,\|w_N\|_2
 \le \frac{\sqrt2}{\gamma}\|(A_N-\mu_1)e_N^\circ\|_2=o(1).
\end{equation}
The first inequality uses $1-\theta_N\le1-\theta_N^2$.
This proves \eqref{spec:eigenvector-weighted}.
\end{proof}

\begin{proposition}\label{prop:normalization}
For $I=\int_0^1u^a\phi(u)^2\,du$ and $J=\int_0^1u^a\phi(u)\,du$,
\begin{equation}\label{spec:pohozaev}
 \kappa_a J^2=\frac{\phi'(1)^2}{\kappa_a}=(a+2)I .
\end{equation}
\end{proposition}
\begin{proof}
Integrating \eqref{spec:ODE} with $\mu_1^{-1}=\kappa_a$ gives
$-\phi'(1)=\kappa_a J$. Multiplying the same equation by
$2u\phi'-\phi$ and integrating by parts gives
\[
 \kappa_a(a+2)I
 =\left[u(\phi')^2-\phi\phi'+\kappa_a u^{a+1}\phi^2\right]_0^1
 =\phi'(1)^2.
\]
The boundary terms simplify since $a>-1$, $\phi\in C^1[0,1]$,
$\phi'(0)=0$ and $\phi(1)=0$.
\end{proof}

The factor $a+2$ in \eqref{spec:pohozaev} determines both the slope
of the spectral window and the squared mass of the interaction
profile. We compute the slope first.

\subsubsection{Proof of the critical-window asymptotics}
\begin{proof}[Proof of Theorem~\ref{spec:main}]
Lemma~\ref{spec:basic} gives a unique $\beta_N(q)>0$
satisfying \eqref{spec:tuning}.
By Lemma~\ref{spec:second-moment-growth}, this condition
is equivalent to $\lambda_{\beta_N(q)}=q/N$.
Proposition~\ref{spec:eigenpairs} proves
\eqref{spec:b-leading}.

For \eqref{spec:b-window}, first fix $q>1$ and recall
$D_q=H_{1/N}-H_{q/N}$ from \eqref{spec:difference-operator}.
By \eqref{spec:d-blocks} and Proposition~\ref{spec:eigenpairs},
$\|D_q\|$ divided by the gap between the first two eigenvalues of
$H_{1/N}$ is $O(1/\log N)$. Thus the leading eigenvalue shift is
determined by a single quadratic form. We evaluate it first at
$e_N^\circ$, using $I$ and $J$ from Proposition~\ref{prop:normalization}.

Since $\phi(1)=0$, for any $\varepsilon>0$ we can choose
$\delta\in(0,1)$ with $\sup_{u\in[1-\delta,1]}\phi(u)<\varepsilon$.
By \eqref{spec:d-limit}, for all sufficiently large $N$,
\[
 \left|\Delta_N(x-y)-\frac{\log q}{\pi}\right|
 <\varepsilon
 \qquad\text{when}\qquad
 |x|,|y|\le N^{(1-\delta)/2}.
\]
For every remaining pair in $\mathcal D_N^2$,
at least one of $\phi(u_N(x))$ and $\phi(u_N(y))$
is less than $\varepsilon$, while
\eqref{spec:d-bound} bounds
$|\Delta_N(x-y)-\log q/\pi|$ uniformly.
Equation~\eqref{spec:measure-limit} with $F\equiv1$
therefore gives
\begin{equation}\label{spec:quadratic-kernel-error}
 \frac1{(\log N)^{2a+2}}
 \sum_{x,y\in\mathcal D_N}
 h(x)h(y)\phi(u_N(x))\phi(u_N(y))
 \left|\Delta_N(x-y)-\frac{\log q}{\pi}\right|
\le C\varepsilon
\end{equation}
for all sufficiently large $N$, with $C$ independent of
$\varepsilon$, $\delta$ and $N$.

Using \eqref{spec:quadratic-kernel-error} to replace $\Delta_N(x-y)$ with $\frac{\log q}{\pi}$ and applying
\eqref{spec:measure-limit} with $F=\phi$ and $F=\phi^2$,
we obtain
\[
\begin{aligned}
 \frac{\langle e_N^\circ,D_q e_N^\circ\rangle}
      {(\log N)^{a+1}}
 &=
 \frac{\log q}{\pi(\log N)^{a+1}}
 \frac{
 \left(\displaystyle\sum_{x\in\mathcal D_N}
 h(x)\phi(u_N(x))\right)^2}
 {\displaystyle\sum_{x\in\mathcal D_N}
 h(x)\phi(u_N(x))^2}
 +o(1)\xrightarrow{N\to\infty}
 \frac{\log q}{2^{a+1}}\frac{J^2}{I}.
\end{aligned}
\]
Moreover, \eqref{spec:d-blocks} and
\eqref{spec:eigenvector-weighted} give
\[
 \left|
 \langle e_N,D_q e_N\rangle
 -\langle e_N^\circ,D_q e_N^\circ\rangle
 \right|
 \le
 2\|D_q\|\,
 \|e_N-e_N^\circ\|_{\ell^2(E)}
 =o((\log N)^{a+1}).
\]
Consequently,
\begin{equation}\label{spec:quadratic-shift}
 \frac{\langle e_N,D_q e_N\rangle}{(\log N)^{a+1}}
 \xrightarrow{N\to\infty}
 \frac{\log q}{2^{a+1}}\frac{J^2}{I}.
\end{equation}

Let $g_N$ be the gap between the largest two eigenvalues of $H_{1/N}$.
Write a unit principal eigenvector of $H_{q/N}$ as
$v=\theta e_N+w$ with $\theta\ge0$ and $w\perp e_N$.
Then $\|v-e_N\|\le\sqrt2\|w\|$ and
$\langle v,H_{1/N}v\rangle\le\|H_{1/N}\|-g_N\|w\|^2$.
Testing $H_{q/N}=H_{1/N}-D_q$ at $e_N$ and $v$ gives
\begin{equation}\label{spec:eigen-shift}
\begin{aligned}
 0&\le\|H_{q/N}\|-\|H_{1/N}\|+\langle e_N,D_qe_N\rangle\\
  &\le 2\sqrt2\,\|D_q\|\|w\|-g_N\|w\|^2
   \le 2\|D_q\|^2/g_N=O((\log N)^a).
\end{aligned}
\end{equation}
Here we bounded the difference of the two quadratic forms of $D_q$
by $2\|D_q\|\|v-e_N\|$, completed the square and used
Proposition~\ref{spec:eigenpairs} and \eqref{spec:d-blocks}.
Combining \eqref{spec:quadratic-shift},
\eqref{spec:eigen-shift} and \eqref{spec:pohozaev}
with \eqref{spec:b-leading} proves
\eqref{spec:b-window} for $q>1$.

For fixed $0<q<1$, set $M=N/q$ and $r=1/q>1$.
Applying the result proved above with parameters
$M$ and $r$ gives
\[
\begin{aligned}
 \frac{\|H_{1/N}\|}{\|H_{q/N}\|}
 &=
 \frac{\|H_{r/M}\|}{\|H_{1/M}\|}=
 1+\frac{(a+2)\log q}{\log(N/q)}
 +o((\log N)^{-1}).
\end{aligned}
\]
Taking reciprocals and using
$1/\log(N/q)=1/\log N+O((\log N)^{-2})$ gives
\eqref{spec:b-window} for $0<q<1$. For $q=1$ the ratio is one.

We now derive the assertions involving $\beta_N(q)$
and $B_\lambda^\beta$.
Since $0\le h\le1$,
\[
 \beta^2h\le V_\beta\le\beta^2e^{\beta^2}h.
\]
Pointwise comparison of the nonnegative kernels gives
\begin{equation}\label{spec:nonlinear-compare}
 \beta^2\|H_\lambda\|
 \le\rho(B_\lambda^\beta)
 \le\beta^2e^{\beta^2}\|H_\lambda\|.
\end{equation}
At $\beta=\beta_N(q)$, this implies
\[
 \frac{e^{-\beta_N(q)^2}}{\|H_{q/N}\|}
 \le\beta_N(q)^2
 \le\frac1{\|H_{q/N}\|}.
\]
By \eqref{spec:b-leading} and \eqref{spec:b-window},
$\beta_N(q)^2=O((\log N)^{-(a+2)})$.
Hence
\begin{equation}\label{spec:nonlinear-root}
 \beta_N(q)^2
 =
 \frac1{\|H_{q/N}\|}
 \left(1+O((\log N)^{-(a+2)})\right).
\end{equation}

Since $a+2>1$, the relative error in
\eqref{spec:nonlinear-root} is $o((\log N)^{-1})$.
Together with \eqref{spec:b-leading} and
\eqref{spec:b-window}, this proves
\eqref{spec:beta-leading} and \eqref{spec:beta-window}.
Finally, \eqref{spec:nonlinear-compare} and
\eqref{spec:nonlinear-root} give
\[
\begin{aligned}
 \rho(B_{z/N}^{\beta_N(q)})
 &=
 \frac{\|H_{z/N}\|}{\|H_{q/N}\|}
 \left(1+O((\log N)^{-(a+2)})\right)\\
 &=
 1-\frac{(a+2)\log(z/q)}{\log N}
 +o((\log N)^{-1}),
\end{aligned}
\]
which proves \eqref{spec:rho-window}.

Since
$q\mapsto(\log N)(1-\|H_{q/N}\|/\|H_{1/N}\|)$
is nondecreasing and its pointwise limit
$(a+2)\log q$ is continuous,
\eqref{spec:b-window} holds locally uniformly.
The local uniformity in \eqref{spec:b-window},
together with \eqref{spec:nonlinear-compare},
makes the error bound in \eqref{spec:nonlinear-root}
uniform. Hence
\eqref{spec:beta-leading}--\eqref{spec:rho-window}
hold uniformly for $z,q$ in any fixed compact
interval $[c,C]\subset(0,\infty)$.
\end{proof}

\subsubsection{The resonant part of the inverse}

We combine \eqref{spec:rho-window} with the spectral
gap in Proposition~\ref{spec:eigenpairs} to prove
the inverse approximation \eqref{spec:principal-limit}.

\begin{theorem}\label{spec:principal-resolvent}
Fix $q>0$ and write
\[
 B_N(z)=B_{z/N}^{\beta_N(q)},
 \qquad
 \rho_N(z)=\rho(B_N(z)),
 \qquad z>0.
\]
Let $e_N(z)$ be the nonnegative unit principal eigenvector of $B_N(z)$
and let $\Pi_z$ be the orthogonal projection onto its span.
Then, locally uniformly for $z>q$,
\begin{equation}\label{spec:principal-limit}
 \left\|
 \frac{(I-B_N(z))^{-1}}{\log N}
 -\frac{\Pi_q}{(a+2)\log(z/q)}
 \right\|_{\ell^2(E)\to\ell^2(E)}
 \xrightarrow{N\to\infty}0.
\end{equation}
\end{theorem}

\begin{proof}
Write $\beta=\beta_N(q)$. By \eqref{spec:tuning} and
\eqref{spec:nonlinear-compare}, $\rho_N(q)=1$ and
$\beta^2\|H_{q/N}\|\le1$. Comparing nonnegative kernels as in
\eqref{spec:nonlinear-compare} gives
\[
 \|B_N(q)-\beta^2H_{q/N}\|
 \le \beta^2(e^{\beta^2}-1)\|H_{q/N}\|
 \le e^{\beta^2}-1=o(1).
\]
By Proposition~\ref{spec:eigenpairs} at $N/q$ and
\eqref{spec:beta-leading}, the gap between the two largest
eigenvalues of $\beta^2 H_{q/N}$ exceeds $2\gamma$ for some
$\gamma>0$ and all large $N$. The min--max principle gives
$\lambda_2(B_N(q))\le1-2\gamma+o(1)\le1-\gamma$.
Since $P^n\ge0$ as a quadratic form, \eqref{spec:operators1} gives
\[
 0\le B_N(z)\le e^{-(z-q)/N}B_N(q),\qquad z>q.
\]
Hence $\rho_N(z)<1$ and $\lambda_2(B_N(z))\le1-\gamma$.

To compare the principal eigenvectors, apply \eqref{spec:d-blocks}
at $N/q$ with parameter $z/q$. Entrywise comparison gives
\[
 \|B_N(z)-B_N(q)\|
 \le\beta^2e^{\beta^2}\|H_{z/N}-H_{q/N}\|
 =O((\log N)^{-1}).
\]
Projecting $(I-B_N(z))e_N(q)=(B_N(q)-B_N(z))e_N(q)$ onto
$e_N(z)^\perp$ as in \eqref{calc:radial-projection-error} gives
\[
 \|e_N(z)-e_N(q)\|_2
 \le\frac{\sqrt2}{\gamma}\|B_N(q)-B_N(z)\|
 =O((\log N)^{-1}).
\]
By the spectral gap,
\[
 \left\|(I-B_N(z))^{-1}-\frac{\Pi_z}{1-\rho_N(z)}\right\|
 \le\frac1\gamma .
\]
Set $c=(a+2)\log(z/q)$. By \eqref{spec:rho-window},
$(\log N)(1-\rho_N(z))\to c>0$. Using
$\|\Pi_z-\Pi_q\|\le2\|e_N(z)-e_N(q)\|_2$, we obtain
\begin{equation}\label{calc:principal-resolvent-error}
 \left\|\frac{(I-B_N(z))^{-1}}{\log N}-\frac{\Pi_q}{c}\right\|
 \le\left|\frac1{(\log N)(1-\rho_N(z))}-\frac1c\right|
 +\frac{\|\Pi_z-\Pi_q\|}{c}+\frac1{\gamma\log N}
 \longrightarrow0.
\end{equation}
On $[z_0,T]\subset(q,\infty)$, the first term tends to zero uniformly
by \eqref{spec:rho-window}, since $c\ge(a+2)\log(z_0/q)>0$.
The projection estimate is uniform as well, since
$0\le B_N(q)-B_N(z)\le B_N(q)-B_N(T)$ in quadratic-form order.
This proves \eqref{spec:principal-limit}.
\end{proof}

\subsection{The relative-coordinate resolvent}
\label{rel:section}
\label{rel:definitions}
\label{intro:proof-relative}

Fix $q>0$ and set $\beta_N=\beta_N(q)$. Recall the weighted
difference transition $T_\beta=P M_{1+V_\beta}$ from
Lemma~\ref{spec:second-moment-growth}. We use the notation of
Theorem~\ref{spec:principal-resolvent},
\begin{equation}\label{intro:scaled-pair-operator}
 B_N(z):=B_{z/N}^{\beta_N},
 \qquad
 \rho_N(z):=\rho(B_N(z)),
 \qquad z>0.
\end{equation}
By \eqref{eq:tuning} and Lemma~\ref{spec:second-moment-growth},
$\rho_N(q)=1$ and $\rho_N(z)<1$ for $z>q$.
To obtain the continuum resolvent, we take the Laplace transform
on the time grid $t=m/N$. The factor $1/N$ is the time step.
For $z>q$, summing the geometric series gives
\[
 \frac1N\sum_{m\ge0}e^{-zm/N}T_{\beta_N}^{\,m}
 =\frac{e^{z/N}}N(e^{z/N}I-T_{\beta_N})^{-1}.
\]
The sum of the entries in the row at the origin is
$N^{-1}\mathcal L_{\beta_N}(z/N)$. To separate the free motion
from the interaction, put $\lambda=z/N$ and
\begin{equation}\label{intro:free-resolvent}
 G_\lambda:=(e^\lambda I-P)^{-1}.
\end{equation}
Applying \eqref{spec:transfer-factorization} at $\beta_N$ gives
\begin{equation}\label{intro:relative-resolvent-identity}
\begin{aligned}
 (e^\lambda I-T_{\beta_N})^{-1}
 ={}G_\lambda+R_\lambda M_{\sqrt{V_{\beta_N}}}
 (I-B_N(z))^{-1}
 M_{\sqrt{V_{\beta_N}}}G_\lambda,
 \qquad \lambda=\frac zN.
\end{aligned}
\end{equation}
The second term sums repeated interactions of one pair, including
the free motion before and after them.

For two positions $x_i,x_j$ with $r=x_i-x_j\in E$, the rescaled
relative coordinate is $d_N(x_i-x_j)/\sqrt2=r/\sqrt N$. The difference walk has one-step
covariance $I$, so the limiting Brownian generator is $\Delta/2$.
The cells $C_{N,r}^{\rm rel}=2^{-1/2}C_{N,r}$ from
\eqref{intro:cells} partition $\R^2$ and have area $2/N$. Hence
the map $J_N^{\rm rel}:\ell^2(E)\to L^2(\R^2)$ defined by
\[
 (J_N^{\rm rel}f)(x)=\sqrt{N/2}\,f(r),
 \quad x\in C_{N,r}^{\rm rel},
 \qquad
 ((J_N^{\rm rel})^*g)(r)=\sqrt{N/2}\int_{C_{N,r}^{\rm rel}}g(x)\,dx
\]
is an isometry, with adjoint as displayed.
For $z>0$, let $r_z$ be the $L^2(\R^2)$ function given for $x\ne0$
by $r_z(x)=\int_0^\infty e^{-zt}g_t(x)\,dt$, with $g_t$ as in
\eqref{heat-kernel}.

\begin{proposition}
\label{intro:relative-proposition}
Assume \eqref{eq:environment-covariance} and \eqref{eq:tail} with $a>-1$.
Fix $q>0$ and take $\beta_N=\beta_N(q)$ from \eqref{eq:tuning}.
For each $z>q$, the interaction term converges in operator norm on $L^2(\R^2)$.
\[
 \left\|
 \frac1N J_N^{\rm rel}
 \bigl[(e^{z/N}I-T_{\beta_N})^{-1}-G_{z/N}\bigr]
 (J_N^{\rm rel})^*
 -\frac{2\pi}{\log(z/q)}|r_z\rangle\langle r_z|
 \right\|\longrightarrow0.
\]
Consequently,
\begin{equation}\label{rel:resolvent-limit}
 \frac1N J_N^{\rm rel}(e^{z/N}I-T_{\beta_N})^{-1}
 (J_N^{\rm rel})^*
 \longrightarrow\mathcal R_z^q
 \quad\text{strongly on }L^2(\R^2),
\end{equation}
where
\begin{equation}\label{rel:point-resolvent}
 \mathcal R_z^q f
 =r_z*f+\frac{2\pi}{\log(z/q)}r_z\langle r_z,f\rangle.
\end{equation}
Here $|r_z\rangle\langle r_z|$ maps $f$ to
$r_z\langle r_z,f\rangle$.
\end{proposition}

The outer factors in
\eqref{intro:relative-resolvent-identity} lead us to set
\begin{equation}\label{intro:relative-propagation}
 F_N(z)
 :=
 N^{-1/2}J_N^{\rm rel}
 R_{z/N}M_{\sqrt{V_{\beta_N}}}.
\end{equation}
The heat-semigroup representation gives
\begin{equation}\label{rel:free-kernel}
 (z-\Delta/2)^{-1}f
 =
 \int_0^\infty e^{-zt}e^{t\Delta/2}f\,dt
 =
 r_z*f,
 \qquad z>0,\quad f\in L^2(\mathbb R^2).
\end{equation}
We treat the free and interaction terms in
Proposition~\ref{intro:relative-proposition} separately.

\subsubsection{The free-resolvent limit}
\label{rel:green-vector-section}
\label{rel:free-strong-section}

Write $\delta_0=\one_{\{0\}}$ and
$r_{N,z}=(2N)^{-1/2}J_N^{\rm rel}R_{z/N}\delta_0$.
On $C_{N,w}^{\rm rel}$ we have $r_{N,z}(x)=R_{z/N}(w)/2$.
The $L^2$ limit of $r_{N,z}$ enters both the free resolvent
\eqref{rel:free-strong-limit} and the convolution
\eqref{rel:source-convolution}.

\begin{lemma}\label{rel:green-vector-lemma}
For every fixed $z>0$, the rescaled kernel and the free resolvent satisfy
\begin{gather}
  \|r_{N,z}-r_z\|_{L^2(\R^2)}\xrightarrow{N\to\infty}0,
  \label{rel:green-vector-limit}\\
  \frac1N J_N^{\rm rel}G_{z/N}(J_N^{\rm rel})^*
  \xrightarrow[N\to\infty]{\rm strong}
  (z-\Delta/2)^{-1}
  \quad\text{on }L^2(\mathbb R^2).
  \label{rel:free-strong-limit}
\end{gather}
\end{lemma}

\begin{proof}
For $f\in C_c^\infty(\R^2)$, replacing each cell average by
$f(w/\sqrt N)$ costs $O(N^{-1/2})$ since the cells have diameter
$O(N^{-1/2})$ and $N^{-1}\sum_{n\ge1}e^{-zn/N}\le1/z$. Thus
\[
 \int_{\R^2}r_{N,z}(x)f(x)\,dx
 =\frac1N\sum_{n\ge1}e^{-zn/N}
 \sum_{w\in E}p_{2n}(w)f(w/\sqrt N)+O(N^{-1/2}).
\]
Write the sum as an integral over $t>0$ with $n=\lceil Nt\rceil$.
By the central limit theorem the integrand tends to
$e^{-zt}(e^{t\Delta/2}f)(0)$ and is bounded by
$e^{-zt}\|f\|_\infty$. Dominated convergence gives the limit
$\int_{\R^2}r_z(x)f(x)\,dx$.

Convolution and \eqref{spec:lclt} give
\[
 \|r_{N,z}\|_2^2
 =\frac1{2N}\sum_{k\ge2}(k-1)e^{-zk/N}p_{2k}(0)
 =\frac1{2\pi N}\sum_{k\ge2}e^{-zk/N}
 +O\left(\frac{\log N}{N}\right)
 \longrightarrow\frac1{2\pi z}.
\]
The heat semigroup property gives
$\|r_z\|_2^2=\int_0^\infty\int_0^\infty
e^{-z(t+u)}[2\pi(t+u)]^{-1}\,dt\,du=1/(2\pi z)$.
By density, $r_{N,z}$ converges weakly in $L^2$ to $r_z$.
Convergence of the norms proves \eqref{rel:green-vector-limit}.

To deduce \eqref{rel:free-strong-limit}, take $f\in L^1(\R^2)\cap L^2(\R^2)$.
Translating the cells by $w/\sqrt N$ gives
\[
 \left[\frac1N J_N^{\rm rel}R_{z/N}(J_N^{\rm rel})^*f\right](x)
 =\sum_{w\in E}\int_{C_{N,w}^{\rm rel}} r_{N,z}(x-w/\sqrt N)f(y)\,dy .
\]
Since $|y-w/\sqrt N|\le C/\sqrt N$ on this cell, Minkowski's
inequality bounds the $L^2$ distance to $r_z*f$ by
\[
 \|f\|_1\left(\|r_{N,z}-r_z\|_2+
 \sup_{|\eta|\le C/\sqrt N}\|r_z(\cdot-\eta)-r_z\|_2\right)
 \longrightarrow0
\]
by \eqref{rel:green-vector-limit} and continuity of translations.
The bound $N^{-1}\|R_{z/N}\|\le1/z$ extends convergence to
$L^2(\R^2)$ by density.

Finally, \eqref{intro:free-resolvent} and \eqref{spec:operators1}
give $G_\lambda-R_\lambda=(I-P)(e^\lambda I-P)^{-1}$.
Since $0\le P\le I$, this difference has norm at most one.
Replacing $R_{z/N}$ by $G_{z/N}$ therefore costs at most $1/N$
in operator norm, proving \eqref{rel:free-strong-limit} by
\eqref{rel:free-kernel}.
\end{proof}

\subsubsection{The vector in the interaction term}
\label{rel:positive-source-section}
\label{rel:spectral-inputs}
\label{rel:external-norm-section}

To compute the limit of $\sqrt{\log N}\,F_N(z)e_N(z)$, we first
replace $e_N(z)$ by the vector $e_N^\circ$ in \eqref{e-approximation}.

The kernel comparison used in
\eqref{spec:nonlinear-compare}, together with
\eqref{spec:b-leading}--\eqref{spec:beta-leading}
and \eqref{spec:d-blocks}, gives, for every fixed $z>0$,
\begin{equation}\label{rel:linear-eigenvector-comparison}
\begin{aligned}
  \|B_N(z)-\beta_N^2H_{1/N}\|
  &\le
  \beta_N^2(e^{\beta_N^2}-1)\|H_{z/N}\|
  +\beta_N^2\|H_{z/N}-H_{1/N}\|=O((\log N)^{-1}).
\end{aligned}
\end{equation}
For $0<z<1$, the difference estimate follows from
\eqref{spec:d-blocks} with scale $N/z$ and parameter $1/z$.

By the estimates in Proposition~\ref{spec:eigenpairs},
together with \eqref{spec:beta-leading} and
\eqref{rel:linear-eigenvector-comparison},
for every fixed $z>0$, there is a constant $\gamma>0$
such that, for all sufficiently large $N$,
\begin{equation}\label{rel:second-eigenvalue-bound}
  \lambda_2(B_N(z))\le1-\gamma.
\end{equation}
By \eqref{rel:linear-eigenvector-comparison}, \eqref{spec:beta-leading}
and \eqref{spec:approx-eigen},
$\|(B_N(z)-\mathrm{Id})e_N^\circ\|_2=o(1)$. Projecting this residual onto
$e_N(z)^\perp$ and using \eqref{rel:second-eigenvalue-bound} and
the nonnegativity of both vectors gives
\begin{equation}\label{rel:app-vector}
  \|e_N(z)-e_N^\circ\|_{\ell^2(E)}
  \xrightarrow{N\to\infty}0.
\end{equation}

\begin{lemma}\label{rel:external-norm-lemma}
For every fixed $z>0$,
\begin{equation}\label{rel:external-norm}
  \|F_N(z)\|_{\ell^2(E)\to L^2(\mathbb R^2)}^2
  =O((\log N)^{-1}).
\end{equation}
\end{lemma}

\begin{proof}
The elementary inequality
\[
  \left(\frac{p}{e^{z/N}-p}\right)^2
  \le\frac{2N}{z}\left(
  \frac{p}{e^{z/N}-p}
  -\frac{p}{e^{2z/N}-p}
  \right),
  \qquad 0\le p\le1,
\]
and functional calculus for $0\le P\le I$ give
\[
  R_{z/N}^2
  \le\frac{2N}{z}(R_{z/N}-R_{2z/N}).
\]
Using $(J_N^{\rm rel})^*J_N^{\rm rel}=I$
and \eqref{intro:relative-propagation}, we obtain
\[
\begin{aligned}
  F_N(z)^*F_N(z)
  &=
  \frac1N M_{\sqrt{V_{\beta_N}}}
  R_{z/N}^2M_{\sqrt{V_{\beta_N}}}\le
  \frac2z M_{\sqrt{V_{\beta_N}}}
  (R_{z/N}-R_{2z/N})M_{\sqrt{V_{\beta_N}}}.
\end{aligned}
\]
Comparison of the nonnegative kernels, followed by
\eqref{spec:beta-leading} and \eqref{spec:d-blocks}
at scale $N/z$, gives
\[
\begin{aligned}
  \|F_N(z)\|^2
  &\le
  \frac2z\beta_N^2e^{\beta_N^2}
  \|H_{z/N}-H_{2z/N}\|
  =O((\log N)^{-1}).
\end{aligned}
\]
\end{proof}
Consider the finite positive measure
\[
  \mathfrak m_N
  =
  \sum_{w\in\mathcal D_N}
  \sqrt{\log N}\sqrt{V_{\beta_N}(w)}e_N^\circ(w)
  \delta_{w/\sqrt N}.
\]

\begin{lemma}\label{rel:principal-leg-lemma}
The measures $\mathfrak m_N$ satisfy
\begin{equation}\label{rel:source-mass}
\begin{aligned}
  \mathfrak m_N(\mathbb R^2)
  &\xrightarrow{N\to\infty}\sqrt{\pi(a+2)},\\
  \mathfrak m_N(\{|x|\ge\delta\})
  &\xrightarrow{N\to\infty}0
  \qquad\text{for every }\delta>0.
\end{aligned}
\end{equation}
For every fixed $z>0$,
\begin{equation}\label{rel:principal-leg-limit}
  \left\|
  \sqrt{\log N}\,F_N(z)e_N(z)
  -\sqrt{2\pi(a+2)}\,r_z
  \right\|_{L^2(\mathbb R^2)}
  \xrightarrow{N\to\infty}0.
\end{equation}
\end{lemma}

\begin{proof}
Let $I=\int_0^1u^a\phi(u)^2\,du$ and
$J=\int_0^1u^a\phi(u)\,du$, as in Proposition~\ref{prop:normalization}.
Since $0\le h\le1$,
\[
  \sqrt{V_{\beta_N}(w)}
  =\beta_N\sqrt{h(w)}(1+O(\beta_N^2))
\]
uniformly in $w$.
Using \eqref{e-approximation},
\eqref{spec:beta-leading},
\eqref{spec:measure-limit} with $F=\phi$ and $F=\phi^2$,
and \eqref{spec:pohozaev}, we obtain
\[
\begin{aligned}
  \mathfrak m_N(\mathbb R^2)
  &=
  (1+O(\beta_N^2))
  \frac{
  \sqrt{\log N}\,\beta_N
  \displaystyle\sum_{w\in\mathcal D_N}h(w)\phi(u_N(w))
  }{
  \left(
  \displaystyle\sum_{w\in\mathcal D_N}
  h(w)\phi(u_N(w))^2
  \right)^{1/2}
  }\xrightarrow{N\to\infty}
  \frac{\sqrt{\pi\kappa_a}\,J}{\sqrt I}
  =\sqrt{\pi(a+2)}.
\end{aligned}
\]

For the concentration statement, it suffices to consider
$0<\delta<1$.
If $\delta\sqrt N\le|w|\le\sqrt N$, then, for all
sufficiently large $N$,
\[
  1+\frac{2\log\delta}{\log N}\le u_N(w)\le1.
\]
By \eqref{e-approximation}, \eqref{spec:beta-leading},
and \eqref{spec:measure-limit} with $F\equiv1$ and
$F=\phi^2$,
\[
  \mathfrak m_N(\{|x|\ge\delta\})
  \le
  C\sup_{1+2\log\delta/\log N\le u\le1}\phi(u)
  \xrightarrow{N\to\infty}0,
\]
because $\phi$ is continuous and $\phi(1)=0$.
This proves \eqref{rel:source-mass}.

Translation of the cells by $w/\sqrt N$ gives
\begin{equation}\label{rel:source-convolution}
 \sqrt{\log N}\,F_N(z)e_N^\circ
 =\sqrt2\int_{\R^2}r_{N,z}(\cdot-y)\,\mathfrak m_N(dy).
\end{equation}
By Minkowski's inequality, replacing $r_{N,z}$ by $r_z$ costs at most
$\sqrt2\,\mathfrak m_N(\R^2)\|r_{N,z}-r_z\|_2=o(1)$ by
\eqref{rel:green-vector-limit} and \eqref{rel:source-mass}.
For every $\delta>0$,
\[
 \int\|r_z(\cdot-y)-r_z\|_2\,\mathfrak m_N(dy)
 \le\mathfrak m_N(\R^2)\sup_{|y|\le\delta}\|r_z(\cdot-y)-r_z\|_2
 +2\|r_z\|_2\,\mathfrak m_N(\{|y|>\delta\}).
\]
Let $N\to\infty$ and then $\delta\downarrow0$. Translation continuity
and \eqref{rel:source-mass} give the limit
$\sqrt{2\pi(a+2)}\,r_z$ in \eqref{rel:source-convolution}.
Finally, $\sqrt{\log N}\,\|F_N(z)\|=O(1)$ by \eqref{rel:external-norm},
so replacing $e_N^\circ$ by $e_N(z)$ costs $o(1)$ by
\eqref{rel:app-vector}. This proves \eqref{rel:principal-leg-limit}.
\end{proof}

\subsubsection{The rank-one correction to the relative resolvent}
\begin{proof}[Proof of Proposition~\ref{intro:relative-proposition}]
Using $G_\lambda=e^{-\lambda}(I+R_\lambda)$ in
\eqref{intro:relative-resolvent-identity} gives
\begin{equation}\label{intro:relative-resolvent-scaled}
\begin{aligned}
 &\frac1N J_N^{\rm rel}
 \bigl[(e^{z/N}I-T_{\beta_N})^{-1}-G_{z/N}\bigr]
 (J_N^{\rm rel})^*\\
 &\qquad =
 e^{-z/N}F_N(z)(I-B_N(z))^{-1}F_N(z)^*
 +E_N(z),
\end{aligned}
\end{equation}
where the error is
\[
 E_N(z)=e^{-z/N}N^{-1/2}F_N(z)(I-B_N(z))^{-1}
 M_{\sqrt{V_{\beta_N}}}(J_N^{\rm rel})^*.
\]

Fix $z>q$. By \eqref{spec:principal-limit} and
\eqref{rel:external-norm}, $\|(I-B_N(z))^{-1}\|=O(\log N)$ and
$\sqrt{\log N}\,\|F_N(z)\|=O(1)$. Since
$\|\sqrt{V_{\beta_N}}\|_\infty=O(\beta_N)$, we obtain
\begin{equation}\label{rel:arrival-error}
 \|E_N(z)\|=O\!\left(\beta_N\sqrt{\frac{\log N}{N}}\right)=o(1).
\end{equation}
Put $w_N=\sqrt{\log N}\,F_N(z)e_N(q)$. Since
$\|e_N(q)-e_N(z)\|_2=o(1)$ by \eqref{rel:app-vector} at $q$ and $z$,
\eqref{rel:principal-leg-limit} gives $w_N\to\sqrt{2\pi(a+2)}\,r_z$ in $L^2$.
Multiplying \eqref{spec:principal-limit} on the left by $\sqrt{\log N}\,F_N(z)$
and on the right by its adjoint gives, in operator norm,
\begin{equation}\label{rel:interaction-norm-limit}
 F_N(z)(I-B_N(z))^{-1}F_N(z)^*
 =\frac{|w_N\rangle\langle w_N|}{(a+2)\log(z/q)}+o(1)
 \longrightarrow\frac{2\pi}{\log(z/q)}|r_z\rangle\langle r_z|.
\end{equation}
Indeed, the norm of $|v\rangle\langle v|-|w\rangle\langle w|$
is at most $(\|v\|_2+\|w\|_2)\|v-w\|_2$.
Together with \eqref{intro:relative-resolvent-scaled} and
\eqref{rel:arrival-error}, this proves the interaction limit.
Adding \eqref{rel:free-strong-limit} gives \eqref{rel:resolvent-limit}.
\end{proof}

By \eqref{intro:jeta}, the coefficient of the rank-one term is
$2\pi\int_0^\infty e^{-zt}j_{\log q}(t)\,dt$.

\section{Uniform bounds for interactions and moments}
\label{multi:section}

To bound the moment operators, we control the powers of $S_{k,N}(q)$
and apply \eqref{intro:moment-comparison}.

\subsection{Pair coordinates and the block resolvent}\label{intro:proof-many}
Fix $k\ge2$, $q>0$ and $\beta_N=\beta_N(q)$. Set
\[
 \mathcal I_k=\{(i,j):1\le i<j\le k\},\qquad
 V_{\alpha,N}(\mathbf x)=V_{\beta_N}(x_i-x_j),\quad \alpha=(i,j).
\]
In the expansion of $S_{k,N}(q)^n$ from \eqref{intro:two-transfers},
record the pair $\alpha$ whenever a factor $V_{\alpha,N}$ is selected.
Each step selects at most one pair, and successive selections may differ.
\par One step exchanges $E^k$ and $O^k$, where $O=\mathbb Z^2\setminus E$.
We therefore work on $\ell^2(\Lambda_k)$ with $\Lambda_k=E^k\cup O^k$
for $k\ge1$ and scale positions by $X_i=d_Nx_i$ as in
\eqref{intro:diffusive-scaling}.

Put $\mathbb T^2=[-\pi,\pi)^2$ and
$\mathcal B_E=\{p\in\mathbb R^2:-\pi\le p_1+p_2<\pi,
 -\pi\le p_1-p_2<\pi\}$. A Fourier fundamental domain for
$\Lambda_k$, whose covolume is $c_k=2^{k-1}$, is
\[
 \Omega_k=\left\{\mathbf p\in(\mathbb R^2)^k:
 p_2,\ldots,p_k\in\mathcal B_E,\quad
 \sum_{r=1}^kp_r\in\mathbb T^2\right\}.
\]
The cell isometry \eqref{bridge:cell-isometry} describes even times.
To treat a single step on both parity classes, we use the unitary
continuum Fourier transform and define
$J_N^{(k)}:\ell^2(\Lambda_k)\to\mathcal H_k$ by
\begin{equation}\label{intro:fourier-embedding}
 \widehat{J_N^{(k)}f}(\mathbf p)
 =\frac{\sqrt{c_k}\,d_N^k}{(2\pi)^k}
 \mathbf1_{d_N^{-1}\Omega_k}(\mathbf p)
 \sum_{\mathbf y\in\Lambda_k}
 e^{-id_N\mathbf p\cdot\mathbf y}f(\mathbf y).
\end{equation}
By Plancherel this extends to an isometry from finitely supported
functions. Its range consists of functions with Fourier support in
$d_N^{-1}\Omega_k$, so $J_N^{(k)}(J_N^{(k)})^*\to I$ strongly.

For $z>0$, set
\[
 G_N(z)=(e^{z/N}I-\mathsf P_k)^{-1},\qquad
 R_N(z)=\mathsf P_kG_N(z)=\sum_{n\ge1}e^{-zn/N}\mathsf P_k^n.
\]
To record the interacting pair, define
\[
 \mathscr H_N=\bigoplus_{\alpha\in\mathcal I_k}\ell^2(\Lambda_k),
 \qquad
 \mathcal V_N:\ell^2(\Lambda_k)\to\mathscr H_N,
 \qquad (\mathcal V_Nf)_\alpha=M_{\sqrt{V_{\alpha,N}}}f,
\]
and let $\mathbb B_N(z)=\mathcal V_NR_N(z)\mathcal V_N^*$.
We reserve $B_N(z)$ for the two-walk operator in
\eqref{intro:scaled-pair-operator}. The blocks of $\mathbb B_N(z)$ are
\[
 B_{\alpha\alpha',N}(z)
 =\sum_{n\ge1}e^{-zn/N}
 M_{\sqrt{V_{\alpha,N}}}\mathsf P_k^nM_{\sqrt{V_{\alpha',N}}}.
\]
Thus $B_{\alpha\alpha',N}(z)$ maps the $\alpha'$ component to the
$\alpha$ component, summing over the gap $n$ between selections.

Since $\mathcal V_N^*\mathcal V_N=M_{\sum_\alpha V_{\alpha,N}}$,
\[
 e^{z/N}I-S_{k,N}(q)
 =(e^{z/N}I-\mathsf P_k)(I-R_N(z)\mathcal V_N^*\mathcal V_N).
\]
Whenever $I-\mathbb B_N(z)$ is invertible, the identity
$(I-AB)^{-1}=I+A(I-BA)^{-1}B$ gives
\begin{equation}\label{intro:assembly-exact}
 (e^{z/N}I-S_{k,N}(q))^{-1}
 =G_N(z)+R_N(z)\mathcal V_N^*
 (I-\mathbb B_N(z))^{-1}\mathcal V_NG_N(z).
\end{equation}
For $z>q$, set $D_{\alpha,N}(z)=(I-B_{\alpha\alpha,N}(z))^{-1}$.
By \eqref{multi:diagonal-r} and Lemma~\ref{spec:second-moment-growth},
$\|B_{\alpha\alpha,N}(z)\|\le\rho(B_N(z))<1$.
Write $ij$ for $(i,j)$ and suppress $N,z$. For $k\ge3$, the terms
with a single change in the $(12,13)$ block of the formal series for
$(I-\mathbb B_N)^{-1}$ in \eqref{intro:assembly-exact} sum to
\[
 \sum_{m,n\ge0}
 \underbrace{B_{12,12}^{\,m}}_{\text{repeat }12}\enspace
 \underbrace{B_{12,13}}_{13\to12}\enspace
 \underbrace{B_{13,13}^{\,n}}_{\text{repeat }13}
 =D_{12}\,B_{12,13}\,D_{13}.
\]
For sufficiently large fixed $z$ and all large $N$, the series converges
in operator norm by \eqref{multi:pair-window} and \eqref{multi:channel-matrix-bound}.
We group the terms by the number of changes in \eqref{intro:inverse-factorization}.

For $\alpha=(i,j)$, separate the difference $r$ from the remaining
coordinates $\mathbf y_\alpha$ by writing
\[
 r=x_i-x_j,\qquad
 \mathbf y_\alpha=(x_j,(x_\ell)_{\ell\notin\alpha}),\qquad
 \mathbf Y_\alpha=d_N\mathbf y_\alpha,\qquad
 \mathcal K_\alpha=L^2((\mathbb R^2)^{k-1}).
\]
Use \eqref{intro:fourier-embedding} in these retained coordinates:
\begin{equation}\label{xres:band-embedding}
 I_{\alpha,N}=J_N^{(k-1)}:
 \ell^2(\Lambda_{k-1})\longrightarrow\mathcal K_\alpha.
\end{equation}
Insert the unit vector $e_N^\circ$ from \eqref{e-approximation} by
\begin{equation}\label{diagnew:embedding}
 (U_{\alpha,N}f)(\mathbf x)
 =e_N^\circ(x_i-x_j)(I_{\alpha,N}^*f)(\mathbf y_\alpha),
 \qquad f\in\mathcal K_\alpha.
\end{equation}
The bijection $\Lambda_k\simeq E\times\Lambda_{k-1}$ preserves
counting measure. Thus $U_{\alpha,N}$ is a partial isometry and
\[
 U_{\alpha,N}^*U_{\alpha,N}
 =I_{\alpha,N}I_{\alpha,N}^*=:P_{\alpha,N}
 \xrightarrow[N\to\infty]{\rm strong}I.
\]
For $z>q$ and Fourier variables $\xi$ dual to $\mathbf Y_\alpha$, define
\begin{equation}\label{diagnew:limit-multiplier}
 E_\alpha(\xi)=\frac{|\xi_j|^2}{4}
 +\frac12\sum_{\ell\notin\alpha}|\xi_\ell|^2,\qquad
 d_\alpha(z;\xi)=\frac1{(a+2)\log((z+E_\alpha(\xi))/q)}.
\end{equation}
We also write $d_\alpha(z)$ for this multiplier. The energy
$E_\alpha$ accounts for the pair center and the other particles.

For $z>0$, put on $\mathcal H_k$
$G(z)=(zI-\frac12\sum_{i=1}^k\Delta_i)^{-1}$.
For smooth compactly supported $f$, let $\Gamma_\alpha f$
be its restriction to $X_i=X_j=Y_j$, with
$X_\ell=Y_\ell$ for $\ell\notin\alpha$; its adjoint is
understood distributionally with retained-coordinate Lebesgue measure.
On $\mathcal K=\bigoplus_\alpha\mathcal K_\alpha$, let
$\mathcal C(z)$ have zero diagonal and blocks
$C_{\alpha\alpha'}(z)=\Gamma_\alpha G(z)\Gamma_{\alpha'}^*$
for $\alpha\ne\alpha'$, and set
\[
 \mathcal E(z)(f_\alpha)_\alpha
 =\sum_{\alpha\in\mathcal I_k}G(z)\Gamma_\alpha^*f_\alpha.
\]
Lemmas~\ref{xres:free-cross} and~\ref{multires:free-leg}
give bounded extensions of these operators.

Write $\mathbf U_N=\operatorname{diag}(U_{\alpha,N})$ for the direct
sum of the pair embeddings. On $\mathcal K$, the diagonal operator
$\mathcal L(z)$ acts by multiplication by $\log((z+E_\alpha(\xi))/q)$
on each Fourier component, with its maximal domain.

\subsection{Bounds for the interaction blocks}
\label{multi:slices}\label{multi:free-cross}
\label{multi:diagonal}\label{multi:weighted-cross}

The joint transition $\mathsf P_k$ is a self-adjoint contraction on
$\ell^2(\Lambda_k)$. For $\lambda>0$, put
\begin{equation}\label{multi:free-resolvents}
 G_\lambda^{(k)}=(e^\lambda I-\mathsf P_k)^{-1},\qquad
 R_\lambda^{(k)}=\mathsf P_kG_\lambda^{(k)}
 =\sum_{n\ge1}e^{-\lambda n}\mathsf P_k^n.
\end{equation}
At $\lambda=z/N$ these are $G_N(z)$ and $R_N(z)$.
Both kernels are nonnegative, but only $G_\lambda^{(k)}$ is
necessarily nonnegative as an operator.

For $\alpha=(i,j)$ and $r\in E$, define
$\Xi_\alpha^r:\ell^2(\Lambda_k)\to\ell^2(\Lambda_{k-1})$ by
\[
 (\Xi_\alpha^r f)(\mathbf y_\alpha)=f(\mathbf x),\qquad
 x_i=y_j+r,\quad x_j=y_j,\quad
 x_\ell=y_\ell\quad(\ell\notin\alpha).
\]
Its adjoint extends by zero from the slice $x_i-x_j=r$.
Both maps have norm one, and these slices give
\begin{equation}\label{multi:slice-decomposition}
 \ell^2(\Lambda_k)\simeq
 \bigoplus_{r\in E}\ell^2(\Lambda_{k-1}).
\end{equation}

\begin{lemma}\label{multi:cross-trace-lemma}
There is a constant $C$, independent of $k$, such that for
$k\ge3$, distinct pairs $\alpha,\alpha'$, $r,r'\in E$, and $\lambda>0$,
\begin{equation}\label{multi:cross-trace}
 \|\Xi_\alpha^rG_\lambda^{(k)}(\Xi_{\alpha'}^{r'})^*\|\le C.
\end{equation}
The same bound holds with $R_\lambda^{(k)}$ in place of
$G_\lambda^{(k)}$.
\end{lemma}

\begin{proof}
Since $\mathsf P_k$ preserves $\Lambda_k$, it suffices to prove the
bound on the full lattice $(\mathbb Z^2)^k$. With Fourier measure
$dv/(2\pi)^2$ on $\mathbb T^2$, set
\[
 \varphi(v)=\frac{\cos v_1+\cos v_2}{2},\qquad
 \mathfrak g_\lambda(\mathbf p)
 =\frac1{e^\lambda-\prod_{j=1}^k\varphi(p_j)},\qquad
 d(v)=1-|\varphi(v)|.
\]
The multiplier of $G_\lambda^{(k)}$ is $\mathfrak g_\lambda$.
Taylor expansion near $\mathcal M=\{0,(\pi,\pi)\}$ and compactness
away from $\mathcal M$ give
\begin{equation}\label{multi:dispersion-comparison}
 c\operatorname{dist}_{\mathbb T}(v,\mathcal M)^2
 \le d(v)\le C\operatorname{dist}_{\mathbb T}(v,\mathcal M)^2.
\end{equation}
For any two of the momentum variables, denoted by $b,u$,
\begin{equation}\label{multi:denominator-bound}
 e^\lambda-\prod_j\varphi(p_j)
 \ge1-|\varphi(b)||\varphi(u)|
 \ge\tfrac12\bigl(d(b)+d(u)\bigr).
\end{equation}

The Fourier transform of a slice is
\[
 (\Xi_{12}^rf)^\wedge(A,p_3,\ldots)
 =\int_{\mathbb T^2}e^{iv\cdot r}
 \widehat f(v,A-v,p_3,\ldots)\frac{dv}{(2\pi)^2}.
\]

For $12$ and $13$, fix the total momentum $K$ of particles $1,2,3$
and the momenta of all remaining particles (the spectator momenta).
With output variable $b=p_3$ and input variable $u=p_2$, the kernel is
\begin{equation}\label{multi:shared-fiber}
 e^{i(K-b-u)\cdot(r-r')}
 \mathfrak g_\lambda(K-b-u,u,b,p_4,\ldots,p_k).
\end{equation}
For pairs $12,34$, fix $A=p_1+p_2$, $B=p_3+p_4$ and the
spectator momenta. With $u=p_1$ and $b=p_3$, the kernel is
\begin{equation}\label{multi:disjoint-fiber}
 e^{iu\cdot r-ib\cdot r'}
 \mathfrak g_\lambda(u,A-u,b,B-b,p_5,\ldots,p_k).
\end{equation}
By
\eqref{multi:denominator-bound}, both absolute kernels are
bounded by $C/(d(b)+d(u))$.

Use the Schur weight $w(v)=d(v)^{-1/2}$, defined arbitrarily
at the two zeros of $d$. Polar coordinates near those zeros give
\[
 \int_{\mathbb T^2}\frac{w(u)}{d(b)+d(u)}\frac{du}{(2\pi)^2}
 \le C\int_0^1\frac{d\rho}{d(b)+\rho^2}+C
 \le Cw(b).
\]
The second Schur bound follows by interchanging $b,u$.
Thus the operator norms are uniformly bounded in the fixed
momenta, displacements $r,r'$ and $k$, proving \eqref{multi:cross-trace}.
For $0<\lambda\le1$, use
$R_\lambda^{(k)}=e^\lambda G_\lambda^{(k)}-I$ and
$\|\Xi_\alpha^r(\Xi_{\alpha'}^{r'})^*\|\le1$.
For $\lambda\ge1$, use
$\|R_\lambda^{(k)}\|\le(e^\lambda-1)^{-1}$.
\end{proof}

For bounded $v:E\to[0,\infty)$, put $V_\alpha(\mathbf x)=v(x_i-x_j)$.
The rows and columns of $\Xi_\alpha^r\mathsf P_k^n(\Xi_\alpha^{r'})^*$
sum to $P^n(r,r')$ by symmetry and the difference-walk law.
Schur's test bounds the block norm by this probability.
Summing over $n$ and applying the scalar bounds to
$(\|\Xi_\alpha^r f\|_2)_{r\in E}$ gives
\begin{align}
 \|\sqrt{V_\alpha}R_\lambda^{(k)}\sqrt{V_\alpha}\|
 &\le\|\sqrt v R_\lambda\sqrt v\|,\label{multi:diagonal-r}\\
 \|\sqrt{V_\alpha}G_\lambda^{(k)}\sqrt{V_\alpha}\|
 &\le\|\sqrt v G_\lambda\sqrt v\|.\label{multi:diagonal-g}
\end{align}

Recall $B_N(z)=B_{z/N}^{\beta_N}$. By \eqref{spec:rho-window},
for fixed $z>0$,
\begin{equation}\label{multi:pair-window}
 \rho(B_N(z))
 =1-\frac{(a+2)\log(z/q)}{\log N}+o((\log N)^{-1}).
\end{equation}
For $z\ge q$, Lemma~\ref{spec:second-moment-growth} and
\eqref{spec:tuning} give $\rho(B_N(z))\le\rho(B_N(q))=1$.
Split $V_{\beta_N}$ into its restrictions $V_{\beta_N}^{\rm in}$
and $V_{\beta_N}^{\rm out}$ to $|r|\le\sqrt N$ and $|r|>\sqrt N$,
respectively. Use the same superscripts for $V_{\alpha,N}$.
Since $V_{\beta_N}\le\beta_N^2e^{\beta_N^2}h$,
\eqref{spec:h}, \eqref{spec:beta-leading} and
\eqref{spec:measure-limit} with $F\equiv1$ give
\begin{align}
 \sum_{r\in E}V_{\beta_N}^{\rm in}(r)&=O((\log N)^{-1}),
 \label{multi:inner-mass}\\
 \|V_{\beta_N}^{\rm out}\|_\infty&=O\bigl(N^{-1}(\log N)^{-2}\bigr),
 \label{multi:outer-sup}\\
 \|V_{\beta_N}\|_\infty&=O(\beta_N^2)=o((\log N)^{-1}).
 \label{multi:full-sup}
\end{align}

\begin{lemma}\label{multi:weighted-cross-lemma}
For all sufficiently large $N$, $q\le z\le N$, and
$\alpha\ne\alpha'$,
\begin{equation}\label{multi:weighted-cross-bound}
 \|\sqrt{V_{\alpha,N}}R_{z/N}^{(k)}\sqrt{V_{\alpha',N}}\|
 \le\frac C{\log N}.
\end{equation}
The constant is independent of $z$ in this range.
\end{lemma}
\begin{proof}
Put $G=G_{z/N}^{(k)}$. When both separations are at most $\sqrt N$,
Lemma~\ref{multi:cross-trace-lemma} bounds the slice norms by
$C\sqrt{V_{\beta_N}^{\rm in}(r)V_{\beta_N}^{\rm in}(r')}$.
This scalar matrix has rank one, so
\[
 \|\sqrt{V_{\alpha,N}^{\rm in}}G\sqrt{V_{\alpha',N}^{\rm in}}\|
 \le C\sum_{r\in E}V_{\beta_N}^{\rm in}(r)
 \le\frac C{\log N}.
\]
By \eqref{multi:diagonal-g} and
$G_{z/N}=e^{-z/N}(I+R_{z/N})$,
\begin{align}
 \|\sqrt{V_{\alpha,N}}G\sqrt{V_{\alpha,N}}\|
 &\le e^{-z/N}\bigl(\|V_{\beta_N}\|_\infty+\rho(B_N(z))\bigr)
 \le2,\label{multi:g-diagonal-uniform}\\
 \|\sqrt{V_{\alpha,N}^{\rm out}}G\sqrt{V_{\alpha,N}^{\rm out}}\|
 &\le\frac{\|V_{\beta_N}^{\rm out}\|_\infty}{e^{z/N}-1}
 \le\frac C{z(\log N)^2}.\label{multi:g-tail-uniform}
\end{align}
For the remaining terms, factor through $G^{1/2}$. By
\eqref{multi:g-diagonal-uniform}--\eqref{multi:g-tail-uniform},
\[
 \|G^{1/2}\sqrt{V_{\alpha,N}}\|\le\sqrt2,\qquad
 \|G^{1/2}\sqrt{V_{\alpha,N}^{\rm out}}\|\le\frac C{\sqrt z\log N}.
\]
Restricting the first factor to the inner region only decreases its
norm. Thus every term with an outer factor is $O(1/\log N)$ for
$z\ge q$. Since $R_{z/N}^{(k)}=e^{z/N}G-I$, $e^{z/N}\le e$ for
$z\le N$, and $\|V_{\beta_N}\|_\infty=o(1/\log N)$, the same bound
holds for the weighted block of $R_{z/N}^{(k)}$.
\end{proof}

\subsection{Powers of the pair transfer operator}
\label{multi:form-bs}

Let $M=\binom{k}{2}$ and put
\[
 W_N=\sum_{\alpha\in\mathcal I_k}V_{\alpha,N},\qquad
 D_N^{\rm pot}=M_{\sqrt{1+W_N}},\qquad
 A_N^{\rm pot}=D_N^{\rm pot}\mathsf P_kD_N^{\rm pot}.
\]
We prove that some fixed $z_k>q$ satisfies, for all large $N$,
\begin{equation}\label{multi:pairwise-power-bound}
 \|A_N^{\rm pot}\|\le e^{z_k/N},\qquad
 \|S_{k,N}(q)^n\|
 \le\sqrt{1+M\|V_{\beta_N}\|_\infty}\,e^{z_kn/N},
 \quad n\ge0.
\end{equation}

For the block matrix $\mathbb B_N(z)$ of
Section~\ref{intro:proof-many}, \eqref{multi:diagonal-r} and
\eqref{multi:weighted-cross-bound} give
\begin{equation}\label{multi:channel-matrix-bound}
 \|\mathbb B_N(z)\|
 \le\rho(B_N(z))+\frac{(M-1)C}{\log N},\qquad q\le z\le N.
\end{equation}
Indeed, the scalar matrix of block norm bounds has this common
row sum. Choose $z_k$ so that
$(a+2)\log(z_k/q)>(M-1)C+2$. Then \eqref{multi:pair-window}
gives $\|\mathbb B_N(z_k)\|\le1-1/\log N$ for large $N$.
For $z\ge z_k$ the kernels satisfy
$0\le\mathbb B_N(z)\le\mathbb B_N(z_k)$ entrywise. Hence
$\|\mathbb B_N(z)\|\le\|\mathbb B_N(z_k)\|<1$.
By \eqref{intro:assembly-exact}, every point of $[e^{z_k/N},\infty)$
belongs to the resolvent set of
$S_{k,N}(q)=(D_N^{\rm pot})^{-1}A_N^{\rm pot}D_N^{\rm pot}$.
Since $A_N^{\rm pot}$ is self-adjoint with nonnegative entries,
\begin{equation}\label{multi:form-identity}
 |\langle f,A_N^{\rm pot}f\rangle|
 \le\langle |f|,A_N^{\rm pot}|f|\rangle\le e^{z_k/N}\|f\|^2.
\end{equation}
This proves the first bound in \eqref{multi:pairwise-power-bound}.
The second follows by similarity since $\|(D_N^{\rm pot})^{-1}\|\le1$
and $\|D_N^{\rm pot}\|\le\sqrt{1+M\|V_{\beta_N}\|_\infty}$.

\subsection{Uniform moment bounds}
\label{multi:gaussian-ui}

\begin{theorem}\label{multi:all-moment-bound}
For each fixed integer $k\ge1$ and each finite $T>0$, the restriction
of the transfer operator to $\ell^2(\Lambda_k)$ satisfies
\begin{equation}\label{multi:all-power-bound}
 \sup_N\sup_{0\le n\le NT}
 \|T_{k,N}^n\|_{\ell^2(\Lambda_k)\to\ell^2(\Lambda_k)}<\infty .
\end{equation}
For fixed $0\le s<t$, this yields
\begin{equation}\label{multi:all-q-bound}
 \sup_N\|Q_N^{(k)}(s,t)\|<\infty.
\end{equation}
In particular, there is a constant $C=C(h,q,s,t)$ such that for all nonnegative $f,g\in C_c(\R^2)$,
\begin{equation}\label{multi:fifth-moment}
 \sup_N\mathbb E[\mu_{N;s,t}(f\otimes g)^5]
 \le C\|f\|_{L^2(\mathbb R^2)}^5\|g\|_{L^2(\mathbb R^2)}^5<\infty.
\end{equation}
\end{theorem}
\begin{proof}
For $k=1$, $\mathsf P_1$ is a contraction. For $k\ge2$ and
$0\le n\le NT$, \eqref{intro:moment-comparison} with $\varepsilon=1$
and \eqref{multi:pairwise-power-bound} at $qe$ give, for large $N$,
\[
 \|T_{k,N}^n\|
 \le\|S_{k,N}(qe)^n\|
 \le Ce^{Cn/N}\le Ce^{CT}.
\]
Increasing the constant for the finitely many remaining $(N,n)$
proves \eqref{multi:all-power-bound}. Since $m=m_N(t)-m_N(s)=N(t-s)+O(1)$,
the cell isometry \eqref{bridge:cell-isometry} and
\eqref{intro:moment-kernel-transfer} give
$\|Q_N^{(k)}(s,t)\|\le\|T_{k,N}^{m}\|\le C$.
By \eqref{intro:moment-operator}, the fifth moment in \eqref{multi:fifth-moment}
equals $\langle f^{\otimes5},Q_N^{(5)}(s,t)g^{\otimes5}\rangle$,
so the estimate follows from \eqref{multi:all-q-bound} with $k=5$.
\end{proof}

\section{The many-particle resolvent}
\label{diagnew:section}\label{xres:section}\label{multires:section}

\begin{theorem}\label{multires:theorem}
Fix $k\ge2$ and $q>0$. There exists $z_0>q$ such that for each fixed
$z>z_0$, the inverse below exists for all sufficiently large $N$.
With $J_N^{(k)}$ as in \eqref{intro:fourier-embedding}, we have
\[
 \frac1N J_N^{(k)}(e^{z/N}I-S_{k,N}(q))^{-1}(J_N^{(k)})^*
 \xrightarrow[N\to\infty]{\rm strong}
 \int_0^\infty e^{-zt}Q^{(k),\log q}(t)\,dt
 \quad\text{on }\mathcal H_k.
\]
\end{theorem}

In \eqref{intro:assembly-exact} we first analyze repeated interactions
of one pair (Theorem~\ref{diagnew:collapse-theorem}), then transitions
between pairs (Lemma~\ref{xres:compressed}) and finally the endpoint
factors (Lemma~\ref{multires:weighted-leg}). We use the
embeddings of Section~\ref{intro:proof-many}, with particle coordinates
$X_i=d_Nx_i$ and relative coordinate $r/\sqrt N=(X_i-X_j)/\sqrt2$.

\subsection{The inverse for repeated interactions of a fixed pair}

Fix $z>q$ and $\alpha=(i,j)$. We first recall the estimates for
$B_N(t)$ on $\ell^2(E)$ from \eqref{intro:scaled-pair-operator},
with $\beta_N=\beta_N(q)$ and $e_N^\circ$ as in \eqref{e-approximation}.
Theorem~\ref{spec:main} gives, locally uniformly for $t>0$,
\begin{equation}\label{diagnew:pair-window}
 (\log N)(1-\rho(B_N(t)))\xrightarrow{N\to\infty}(a+2)\log(t/q).
\end{equation}
The approximation \eqref{spec:principal-limit}, together with
\eqref{rel:app-vector} at $q$, gives, for every fixed $T>z$,
\begin{equation}\label{diagnew:pair-inverse}
 \sup_{t\in[z,T]}
 \left\|\frac{(I-B_N(t))^{-1}}{\log N}
 -\frac{e_N^\circ\langle e_N^\circ,\cdot\rangle}{(a+2)\log(t/q)}\right\|
 \xrightarrow{N\to\infty}0.
\end{equation}

Also, \eqref{spec:h}, \eqref{e-approximation} and \eqref{spec:measure-limit} imply
\begin{equation}\label{diagnew:normal-concentration}
 \sum_{|r|>\delta\sqrt N}|e_N^\circ(r)|^2\xrightarrow{N\to\infty}0
 \qquad(\delta>0).
\end{equation}
For fixed $0<\delta<1$, the numerator contributed by this shell is
$O((\log N)^a)$, whereas the normalizing sum in
\eqref{e-approximation} is asymptotic to a positive constant times
$(\log N)^{a+1}$.

The bound \eqref{multi:diagonal-r} and
\eqref{diagnew:pair-window} show that $D_{\alpha,N}(z)$ is positive
for large $N$ and
\begin{equation}\label{diagnew:inverse-uniform}
 \frac{\|D_{\alpha,N}(z)\|}{\log N}
 \le\frac1{(\log N)(1-\rho(B_N(z)))}=O(1).
\end{equation}

\begin{theorem}
\label{diagnew:collapse-theorem}
For every fixed $z>q$ and pair $\alpha$,
\begin{equation}\label{diagnew:collapse}
 \left\|\frac{D_{\alpha,N}(z)}{\log N}
       -U_{\alpha,N}d_\alpha(z)U_{\alpha,N}^*\right\|
 \xrightarrow{N\to\infty}0
\end{equation}
on $\ell^2(\Lambda_k)$.
\end{theorem}
\begin{proof}
Use the coordinates
\[
 r=x_i-x_j\in E,\qquad y=x_j\in\mathbb Z^2,\qquad
 t_\ell=x_\ell-x_j\in E\quad(\ell\notin\alpha).
\]
The retained positions are $(y,(y+t_\ell)_{\ell\notin\alpha})$.
Fourier transformation in $(y,(t_\ell)_\ell)$ uses
$\theta\in\mathbb T^2=[-\pi,\pi)^2$ and
$\kappa_\ell\in\mathcal B_E$, with Fourier normalization
\[
 \frac{d\theta}{(2\pi)^2}
 \prod_{\ell\notin\alpha}\frac{d\kappa_\ell}{2\pi^2}.
\]
Here $\mathcal B_E$ is the half-open diamond in
Section~\ref{intro:proof-many}. Put
\[
 K=\theta-\sum_{\ell\notin\alpha}\kappa_\ell,\qquad
 c(\kappa)=\prod_{\ell\notin\alpha}\varphi(\kappa_\ell),\qquad
 \xi_j=d_N^{-1}K,\quad \xi_\ell=d_N^{-1}\kappa_\ell.
\]
The $\xi$ variables are the physical Fourier variables of
$I_{\alpha,N}$. On $\mathcal B_E$,
\begin{equation}\label{diagnew:diamond-dispersion}
 0\le\varphi(p)\le1,\qquad 1-\varphi(p)\ge c_0|p|^2,
\end{equation}
so $0\le c(\kappa)\le1$, with $c(\kappa)=1$ for an empty product.

In pair-center coordinates the free relative fiber is $c(\kappa)P_K$,
where
\begin{equation}\label{diagnew:normal-fiber}
 \begin{aligned}
 P_K(r,r+\delta)
 &=\sum_{u-v=\delta}p_1(u)p_1(v)e^{iK\cdot(u+v)/2},\\
 p_K(w)&=\varphi(w+K/2)\varphi(w-K/2).
 \end{aligned}
\end{equation}
The multiplier $p_K$ is real, so $P_K$ is self-adjoint.
Changing from the center $y+r/2$ to the base point $y$ conjugates
the operator by multiplication by $e^{iK\cdot r/2}$.

\emph{Two bounds on the same multiplier.}
Write $p(w)=\varphi(w)^2$, $m_0(K)=\varphi(K/2)^2$ and set
\[
 X_\pm=\cos^2((w_1\pm w_2)/2),\qquad
 s_\pm=\sin^2((K_1\pm K_2)/4).
\]
Factoring $\varphi$ into two cosines gives
\begin{equation}\label{diagnew:symbol-product}
 p_K=(X_+-s_+)(X_--s_-),\qquad
 p=X_+X_-,\qquad m_0=(1-s_+)(1-s_-).
\end{equation}
Replacing $X_\pm-s_\pm$ by $X_\pm(1-s_\pm)$ one factor at a time
costs at most $s_\pm(1-X_\pm)\le s_\pm(1-p)$. Hence
\begin{equation}\label{diagnew:form-comparison}
 |p_K-m_0p|\le(s_++s_-)(1-p),\qquad
 p_K\le\max\{m_0p,s_+s_-\}.
\end{equation}
For the upper bound, if both factors are nonnegative, the replacement
only increases their product. If both are negative, their product is
at most $s_+s_-$. The mixed case gives a nonpositive product.

\emph{Bounded momenta.}
For each fixed $R<\infty$, we first show that uniformly for $|\xi|\le R$,
\begin{equation}\label{diagnew:compact-fiber}
 \left\|\frac{D_{\alpha,N}(z;\xi)}{\log N}
       -d_\alpha(z;\xi)e_N^\circ\langle e_N^\circ,\cdot\rangle\right\|
 \xrightarrow{N\to\infty}0.
\end{equation}
Here we take the fiber in base-point coordinates and the norm on
$\ell^2(E)$.

On $|\xi|\le R$ we have $K=d_N\xi_j$. In particular $m_0(K)>0$
for large $N$. Put $\overline P_K=P_K/m_0(K)$. Taylor expansion gives
\[
 \begin{aligned}
 c(\kappa)m_0(K)&=1-\frac{E_\alpha(\xi)}N+O(N^{-2}),\\
 t_N:=z-N\log(c(\kappa)m_0(K))&=t+O(N^{-1}),\qquad
 t=z+E_\alpha(\xi).
 \end{aligned}
\]
In pair-center coordinates the fiber of $R_N(z)$ is
$\overline P_K(b_N I-\overline P_K)^{-1}$, where $b_N=e^{t_N/N}$.
The corresponding diagonal block is
\[
 B_{\alpha\alpha,N}^{\rm center}(z;\xi)
 :=\sqrt{V_{\beta_N}}\,\overline P_K(b_N I-\overline P_K)^{-1}
 \sqrt{V_{\beta_N}}.
\]
Write $\bar p=p_K/m_0(K)$ and $b=e^{t/N}$. Since
$s_++s_-=O_R(N^{-1})$, the first bound in \eqref{diagnew:form-comparison}
gives, together with the expansion of $t_N$,
\[
 |\bar p-p|\le C_RN^{-1}(1-p),\qquad
 |b_N-b|\le C_RN^{-2},\qquad
 b_N-\bar p\ge c_R(b-p).
\]
Since $(1-p)+N^{-1}\le C_R(b-p)$, subtraction gives
\[
 \left|\frac{\bar p}{b_N-\bar p}-\frac p{b-p}\right|
 =\frac{|b(\bar p-p)+p(b-b_N)|}{(b_N-\bar p)(b-p)}
 \le\frac{C_R/N}{b-p}.
\]
This is a two-sided quadratic-form bound for Fourier multipliers.
Conjugating by $\sqrt{V_{\beta_N}}$ and using
\[
 \|\sqrt{V_{\beta_N}}(b-P)^{-1}\sqrt{V_{\beta_N}}\|
 \le b^{-1}\bigl(\|V_{\beta_N}\|_\infty+\rho(B_N(t))\bigr)
 =O(1)
\]
yields the operator-norm estimate
\begin{equation}\label{diagnew:weighted-error}
 \|B_{\alpha\alpha,N}^{\rm center}(z;\xi)-B_N(t)\|
 =O(N^{-1}).
\end{equation}

Write $B=B_{\alpha\alpha,N}^{\rm center}(z;\xi)$.
By \eqref{diagnew:inverse-uniform} and
\eqref{diagnew:pair-window}, both $(I-B)^{-1}$ and
$(I-B_N(t))^{-1}$ have norm $O(\log N)$, uniformly for
$|\xi|\le R$. The inverse resolvent identity and
\eqref{diagnew:weighted-error} therefore give
\[
 \left\|\frac{(I-B)^{-1}}{\log N}
       -\frac{(I-B_N(t))^{-1}}{\log N}\right\|
 \le\frac{C_R\log N}{N}\xrightarrow{N\to\infty}0.
\]
Since $t\in[z,z+C_R]$, \eqref{diagnew:pair-inverse} gives
\eqref{diagnew:compact-fiber} in center coordinates.
To return to base-point coordinates, use
\[
 \|(e^{iK\cdot r/2}-1)e_N^\circ\|_{\ell^2(E)}^2
 \le C R^2\delta^2+
       4\sum_{|r|>\delta\sqrt N}|e_N^\circ(r)|^2.
\]
Taking $N\to\infty$ and then $\delta\downarrow0$ in this bound
proves \eqref{diagnew:compact-fiber} by \eqref{diagnew:normal-concentration}.

\emph{Large momenta.}
We need only an upper bound on the spectrum of the diagonal block.
Reduce $K$ modulo $2\pi\Z^2$ to $K_0\in\mathbb T^2$.
A shift by $2\pi m$ conjugates $P_K$ by multiplication by
$(-1)^{m\cdot r}$, which commutes with the potential.
At $K_0$,
\[
 s_+s_-=\tfrac14\bigl(\cos(K_{0,1}/2)-\cos(K_{0,2}/2)\bigr)^2\le\tfrac14 .
\]
By \eqref{diagnew:diamond-dispersion} applied to $K_0/2$ and the
$\kappa_\ell$, there are constants $c,c_*>0$ such that
\begin{equation}\label{diagnew:momentum-decay}
 c(\kappa)m_0(K_0)
 \le e^{-c(|K_0|^2+\sum_{\ell\notin\alpha}|\kappa_\ell|^2)}
 \le e^{-c_*|\xi|^2/N}.
\end{equation}
Indeed, $\theta$ is a shortest representative of
$K_0+\sum_\ell\kappa_\ell$ modulo $2\pi\Z^2$, so the original
$K=\theta-\sum_\ell\kappa_\ell$ satisfies
$|K|\le |K_0|+2\sum_\ell|\kappa_\ell|$.

By the second bound in \eqref{diagnew:form-comparison},
$c(\kappa)p_{K_0}\le\max\{e^{-c_*|\xi|^2/N}p,1/4\}$.
Applying the increasing function $u\mapsto u/(e^{z/N}-u)$ gives
a multiplier bounded above by that of $R_{(z+c_*|\xi|^2)/N}$ plus $1/3$.
Multiplying on both sides by $\sqrt{V_{\beta_N}}$ yields
\begin{equation}\label{diagnew:center-comparison}
 \sup\sigma(B_{\alpha\alpha,N}(z;\xi))
 \le\rho(B_N(z+c_*|\xi|^2))+\tfrac13\|V_{\beta_N}\|_\infty .
\end{equation}
Since $a>-1$, \eqref{spec:beta-leading} gives
$\|V_{\beta_N}\|_\infty=o(1/\log N)$.
For $|\xi|>R$, compare the first term with $\rho(B_N(z+c_*R^2))$.
By \eqref{diagnew:pair-window},
\begin{equation}\label{diagnew:center-tail}
 \limsup_{N\to\infty}\sup_{|\xi|>R}
 \frac{\|D_{\alpha,N}(z;\xi)\|}{\log N}
 \le\frac1{(a+2)\log((z+c_*R^2)/q)}.
\end{equation}
This bound and $\sup_{|\xi|>R}d_\alpha(z;\xi)$ tend to zero as
$R\to\infty$. On each fiber $U_{\alpha,N}d_\alpha(z)U_{\alpha,N}^*$
acts as $d_\alpha(z;\xi)e_N^\circ\langle e_N^\circ,\cdot\rangle$.
Taking the essential supremum in \eqref{diagnew:compact-fiber}
and using \eqref{diagnew:center-tail} proves \eqref{diagnew:collapse}.
\end{proof}

\subsection{Transitions between distinct pairs}
\label{xres:exact-kernels}\label{audcross:disjoint}\label{xres:source}
For distinct pairs $\alpha,\alpha'$, write
\begin{equation}\label{xres:continuous-cross}
 C_{\alpha\alpha'}(z)=\Gamma_\alpha G(z)\Gamma_{\alpha'}^*.
\end{equation}
Gu, Quastel and Tsai~\cite[Lemma~5.1]{GQT2021} proved the boundedness
of this operator using estimates of Dell'Antonio, Figari and
Teta~\cite[proof of Lemma~3.1]{DFT1994}. We give a proof that also
yields strong convergence of the discrete slices and their adjoints,
uniformly for small displacements.

\begin{lemma}
\label{xres:free-cross}\label{xres:free-strong}
For distinct pairs $\alpha,\alpha'$,
$\sup_{z>0}\|C_{\alpha\alpha'}(z)\|_{\mathcal K_{\alpha'}\to\mathcal K_\alpha}<\infty$.
Fix $z>0$ and set
\[
 F_N(r,r')=I_{\alpha,N}\Xi_\alpha^rG_N(z)
                 (\Xi_{\alpha'}^{r'})^*I_{\alpha',N}^*,\qquad r,r'\in E.
\]
Then $\sup_{N,r,r'}\|F_N(r,r')\|\le C$, and for every
$f\in\mathcal K_{\alpha'}$,
\begin{equation}\label{xres:shift-uniform}
 \lim_{\delta\downarrow0}\limsup_{N\to\infty}
 \sup_{|r|+|r'|\le\delta\sqrt N}
 \|F_N(r,r')f-4C_{\alpha\alpha'}(z)f\|=0.
\end{equation}
The same assertion holds for the adjoints on $\mathcal K_\alpha$.
\end{lemma}
\begin{proof}
Lemma~\ref{multi:cross-trace-lemma} bounds $\|F_N(r,r')\|$ uniformly in $N,r,r'$.
Up to relabeling, the only changes are $13\to12$ and $34\to12$.
Figure~\ref{fig:pair-switch} shows the free momenta in
\eqref{multi:shared-fiber} and \eqref{multi:disjoint-fiber}.

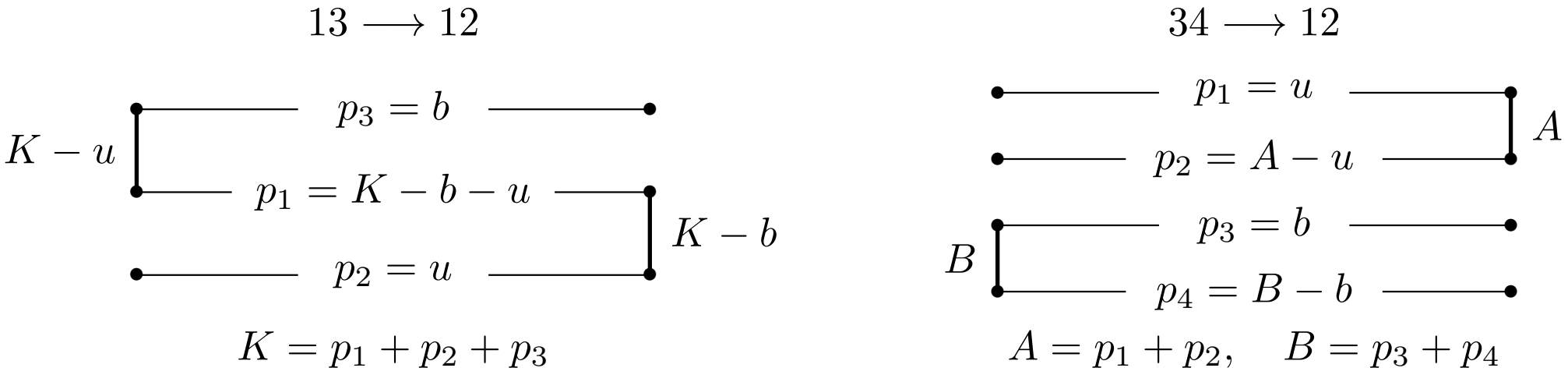
\begin{figure}[htbp]
\centering
\small
\setlength{\unitlength}{1pt}
\begin{picture}(410,90)
 \put(101,83){\makebox(0,0){$13\longrightarrow12$}}
 \put(309,83){\makebox(0,0){$34\longrightarrow12$}}
 \linethickness{.42pt}
 \put(39,62){\line(1,0){39}}\put(124,62){\line(1,0){39}}
 \put(39,42){\line(1,0){23}}\put(140,42){\line(1,0){23}}
 \put(39,22){\line(1,0){39}}\put(124,22){\line(1,0){39}}
 \put(101,62){\makebox(0,0){$p_3=b$}}
 \put(101,42){\makebox(0,0){$p_1=K-b-u$}}
 \put(101,22){\makebox(0,0){$p_2=u$}}
 \put(34,52){\makebox(0,0)[r]{$K-u$}}
 \put(168,32){\makebox(0,0)[l]{$K-b$}}
 \put(101,4){\makebox(0,0){$K=p_1+p_2+p_3$}}
 \put(247,66){\line(1,0){39}}\put(332,66){\line(1,0){39}}
 \put(247,50){\line(1,0){31}}\put(340,50){\line(1,0){31}}
 \put(247,34){\line(1,0){39}}\put(332,34){\line(1,0){39}}
 \put(247,18){\line(1,0){31}}\put(340,18){\line(1,0){31}}
 \put(309,66){\makebox(0,0){$p_1=u$}}
 \put(309,50){\makebox(0,0){$p_2=A-u$}}
 \put(309,34){\makebox(0,0){$p_3=b$}}
 \put(309,18){\makebox(0,0){$p_4=B-b$}}
 \put(242,26){\makebox(0,0)[r]{$B$}}
 \put(376,58){\makebox(0,0)[l]{$A$}}
 \put(309,4){\makebox(0,0){$A=p_1+p_2,\quad B=p_3+p_4$}}
 \linethickness{1pt}
 \put(39,42){\line(0,1){20}}\put(163,22){\line(0,1){20}}
 \put(247,18){\line(0,1){16}}\put(371,50){\line(0,1){16}}
 \multiput(39,22)(0,20){3}{\makebox(0,0){$\scriptstyle\bullet$}}
 \multiput(163,22)(0,20){3}{\makebox(0,0){$\scriptstyle\bullet$}}
 \multiput(247,18)(0,16){4}{\makebox(0,0){$\scriptstyle\bullet$}}
 \multiput(371,18)(0,16){4}{\makebox(0,0){$\scriptstyle\bullet$}}
\end{picture}
\caption{The block acts from $\alpha'$ (left) to $\alpha$ (right).
For fixed totals and spectator momenta, integrate over the input
momentum $u$ to obtain the output at $b$.}
\label{fig:pair-switch}
\end{figure}

Reversing a pair sends $r$ to $-r$ and shifts the retained position by
$r$. The resulting Fourier phase tends to one on bounded scaled momenta
in the successive limits of \eqref{xres:shift-uniform}.

\emph{Normalization.}
On the parity lattice the free momentum has measure $du/(2\pi^2)$ on
$\mathcal B_E$. A reciprocal shift $g=\pi(m+n,m-n)$ multiplies $\varphi$
by $(-1)^{m+n}$ and satisfies $e^{ig\cdot r}=1$ for $r\in E$.
Shifting the paired momentum by $-g$ cancels the sign.

For $34\to12$, fix the total momentum $\theta\in\mathbb T^2$ and
the spectator momenta. Write $K=\theta-\sum_{\ell\ge5}p_\ell$,
$A=[p_1+p_2]_E$ and $B=K-A$, where $[\cdot]_E$ denotes reduction
to $\mathcal B_E$. The input and output representatives are
\[
 (p_1,p_2)=(u,[A-u]_E),\qquad (p_3,p_4)=(b,[B-b]_E),
\]
with the merged momentum determined by the total in each case.
Both changes of variables preserve normalized measure on
$\mathcal B_E^2$ by translation and reflection on the dual torus.
After scaling by $d_N^{-1}$ the two embedding factors cancel.
Since $d_N^2=2/N$, the kernel coefficient is
\begin{equation}\label{xres:scaled-kernel}
 \frac{d_N^2}{2\pi^2}
 \frac1{e^{z/N}-\prod_j\varphi(d_Np_j)}
 =\frac1{\pi^2}
 \frac1{N(e^{z/N}-\prod_j\varphi(d_Np_j))}.
\end{equation}
The continuum kernel in the same coordinates has coefficient
$(2\pi)^{-2}$, giving the factor $4$ in
\eqref{xres:shift-uniform}.

\emph{A uniform bound.}
Let $\xi$ collect the scaled conserved momenta, including those of
the spectators. In these coordinates, with Fourier transforms evaluated
at the chosen representatives and extended by zero off their domains,
\[
 \widehat{F_N(r,r')f}(\xi,b)
 =\int_{d_N^{-1}\mathcal B_E}K_N(\xi;b,u)\widehat f(\xi,u)\,du .
\]
Here $K_N$ includes both embedding cutoffs. By
\eqref{diagnew:diamond-dispersion} and \eqref{multi:denominator-bound},
uniformly in $r,r'$,
\begin{equation}\label{xres:kernel-majorant}
 |K_N(\xi;b,u)|\le\frac C{z+|b|^2+|u|^2}.
\end{equation}
Indeed, $e^{z/N}-1\ge z/N$ and the two free factors are nonnegative
on $\mathcal B_E$. The same bound holds for the limiting kernel.
Schur's test bounds $\|C_{\alpha\alpha'}(z)\|$ uniformly in $z>0$ since
\[
 \int_{\R^2}\frac{|u|^{-1}}{z+|b|^2+|u|^2}\,du
 =\frac{\pi^2}{\sqrt{z+|b|^2}}\le\frac{\pi^2}{|b|},
\]
and the column estimate is identical.

\emph{Strong convergence.}
First suppose $\widehat f(\xi,u)$ has compact support $\mathcal D$
and let $\mathcal D_u$ be its projection onto the $u$ coordinate.
For large $N$ the input cutoff is one on $\mathcal D$.
By Cauchy--Schwarz and \eqref{xres:kernel-majorant},
\[
 |(\widehat{F_N(r,r')f})(\xi,b)|^2
 \le\frac{C|\mathcal D_u|}{(z+|b|^2)^2}
             \int_{\mathcal D_u}|\widehat f(\xi,u)|^2\,du.
\]
Consequently, uniformly in all large $N$ and in $r,r'$,
\begin{equation}\label{xres:output-tail}
 \|\mathbf1_{\{|b|>R\}}\widehat{F_N(r,r')f}\|_2^2
 \le\frac{C_{\mathcal D_u}}{z+R^2}\|f\|^2.
\end{equation}
The continuum kernel satisfies the same estimate. All remaining
output momenta are linear in $(\xi,b)$ up to changes of reciprocal
representative. Such changes require $|b|\ge c\sqrt N-C_{\mathcal D}$, so
\eqref{xres:output-tail} covers them as well.

Fix $R$. On $\mathcal D\times\{|b|\le R\}$ both embedding cutoffs equal one
for large $N$, and uniformly there
\[
 N\left(e^{z/N}-\prod_j\varphi(d_Np_j)\right)
 \xrightarrow{N\to\infty} z+\frac12\sum_j|p_j|^2.
\]
When $|r|+|r'|\le\delta\sqrt N$, the phases in
\eqref{multi:shared-fiber} and \eqref{multi:disjoint-fiber} differ
from one by at most $C_{R,\mathcal D}\delta$. Since the scaled denominator
is at least $z$, Cauchy--Schwarz on this compact set bounds the
output error by $C_{R,\mathcal D,f}\delta+o_N(1)$. Let $N\to\infty$,
then $\delta\downarrow0$, and finally $R\to\infty$ in
\eqref{xres:output-tail}. Uniform boundedness extends
\eqref{xres:shift-uniform} to all inputs by density.
Exchanging $(\alpha,r)$ and $(\alpha',r')$ gives the adjoint limit,
since $C_{\alpha\alpha'}(z)^*=C_{\alpha'\alpha}(z)$.
\end{proof}

To project onto $e_N^\circ$, we average the slices with weights
\begin{equation}\label{xres:source-measure}
 \mathfrak m_{N,r}:=\mathfrak m_N(\{r/\sqrt N\})
 =\sqrt{\log N}\sqrt{V_{\beta_N}(r)}\,e_N^\circ(r).
\end{equation}
By \eqref{rel:source-mass}, for each $\delta>0$,
\begin{equation}\label{xres:source-mass}
 \sum_r \mathfrak m_{N,r}\longrightarrow \mathfrak m_*:=\sqrt{\pi(a+2)},\qquad
 \sum_{|r|>\delta\sqrt N}\mathfrak m_{N,r}\longrightarrow0.
\end{equation}

\begin{lemma}\label{audcross:source-average}
Let $j\in\{1,2\}$ and $|\mathbf r|_1=\sum_{i=1}^j|r_i|$ for $\mathbf r\in E^j$.
Let $F_N(\mathbf r)$ and $F$ be bounded operators between two fixed Hilbert spaces,
with $\sup_{N,\mathbf r}\|F_N(\mathbf r)\|<\infty$. Suppose that for every input $f$,
\[
 \lim_{\delta\downarrow0}\limsup_{N\to\infty}
 \sup_{|\mathbf r|_1\le\delta\sqrt N}\|(F_N(\mathbf r)-F)f\|=0.
\]
Then
\begin{equation}\label{calc:source-average}
 \sum_{\mathbf r\in E^j}\biggl(\prod_{i=1}^j\mathfrak m_{N,r_i}\biggr)F_N(\mathbf r)
 \xrightarrow[N\to\infty]{\rm strong}\mathfrak m_*^j F.
\end{equation}
\end{lemma}
\begin{proof}
Since $(\sum_r\mathfrak m_{N,r})^j F\to\mathfrak m_*^j F$ by \eqref{xres:source-mass},
it suffices to subtract $F$ inside the sum and prove convergence to zero.
For $|\mathbf r|_1>\delta\sqrt N$ at least
one $|r_i|$ exceeds $\delta\sqrt N/j$, so the total weight there tends
to zero by \eqref{xres:source-mass}. The remaining sum applied to $f$
is bounded by the supremum in the hypothesis times $(\sum_r\mathfrak m_{N,r})^j$.
Let $N\to\infty$ and then $\delta\downarrow0$.
\end{proof}

\begin{lemma}
\label{xres:compressed}
Let $\mathbb B_N^{\rm off}(z)$ be $\mathbb B_N(z)$ with its diagonal blocks
set to zero. For fixed $z>q$ and distinct pairs $\alpha,\alpha'$,
\begin{equation}\label{xres:compressed-limit}
 U_{\alpha,N}^*[(\log N)B_{\alpha\alpha',N}(z)]U_{\alpha',N}
 \xrightarrow[N\to\infty]{\rm strong}4\pi(a+2)C_{\alpha\alpha'}(z).
\end{equation}
The adjoints also converge strongly. For all sufficiently large $N$,
\begin{equation}\label{xres:weighted-cross-bound}
 \sup_{q\le z\le N}\|(\log N)\mathbb B_N^{\rm off}(z)\|\le C_k.
\end{equation}
\end{lemma}
\begin{proof}
The slice decomposition \eqref{multi:slice-decomposition} and
\eqref{diagnew:embedding} give the exact identity
\begin{equation}\label{read:source-average-identity}
 \begin{aligned}
 Y_N&:=U_{\alpha,N}^*
 [ (\log N)\sqrt{V_{\alpha,N}}G_N(z)\sqrt{V_{\alpha',N}}]
 U_{\alpha',N}\\
 &=\sum_{r,r'\in E}\mathfrak m_{N,r}\mathfrak m_{N,r'}F_N(r,r').
 \end{aligned}
\end{equation}
By \eqref{xres:shift-uniform} and Lemma~\ref{audcross:source-average}
with $j=2$, $Y_N\to 4\mathfrak m_*^2 C_{\alpha\alpha'}(z)$ strongly.
Hence $\sup_N\|Y_N\|<\infty$.

Since $R_N(z)=e^{z/N}G_N(z)-I$, the difference between the left
side of \eqref{xres:compressed-limit} and $Y_N$ has norm at most
\[
 |e^{z/N}-1|\,\|Y_N\|
       +(\log N)\|V_{\beta_N}\|_\infty=o(1),
\]
by \eqref{multi:full-sup}. Exchanging $\alpha,\alpha'$ proves
the adjoint limit. By Lemma~\ref{multi:weighted-cross-lemma}, each nonzero
block of $(\log N)\mathbb B_N^{\rm off}(z)$ has norm at most $C$ for
$q\le z\le N$. Each block row and column contains at most $\binom{k}{2}-1$
such blocks, giving \eqref{xres:weighted-cross-bound} by Schur's test.
\end{proof}

\subsection{External factors and the limiting resolvent}
\label{multires:identification-section}
The endpoint factors in \eqref{intro:assembly-exact} each involve
one pair. We first take the limit on a single slice, then average
with the weights in \eqref{xres:source-measure}.

\begin{lemma}\label{multires:free-leg}
Fix $z>0$ and a pair $\alpha$. For $r\in E$, set
\[
 F_{\alpha,N}^r
 =N^{-1/2}J_N^{(k)}G_N(z)(\Xi_\alpha^r)^*I_{\alpha,N}^*.
\]
Then $\sup_{N,r}\|F_{\alpha,N}^r\|<\infty$, and for every
$f\in\mathcal K_\alpha$ and $g\in\mathcal H_k$,
\begin{align*}
 &\lim_{\delta\downarrow0}\limsup_{N\to\infty}
 \sup_{|r|\le\delta\sqrt N}
 \|F_{\alpha,N}^rf-2G(z)\Gamma_\alpha^*f\|=0,\\
 &\lim_{\delta\downarrow0}\limsup_{N\to\infty}
 \sup_{|r|\le\delta\sqrt N}
 \|(F_{\alpha,N}^r)^*g-2\Gamma_\alpha G(z)g\|=0.
\end{align*}
\end{lemma}
\begin{proof}
In the Fourier coordinates for $\alpha=(i,j)$, take normal momentum
$v=p_i\in\mathcal B_E$, spectator momenta in $\mathcal B_E$, and
total momentum in $\mathbb T^2$. The coordinate changes preserve
the normalized Fourier measures. Since $0\le\varphi(v)\le1$, the product
of the remaining factors lies in $[-1,1]$, and
$1-\varphi(v)\ge c|v|^2$ on $\mathcal B_E$,
\[
 e^{z/N}-\prod_\ell\varphi(p_\ell)
 \ge z/N+c|v|^2.
\]
Thus the squared norm in each retained-momentum fiber is at most
\[
 \frac C N\int_{\mathcal B_E}(z/N+|v|^2)^{-2}\,dv\le C_z.
\]
The displacement contributes only a phase, proving the uniform bound.

Write $p$ for the physical normal momentum and $\xi$ for the
physical retained momenta, so $p_i=p$, $p_j=\xi_j-p$, and
$p_\ell=\xi_\ell$ for $\ell\notin\alpha$.
In the adapted quotient Fourier coordinates, the multiplier is
\[
 a_{N,r}(\xi,p)
 =\frac{e^{-id_Np\cdot r}}{\pi}
   \frac1{N(e^{z/N}-\prod_\ell\varphi(d_Np_\ell))}.
\]
Indeed, the normalization in \eqref{intro:fourier-embedding} gives
$N^{-1/2}\sqrt{c_k/c_{k-1}}\,d_N/(2\pi)=1/(\pi N)$.
The continuous restriction has coefficient $1/(2\pi)$, so the
limiting multiplier is that of $2G(z)\Gamma_\alpha^*$:
\[
 a(\xi,p)=\frac1{\pi(z+\frac12\sum_\ell|p_\ell|^2)}.
\]
Both multipliers are bounded by $C_z/(z+|p|^2)$.
For $f$ with compact Fourier support in $\xi$, the squared output
norm on $|p|>R$ is consequently bounded by $C_f/R^2$,
uniformly in $N,r$, for both operators.

On bounded $(\xi,p)$, Taylor expansion gives convergence of the
denominators, while
$|e^{-id_Np\cdot r}-1|\le\sqrt2 R\delta$ for
$|r|\le\delta\sqrt N$. This proves the first limit for such $f$.
Changes of Fourier representatives occur, for compact retained
momenta, only at $|p|\ge c\sqrt N-C$ and are covered by the same
tail estimate. On bounded physical momenta the coordinates agree
with the fixed embeddings for all large $N$.

For the adjoint, take $g$ with compact full Fourier support,
contained in a bounded product $K\times K_p$ in $(\xi,p)$.
For all sufficiently large $N$, Cauchy--Schwarz gives
\begin{equation}\label{calc:free-leg-adjoint}
 \|((F_{\alpha,N}^r)^*-2\Gamma_\alpha G(z))g\|^2
 \le\int_K\!\left(\int_{K_p}|a_{N,r}(\xi,p)-a(\xi,p)|^2\,dp\right)
                 \left(\int_{K_p}|\widehat g(\xi,p)|^2\,dp\right)d\xi.
\end{equation}
For $\xi\in K$ and $|r|\le\delta\sqrt N$, the phase estimate and
Taylor expansion bound the first factor by $C_K\delta^2+o_N(1)$.
Let $N\to\infty$ and then $\delta\downarrow0$. The uniform norm
bound extends both limits to general inputs by density.
\end{proof}

\begin{lemma}\label{multires:weighted-leg}
Fix $z>0$. Define $\mathcal F_{k,N}(z):\mathscr H_N\to\mathcal H_k$ by
\[
 \mathcal F_{\alpha,N}(z)
 =\sqrt{\frac{\log N}{N}}\,
 J_N^{(k)}G_N(z)M_{\sqrt{V_{\alpha,N}}},
 \qquad
 \mathcal F_{k,N}(z)(f_\alpha)_\alpha
 =\sum_\alpha\mathcal F_{\alpha,N}(z)f_\alpha.
\]
Then $\sup_{N\ge2}\|\mathcal F_{k,N}(z)\|<\infty$, and
\[
 \mathcal F_{k,N}(z)\mathbf U_N
 \xrightarrow[N\to\infty]{\rm strong}
 \sqrt{4\pi(a+2)}\,\mathcal E(z),
 \qquad
 \mathbf U_N^*\mathcal F_{k,N}(z)^*
 \xrightarrow[N\to\infty]{\rm strong}
 \sqrt{4\pi(a+2)}\,\mathcal E(z)^*.
\]
\end{lemma}
\begin{proof}
Use the split $V_{\alpha,N}=V_{\alpha,N}^{\rm in}
+V_{\alpha,N}^{\rm out}$ from Section~\ref{multi:slices}, and
write $\mathcal F_{\alpha,N}^{\rm in}$ and
$\mathcal F_{\alpha,N}^{\rm out}$ for the corresponding operators.
For arbitrary $f\in\ell^2(\Lambda_k)$, the exact slice decomposition is
\[
 \mathcal F_{\alpha,N}^{\rm in}f
 =\sqrt{\log N}\sum_{|r|\le\sqrt N}
 \sqrt{V_{\beta_N}(r)}\,F_{\alpha,N}^r
 I_{\alpha,N}\Xi_\alpha^r f.
\]
Since $I_{\alpha,N}$ is an isometry and
$\sum_r\|\Xi_\alpha^rf\|^2=\|f\|^2$, Cauchy--Schwarz,
Lemma~\ref{multires:free-leg}, and \eqref{multi:inner-mass} give
\[
 \|\mathcal F_{\alpha,N}^{\rm in}f\|
 \le C_z\left((\log N)\sum_{|r|\le\sqrt N}V_{\beta_N}(r)\right)^{1/2}
 \|f\|\le C_z\|f\|.
\]
For the remaining part, $\|G_N(z)\|\le N/z$ and
\eqref{multi:outer-sup} imply
\begin{equation}\label{calc:weighted-leg-norm}
 \|\mathcal F_{\alpha,N}^{\rm out}\|^2
 \le\frac{\log N}{N}\frac{N^2}{z^2}
       \|V_{\beta_N}^{\rm out}\|_\infty
 =O((\log N)^{-1}).
\end{equation}
This gives the uniform bound. By \eqref{diagnew:embedding},
\[
 \mathcal F_{\alpha,N}(z)U_{\alpha,N}f
 =\sum_{r\in E}\mathfrak m_{N,r}F_{\alpha,N}^rf.
\]
Apply Lemma~\ref{audcross:source-average} with $j=1$ to this sum and
its adjoint. By Lemma~\ref{multires:free-leg}, the respective strong
limits are $2\mathfrak m_*G(z)\Gamma_\alpha^*$ and its adjoint.
Summing over pairs gives the result.
\end{proof}

\subsection{Assembly and cancellation of the covariance exponent}
\begin{lemma}
\label{multires:identification}
For all sufficiently large $z$, the operators defined in
Section~\ref{intro:proof-many} satisfy
\[
 \mathcal R_{k,q}(z)
 :=G(z)+4\pi\mathcal E(z)
 [\mathcal L(z)-4\pi\mathcal C(z)]^{-1}\mathcal E(z)^*
 =\int_0^\infty e^{-zt}Q^{(k),\log q}(t)\,dt.
\]
In particular, $\mathcal R_{k,q}(z)=(zI-\mathscr L_{k,q})^{-1}$, where
$\mathscr L_{k,q}$ is the self-adjoint generator of $Q^{(k),\log q}$.
\end{lemma}
\begin{proof}
Lemma~\ref{xres:free-cross} bounds $\|\mathcal C(z)\|$ uniformly in $z>0$.
Since $\|\mathcal L(z)^{-1}\|=1/\log(z/q)$ for $z>q$, we have
$\|4\pi\mathcal L(z)^{-1}\mathcal C(z)\|<1$ for all sufficiently large $z$.
In the retained-position Lebesgue measure, the coefficient for a
single pair is
\begin{equation}\label{multires:standard-vertex}
 \frac{4\pi}{\log(z+E_\alpha(\xi))-\log q}.
\end{equation}
This matches \cite[Proposition~1.4(a), equation~(1.23)]{GQT2021}
with their spectral parameter equal to $-z$ and
$\beta_\star=\log q$. Expanding the inverse in its convergent
Neumann series recovers their resolvent expansion.
Their Section~8.3 identifies this resolvent with the Laplace transform
of the moment semigroup, and Remark~1.8 gives the self-adjoint realization and
spectral bound. The same normalization is used in
\cite[Corollary~1.8 and Section~2.1]{Tsai2026}. Increasing $z$ so that
$z>\exp(Ck^2+\log q)$ proves the claim.
\end{proof}

\begin{proof}[Proof of Theorem~\ref{multires:theorem}]
We first invert the interaction matrix in \eqref{intro:assembly-exact}.
Fix $z>q$. With $\mathbb B_N^{\rm off}(z)$ as in Lemma~\ref{xres:compressed},
suppress $z$ and write
\[
 A_N=\frac{\operatorname{diag}(D_{\alpha,N})}{\log N},\qquad
 X_N=(\log N)\mathbb B_N^{\rm off},\qquad
 d=\operatorname{diag}(d_\alpha),\qquad A_N^0=\mathbf U_Nd\mathbf U_N^*.
\]
Since there are finitely many pairs, Theorem~\ref{diagnew:collapse-theorem}
and Lemma~\ref{xres:compressed} give
\begin{equation}\label{intro:channel-bounds}
 \delta_N:=\|A_N-A_N^0\|\longrightarrow0,\qquad
 \|X_N\|\le M_0,
\end{equation}
\begin{equation}\label{intro:compressed-cross}
 \mathbf U_N^*X_N\mathbf U_N
 \xrightarrow[N\to\infty]{\rm strong}
 \widetilde{\mathcal C}(z):=4\pi(a+2)\mathcal C(z).
\end{equation}
The bound on $X_N$ holds uniformly for $q\le z\le N$.
Since $\|\mathbf U_N\|\le1$, \eqref{intro:compressed-cross} also gives
$\|\widetilde{\mathcal C}(z)\|\le M_0$ for each fixed $z>q$.
The coefficient in \eqref{intro:compressed-cross} is the product of
the two masses in \eqref{rel:source-mass} and the factor $4$ in
\eqref{xres:shift-uniform}.

Since $\|d\|=[(a+2)\log(z/q)]^{-1}$, choose $z_0>q$ so that
$M_0\|d\|<1/4$ for $z>z_0$. For each such $z$ and large $N$,
\eqref{intro:channel-bounds} and $\|A_N^0\|\le\|d\|$ give
$\max\{\|A_N\|,\|A_N^0\|,\|d\|\}\|X_N\|\le1/2$.
Factoring out the diagonal blocks gives
\begin{equation}\label{intro:inverse-factorization}
 \frac1{\log N}(I-\mathbb B_N)^{-1}
 =(A_N^{-1}-X_N)^{-1}=(I-A_NX_N)^{-1}A_N
 =\sum_{m\ge0}(A_NX_N)^mA_N.
\end{equation}
The term $(A_NX_N)^mA_N$ sums over exactly $m$ changes of pair.
Before rescaling, each change adds an
off-diagonal block of norm $O(1/\log N)$ and a diagonal inverse of norm
$O(\log N)$. Thus the bounds alone do not rule out contributions from
any fixed number of changes.

To replace $A_N$ by $A_N^0$, use
\[
 \begin{aligned}
 &(I-A_NX_N)^{-1}A_N-(I-A_N^0X_N)^{-1}A_N^0\\
 &\qquad=(I-A_NX_N)^{-1}(A_N-A_N^0)(I-X_NA_N^0)^{-1},
 \end{aligned}
\]
whose norm is at most $4\delta_N$ by the Neumann series.

On the fixed space $\mathcal K$, define
\[
 \mathcal M_N(z)=(I-d\mathbf U_N^*X_N\mathbf U_N)^{-1}d,\qquad
 \mathcal M(z)=(I-d\widetilde{\mathcal C}(z))^{-1}d.
\]
Moving $\mathbf U_N$ through the inverse by
$(I-AB)^{-1}A=A(I-BA)^{-1}$ gives
\[
 (I-A_N^0X_N)^{-1}A_N^0=\mathbf U_N\mathcal M_N(z)\mathbf U_N^*.
\]
By \eqref{intro:compressed-cross}, each term of the Neumann series
for $\mathcal M_N(z)$ converges strongly to its counterpart for
$\mathcal M(z)$. The $m$th term has norm at most $2^{-m}\|d\|$,
so together with the replacement estimate we obtain
\begin{equation}\label{intro:inverse-transfer}
 \begin{aligned}
 &\left\|\frac1{\log N}(I-\mathbb B_N)^{-1}
 -\mathbf U_N\mathcal M_N(z)\mathbf U_N^*\right\|\le4\delta_N
 \xrightarrow{N\to\infty}0,\\
 &\mathcal M_N(z)\xrightarrow[N\to\infty]{\rm strong}\mathcal M(z).
 \end{aligned}
\end{equation}
By \eqref{diagnew:limit-multiplier}, $d^{-1}=(a+2)\mathcal L(z)$. Thus
\begin{equation}\label{xres:effective-inverse}
 \mathcal M(z)=\frac1{a+2}
 [\mathcal L(z)-4\pi\mathcal C(z)]^{-1}.
\end{equation}
Indeed, $y=\mathcal M(z)f$ satisfies
$y=d(f+\widetilde{\mathcal C}(z)y)$, so it belongs to
$\operatorname{Dom}(d^{-1})$ and solves the corresponding equation.

It remains to attach the two endpoint factors in
\eqref{intro:assembly-exact}. By \eqref{intro:inverse-transfer} and
Lemma~\ref{multires:weighted-leg}, replacing the middle factor below
by $\mathbf U_N\mathcal M_N(z)\mathbf U_N^*$ costs at most
$4\delta_N\|\mathcal F_{k,N}(z)\|^2=o(1)$ in operator norm.
The strong limits of $\mathcal F_{k,N}(z)\mathbf U_N$, its adjoint
and $\mathcal M_N(z)$ then give
\[
 \mathcal F_{k,N}(z)
 \left[\frac1{\log N}(I-\mathbb B_N(z))^{-1}\right]
 \mathcal F_{k,N}(z)^*
 \xrightarrow[N\to\infty]{\rm strong}
 4\pi(a+2)\mathcal E(z)\mathcal M(z)\mathcal E(z)^*.
\]
Here the factor $a+2$ cancels the denominator in
\eqref{xres:effective-inverse}, leaving the coefficient $4\pi$.

Using $R_N=e^{z/N}G_N-I$ in \eqref{intro:assembly-exact} gives
\begin{equation}\label{intro:assembly-scaled}
 \begin{aligned}
 &\frac1N J_N^{(k)}(e^{z/N}I-S_{k,N}(q))^{-1}(J_N^{(k)})^*\\
 &\quad=\frac1N J_N^{(k)}G_N(z)(J_N^{(k)})^*\\
 &\qquad+e^{z/N}\mathcal F_{k,N}(z)
 \left[\frac1{\log N}(I-\mathbb B_N(z))^{-1}\right]
 \mathcal F_{k,N}(z)^*+o_{\|\cdot\|}(1).
 \end{aligned}
\end{equation}
Indeed, $\|\mathcal V_N^*\|=O(\beta_N)$, and the omitted term has norm at most
\begin{equation}\label{multires:woodbury-error}
 \frac1N\|\mathcal V_N^*\|\,
 \|(I-\mathbb B_N)^{-1}\|\,
 \|\mathcal V_NG_N(J_N^{(k)})^*\|
 \le C\beta_N\sqrt{\frac{\log N}{N}}
 \xrightarrow{N\to\infty}0.
\end{equation}
Here \eqref{intro:inverse-factorization} bounds the inverse by
$C\log N$, and the bound on $\mathcal F_{k,N}$ controls the last factor.

The Fourier multiplier of the free term satisfies
\[
 \frac{\mathbf1_{d_N^{-1}\Omega_k}(\mathbf p)}
 {N(e^{z/N}-\prod_{i=1}^k\varphi(d_Np_i))}
 \xrightarrow{N\to\infty}
 \left(z+\frac12\sum_{i=1}^k|p_i|^2\right)^{-1},
\]
and is bounded by $[N(e^{z/N}-1)]^{-1}\le1/z$.
Plancherel and dominated convergence therefore give
$N^{-1}J_N^{(k)}G_N(z)(J_N^{(k)})^*\to G(z)$ strongly.
Combining the free and interaction terms in \eqref{intro:assembly-scaled}
and using \eqref{xres:effective-inverse} gives
\begin{equation}\label{intro:assembled-limit}
 \frac1N J_N^{(k)}(e^{z/N}I-S_{k,N}(q))^{-1}(J_N^{(k)})^*
 \xrightarrow[N\to\infty]{\rm strong}\mathcal R_{k,q}(z).
\end{equation}
Lemma~\ref{multires:identification} identifies the limit for all
sufficiently large $z$.
\end{proof}

\section{Moment convergence and identification of the limiting flow}
\label{gaussnew:section}\label{sec:identification}\label{paper:identification}
We use the resolvent limit for $S_{k,N}(q)$ and the comparison
\eqref{intro:moment-comparison} to prove convergence of the moment
operators. The criterion in Theorem~\ref{minbridge:main} then
identifies the limiting flow.

\subsection{From resolvents to discrete powers}
\label{timerec:section}

The resolvent limit \eqref{intro:assembled-limit} uses the Fourier
embedding on $\Lambda_k$. For the moment operators we need even
powers in the cell embedding \eqref{bridge:cell-isometry} on $E^k$.

\begin{lemma}\label{timerec:powers}
Let $J_N:\mathscr H_N\to\mathscr H$ be isometries and $A_N,L$ self-adjoint
on $\mathscr H_N,\mathscr H$, respectively. Suppose $\|A_N\|\le e^{c/N}$
and $\sup\sigma(L)\le c$. If for some $z>c$,
\begin{equation}\label{timerec:strong-resolvent}
 R_N:=\frac1N J_N(e^{z/N}I-A_N)^{-1}J_N^*
 \xrightarrow[N\to\infty]{\rm strong} R:=(z-L)^{-1},
\end{equation}
then for integers $n_N\ge0$ with $n_N/N\to t>0$,
\begin{equation}\label{timerec:semigroup-strong}
 H_N:=J_N A_N^{n_N}J_N^*
 \xrightarrow[N\to\infty]{\rm strong}e^{tL}.
\end{equation}
\end{lemma}
\begin{proof}
The spectrum near $-1$ can contribute to high powers. We first test
$H_N$ on the range of $R_N$, where the resolvent suppresses this part
of the spectrum.

For $|x|\le e^{c/N}$, put $r=r_N(x)=[N(e^{z/N}-x)]^{-1}$.
Then $0<r\le M$ for a constant $M$ independent of $N$.
Set $F_t(0)=0$ and $F_t(r)=e^{t(z-1/r)}$ for $r>0$.
For $\delta\le r\le M$, Taylor expansion gives
\[
 x^{n_N}=(e^{z/N}-1/(Nr))^{n_N}
 =\exp\{(n_N/N)(z-1/r)+O_\delta(N^{-1})\}
 \longrightarrow F_t(r)
\]
uniformly. For $r<\delta$, both $|x|^{n_N}$ and $F_t(r)$ are bounded,
so $r|x^{n_N}-F_t(r)|\le C\delta$. Thus the spectral theorem gives
\begin{equation}\label{timerec:weighted-powers}
 \|H_NR_N-F_t(R_N)R_N\|
 \le\sup_{|x|\le e^{c/N}} r_N(x)|x^{n_N}-F_t(r_N(x))|
 \longrightarrow0.
\end{equation}
Polynomial approximation on $[0,M]$ gives $F_t(R_N)\to F_t(R)=e^{tL}$
strongly. Since $\sup_N\|H_N\|<\infty$ and $R_Nf\to Rf$,
we obtain $H_N Rf\to e^{tL}Rf$ for every $f$. The range of $R$ is
dense, proving \eqref{timerec:semigroup-strong}.
\end{proof}

\begin{proposition}
\label{gaussnew:single-semigroup}
Fix $k\ge2$ and $q>0$. For every sequence of nonnegative even
integers $n_N$ with $n_N/N\to t>0$,
\[
 J_{E,N}^{(k)}\left(S_{k,N}(q)^{n_N}\big|_{E^k}\right)
 (J_{E,N}^{(k)})^*
 \xrightarrow[N\to\infty]{\rm strong}Q^{(k),\log q}(t)
 \quad\text{on }\mathcal H_k.
\]
\end{proposition}
\begin{proof}
Write $D_N,A_N$ for $D_N^{\rm pot},A_N^{\rm pot}$ in
Section~\ref{multi:form-bs}. By \eqref{multi:pairwise-power-bound},
$\|A_N\|\le e^{z_k/N}$ for large $N$. Since $S_{k,N}(q)=D_N^{-1}A_ND_N$
and $\|D_N^{\pm1}-I\|=O(\beta_N^2)$, we have
\[
 \|D_N^{-1}BD_N-B\|\le C\beta_N^2\|B\|
\]
for every bounded $B$. Apply this with $B=(e^{z/N}I-A_N)^{-1}/N$,
which is uniformly bounded for fixed $z>z_k$. For $z$ sufficiently
large, \eqref{intro:assembled-limit} gives
\begin{equation}\label{calc:single-full-fourier}
 \frac1N J_N^{(k)}(e^{z/N}I-A_N)^{-1}(J_N^{(k)})^*
 \xrightarrow[N\to\infty]{\rm strong}(z-\mathscr L_{k,q})^{-1},
\end{equation}
where $\mathscr L_{k,q}$ is the generator in
Lemma~\ref{multires:identification}. Lemma~\ref{timerec:powers} now gives
\[
 H_N:=J_N^{(k)}A_N^{n_N}(J_N^{(k)})^*
 \xrightarrow[N\to\infty]{\rm strong}Q^{(k),\log q}(t).
\]

\emph{Restriction to the even lattice.}
Let $\iota_E$ extend functions on $E^k$ by zero to $\Lambda_k$.
Since $E^k$ has index two in $\Lambda_k$, the scaled cell volumes satisfy
\begin{equation}\label{timerec:cell-volume}
 v_{E,N}=(4/N)^k=2c_kd_N^{2k}=2v_{\Lambda,N}.
\end{equation}
We claim that
\begin{equation}\label{timerec:sampling-factor}
 C_N:=\sqrt2\,J_{E,N}^{(k)}\iota_E^*(J_N^{(k)})^*
 \xrightarrow[N\to\infty]{\rm strong} I.
\end{equation}
For $\widehat f\in C_c^\infty$, its support lies in $d_N^{-1}\Omega_k$
for large $N$. Fourier inversion in \eqref{intro:fourier-embedding}
gives $((J_N^{(k)})^*f)(\mathbf x)=\sqrt{v_{\Lambda,N}}f(d_N\mathbf x)$.
By \eqref{timerec:cell-volume}, $C_Nf$ is therefore constant on each
product cell with value $f$ at its center. These samples converge
in $L^2$ by rapid decay of $f$ and its derivatives. Density and
$\|C_N\|\le\sqrt2$ prove the claim.

Each step exchanges the two parity classes. Since $n_N$ is even,
$A_N^{n_N}$ commutes with $\iota_E\iota_E^*$. Thus
\begin{equation}\label{timerec:even-restriction}
 H_{E,N}:=J_{E,N}^{(k)}\iota_E^*A_N^{n_N}\iota_E(J_{E,N}^{(k)})^*,
 \qquad H_{E,N}C_N=C_NH_N.
\end{equation}
For each $f$, $C_NH_Nf\to Q^{(k),\log q}(t)f$, and
$\|H_{E,N}(f-C_Nf)\|\to0$ since $\|A_N^{n_N}\|\le e^{z_kn_N/N}$.
This proves the desired limit for $A_N$. The initial similarity estimate
with $B=A_N^{n_N}$ transfers it to $S_{k,N}(q)$.
\end{proof}

\paragraph{Continuity in the SHF parameter.}
\label{gaussnew:continuity-section}

\begin{lemma}\label{gaussnew:parameter-continuity}
For fixed $k\ge2$ and $t>0$, the map
$\eta\mapsto Q^{(k),\eta}(t)$ is continuous in operator norm.
\end{lemma}
\begin{proof}
Fix a compact interval $[\eta_-,\eta_+]$. By
\cite[Remark~1.8]{GQT2021}, the generators have a common upper spectral
bound $c$. Take $z_0>\max\{c,\exp(Ck^2+\eta_+)\}$ as in
Lemma~\ref{multires:identification}. Write $\mathcal L_\eta$ for
$\mathcal L(z_0)$ with $q=e^\eta$ and set
$B_\eta=\mathcal L_\eta-4\pi\mathcal C(z_0)$.
By Lemma~\ref{xres:free-cross}, $\|\mathcal C(z_0)\|$ is uniformly
bounded. Increasing $z_0$ if necessary gives
\[
 B_\eta\ge(\log z_0-\eta_+-4\pi\|\mathcal C(z_0)\|)I\ge I.
\]
On their common domain $B_\eta-B_{\eta'}=(\eta'-\eta)I$,
so $\|B_\eta^{-1}-B_{\eta'}^{-1}\|\le|\eta-\eta'|$.
Lemmas~\ref{multires:identification} and~\ref{multires:free-leg} now give
\[
 \|\mathcal R_{k,e^\eta}(z_0)-\mathcal R_{k,e^{\eta'}}(z_0)\|
 \le4\pi\|\mathcal E(z_0)\|^2|\eta-\eta'|.
\]
Take $F_t$ from the proof of Lemma~\ref{timerec:powers} with $z=z_0$.
Then $Q^{(k),\eta}(t)=F_t(\mathcal R_{k,e^\eta}(z_0))$.
Uniform polynomial approximation of $F_t$ on $[0,(z_0-c)^{-1}]$
therefore gives norm continuity.
\end{proof}

\subsection{Identification of the SHF limit}
\label{minbridge:proof}

\begin{proof}[Proof of Theorem~\ref{minbridge:main}]
To apply the uniqueness theorem of \cite{Tsai2026}, extend the
independent time layers to all integer times and set
$m_N(s)=2\lfloor Ns/2\rfloor$ for $s\in\R$. Any finite list of
times can be shifted into $[0,\infty)$ by adding an even integer
$2j$. Since $m_N(s+2j)=m_N(s)+2Nj$, this preserves the joint laws
of the kernels. Thus the hypotheses hold for all real $s<t$.
Fix a countable dense $G\subset\R$ containing the prescribed endpoints.

\emph{Tightness and independence.}
For nonnegative $g,h\in C_c(\R^2)$, the first-moment contraction gives
\begin{equation}\label{bridge:mean-bound}
 \E\mu_{N;s,t}(g\otimes h)
 =\langle g,Q_N^{(1)}(s,t)h\rangle\le\|g\|_2\|h\|_2.
\end{equation}
Choose nonnegative tensor cutoffs equal to one on increasing balls
in $\R^4$. By Markov's inequality we can bound all cutoff integrals
simultaneously with probability at least $1-\varepsilon$, assigning
summable error probabilities to the balls and intervals in $G$.
These bounds define a compact set in the product vague topology.

Write $(\mu_{s,t})_{s<t,\ s,t\in G}$ for a subsequential limit.
On each finite partition in $G$ the kernels on successive intervals
use disjoint time layers, so their joint law is a product.
This independence passes to the limit.

\emph{Moment identities.}
For $1\le k\le4$, put $X_{N,i}=\mu_{N;s,t}(g_i\otimes h_i)$ with
real $g_i,h_i\in C_c(\R^2)$. Choose $g_*,h_*\in C_c(\R^2)$ with
$g_*\ge |g_i|$ and $h_*\ge|h_i|$ for all $i$. By \eqref{bridge:assumption-b},
\begin{equation}\label{minbridge:ui}
 \sup_N\E\left|\prod_{i=1}^kX_{N,i}\right|^{5/k}
 \le\sup_N\E\mu_{N;s,t}(g_*\otimes h_*)^5<\infty.
\end{equation}
Hence these products are uniformly integrable. Vague convergence,
assumption~(i), and \eqref{minbridge:weak-input} imply
\begin{equation}\label{minbridge:compact-formula}
 \E\prod_{i=1}^k\mu_{s,t}(g_i\otimes h_i)
 =\left\langle\bigotimes_i g_i,
 Q^{(k),\eta}(t-s)\bigotimes_i h_i\right\rangle.
\end{equation}
In particular, the mean measure is $g_{t-s}(y-x)\,dx\,dy$.
For $k\le4$, tensor cutoffs in \eqref{minbridge:compact-formula}
give local finiteness of $\E[\mu_{s,t}^{\otimes k}]$.
Since tensor tests determine this measure, the identity verifies
the moment condition in \cite[Definition~1.2(d), see also (1.11)]{Tsai2026}.

\emph{Regularized composition.}
Choose a nonnegative symmetric $\rho\in C_c^\infty(\R^2)$ of integral one.
Set
$u_\ell(x)=\ell^2\rho(\ell x)$ and $U_\ell f=u_\ell*f$.
Then $\|U_\ell\|\le1$ and $U_\ell\to I$ strongly, as required by
\cite[Definition~1.1]{Tsai2026}. For positive measures define
\[
 (\nu_1\bullet_{u_\ell}\nu_2)(f)
 =\int\nu_1(dx,dv)u_\ell(v-w)\nu_2(dw,dy)f(x,y).
\]
Fix $s<t<u$ in $G$ and nonnegative $g,h\in C_c(\R^2)$. Write
\[
 A_N=\mu_{N;s,u}(g\otimes h),\qquad
 B_{N,\ell}=(\mu_{N;s,t}\bullet_{u_\ell}\mu_{N;t,u})(g\otimes h).
\]
Let $A,B_\ell$ denote the corresponding limiting integrals.
We first pass to the limit at fixed $\ell$. Independence and symmetry
of the mean kernels give
\begin{equation}\label{bridge:product-mean}
 \E B_{N,\ell}=\langle f_N,U_\ell h_N\rangle
 \le\|g\|_2\|h\|_2,
 \qquad f_N=Q_N^{(1)}(s,t)g,\quad h_N=Q_N^{(1)}(t,u)h.
\end{equation}
By (i) this converges to $\E B_\ell$, using independence of the
limiting increments. Applying the bound to countably many tensor
cutoffs gives almost sure local finiteness of the regularized products
for all triples in $G$ and all $\ell$.

Choose continuous compactly supported $0\le\chi_R\uparrow1$.
Insert $\chi_R(v)\chi_R(w)$ in the product to define $B_{N,\ell}^R$
and $B_\ell^R$. Replacing $f_N,h_N$ by $\chi_R f_N,\chi_R h_N$
in \eqref{bridge:product-mean} gives $\E B_{N,\ell}^R\to\E B_\ell^R$.
Hence, by monotone convergence,
\begin{equation}\label{bridge:uniform-tail}
 \lim_{R\to\infty}\lim_{N\to\infty}\E(B_{N,\ell}-B_{N,\ell}^R)
 =\lim_{R\to\infty}\E(B_\ell-B_\ell^R)=0.
\end{equation}
For fixed $R$, the truncated integrand is continuous with compact
support in all four positions. Approximation by finite tensor sums
on that support gives $(A_N,B_{N,\ell}^R)\Rightarrow(A,B_\ell^R)$
along the chosen subsequence. Removing the cutoffs by
\eqref{bridge:uniform-tail} yields
\begin{equation}\label{minbridge:fixed-product}
 (A_N,B_{N,\ell})\Rightarrow(A,B_\ell).
\end{equation}

\emph{The composition error.}
At time $t$, the two kernels in \eqref{bridge:cell-flow} share a
single position. In $B_{N,\ell}$, convolution by $u_\ell$ links the
positions $v$ and $w$. Viewing each kernel as an integral operator gives
\[
 A_N-B_{N,\ell}
 =\langle g,K_{N;s,t}(I-U_\ell)K_{N;t,u}h\rangle .
\]
All intermediate functions have compact support for fixed $N,\ell$
since the walk takes finitely many steps and $u_\ell$ has compact support.

Put $F=g^{\otimes2}$, $H=h^{\otimes2}$,
$Q_{N,a}=Q_N^{(2)}(s,t)$ and $Q_{N,b}=Q_N^{(2)}(t,u)$.
Taking the tensor square and averaging over the two independent
time intervals gives
\begin{equation}\label{minbridge:error}
 \E|A_N-B_{N,\ell}|^2
 =\langle F,Q_{N,a}M_\ell Q_{N,b}H\rangle,
 \qquad M_\ell=(I-U_\ell)\otimes(I-U_\ell).
\end{equation}

For fixed $\ell$, (i) and uniform boundedness give strong convergence
of the product. Since $M_\ell\to0$ strongly and $\|M_\ell\|\le4$,
\begin{equation}\label{minbridge:double-limit}
 \lim_{\ell\to\infty}\lim_{N\to\infty}
 \E|A_N-B_{N,\ell}|^2
 =\lim_{\ell\to\infty}
 \langle F,Q^{(2),\eta}(t-s)M_\ell Q^{(2),\eta}(u-t)H\rangle=0.
\end{equation}
By \eqref{minbridge:fixed-product} and Portmanteau,
\[
 \E|A-B_\ell|^2
 \le\liminf_{N\to\infty}\E|A_N-B_{N,\ell}|^2
 \xrightarrow{\ell\to\infty}0.
\]
Choose nonnegative $C_c$ tensor tests $(f_j)_{j\ge1}$ whose span is
uniformly dense on each compact rectangle, with supports in a fixed
enlargement. Include cutoffs equal to one on increasing rectangles
to control local masses. Then
\[
 d(\mu,\nu)=\sum_{j\ge1}2^{-j}\min\{1,|\mu(f_j)-\nu(f_j)|\}
\]
metrizes vague convergence. The preceding $L^2$ limit for each $f_j$
and dominated convergence give convergence to zero in mean for this
distance. Hence
\begin{equation}\label{sub:ck}
 \mu_{s,t}\bullet_{u_\ell}\mu_{t,u}
 \xrightarrow{\ell\to\infty}\mu_{s,u}
 \qquad\text{vaguely in probability}.
\end{equation}

\emph{Identification and endpoint conventions.}
The limit satisfies \cite[Definition~1.2(b)--(d)]{Tsai2026}.
By \cite[Theorem~1.9]{Tsai2026}, its finite-dimensional laws on $G$
agree with those of $\mathrm{SHF}(\eta)$, including on overlapping
intervals. Thus all subsequential limits agree. At equal times
the cell projection converges vaguely to $dx\,\delta_x(dy)$.
This is also $\mathscr Z^\eta_{s,s}$ by the initial condition and
the convergence in \cite[(1.8) and Proposition~1.5]{Tsai2026}.

For $\sigma\in\{+,-\}$ and $f\in C_c(\R^4)$, cell averaging gives
\[
 \widehat\mu^\sigma_{N;s,t}(f)-\mu^\sigma_{N;s,t}(f)
 =\frac4N\sum_{v,w\in E}
 Z^{\beta_N,\sigma}_{m_N(s),m_N(t)}(v,w)
 \bigl(f(d_Nv,d_Nw)-\langle f\rangle_{v,w}\bigr),
\]
where $\langle f\rangle_{v,w}$ is the average over the cell pair.
The relevant cells lie in a fixed enlarged compact rectangle, whose
expected mass is bounded by \eqref{bridge:mean-bound}. Their diameters
are $O(N^{-1/2})$, so, writing $\omega_f$ for the modulus of continuity,
\begin{equation}\label{bridge:atomic-error}
 \E|\widehat\mu^\sigma_{N;s,t}(f)-\mu^\sigma_{N;s,t}(f)|
 \le C_f\omega_f(CN^{-1/2})\xrightarrow{N\to\infty}0.
\end{equation}
The bound is uniform in $\beta_N$ since both conventions give
the same free mean. It also holds at equal times by direct cell integration.

For $m<n$, the endpoint conventions after \eqref{eq:target-Zin} satisfy
\[
 Z_{m,n}^{\beta_N,+}(v,w)
 =Z_{m,n}^{\beta_N,-}(v,w)e^{\beta_N\omega(n,w)-\beta_N^2/2}.
\]
The last layer is independent of $Z_{m,n}^{\beta_N,-}(v,w)$, which
has mean $p_{n-m}(w-v)$. By Cauchy--Schwarz the expected absolute
difference of the kernels is at most
$p_{n-m}(w-v)\sqrt{e^{\beta_N^2}-1}$. Bounding $|f|$ by a compactly
supported nonnegative tensor and integrating gives
\begin{equation}\label{bridge:endpoint-error}
 \E|\mu_{N;s,t}^+(f)-\mu_{N;s,t}^-(f)|
 \le C_f\sqrt{e^{\beta_N^2}-1}\xrightarrow{N\to\infty}0,
\end{equation}
since $\beta_N\to0$. The same bound holds for atomic measures.
For $s<t$ the rounded interval is nonempty for large $N$, and at
equal times the two conventions coincide. Applying these bounds to a
countable determining class on each of the finitely many intervals
gives the claimed joint convergence.
\end{proof}

\subsection{Proofs of the critical kernel and moment limits}
\label{intro:proof-moments}

\begin{proof}[Proof of Theorems~\ref{overview:partial-main} and \ref{conj:main}]
Theorem~\ref{spec:main} gives \eqref{overview:temperature-asymptotics}.
To prove \eqref{overview:moment-convergence}, fix $s<t$ and set
$m=m_N(t)-m_N(s)$. By \eqref{intro:diffusive-scaling}, $m$ is even
and $m/N\to t-s$.
For $k=1$, this is the free heat-kernel limit in
Lemma~\ref{bridge:exact-flow-lemma}.
For $k=2$, Proposition~\ref{gaussnew:single-semigroup} applies directly
since $S_{2,N}(q)=T_{2,N}$.

For $k\ge3$, let $\widetilde Q_N(r)$ denote the operator in
\eqref{intro:moment-kernel-transfer} with $T_{k,N}^m$ replaced by
$S_{k,N}(r)^m$. Proposition~\ref{gaussnew:single-semigroup} gives
\[
 \widetilde Q_N(r)\longrightarrow Q^{(k),\log r}(t-s)
 \quad\text{strongly on }\mathcal H_k
 \quad\text{for each fixed }r>0.
\]
For fixed $\varepsilon>0$ and all sufficiently large $N$,
the entrywise comparison \eqref{intro:moment-comparison} gives
\[
 \big|(Q_N^{(k)}(s,t)-\widetilde Q_N(q))F\big|
 \le \big(\widetilde Q_N(qe^\varepsilon)-\widetilde Q_N(q)\big)|F|,
 \qquad F\in\mathcal H_k.
\]
Taking $L^2$ norms and using the strong limits at $q$ and $qe^\varepsilon$ gives
\[
 \begin{aligned}
 &\limsup_{N\to\infty}
 \big\|(Q_N^{(k)}(s,t)-Q^{(k),\log q}(t-s))F\big\|_2\\
 &\qquad\le
 \big\|(Q^{(k),\log q+\varepsilon}(t-s)
          -Q^{(k),\log q}(t-s))|F|\big\|_2.
 \end{aligned}
\]
The right-hand side tends to zero as $\varepsilon\downarrow0$
by Lemma~\ref{gaussnew:parameter-continuity}. Combining the three
cases gives
\begin{equation}\label{intro:strong-moment-limit}
 Q_N^{(k)}(s,t)\longrightarrow Q^{(k),\log q}(t-s)
 \quad\text{strongly on }\mathcal H_k,
 \qquad k\ge1.
\end{equation}
The uniform operator bounds \eqref{overview:uniform-operator-bounds} follow from
Theorem~\ref{multi:all-moment-bound}. This completes the proof
of Theorem~\ref{overview:partial-main}.

Testing \eqref{intro:strong-moment-limit} against tensor products
and using \eqref{intro:moment-operator} gives, for $k\ge1$ and
$f_i,g_i\in C_c(\R^2)$,
\begin{equation}\label{intro:tested-moment}
 \E\!\left[\prod_{i=1}^k\mu_{N;s,t}(f_i\otimes g_i)\right]
 \longrightarrow
 \E\!\left[\prod_{i=1}^k\mathscr Z^{\log q}_{s,t}(f_i\otimes g_i)\right].
\end{equation}
We apply Theorem~\ref{minbridge:main} with $\eta=\log q$ and
$\beta_N=\beta_N(q)\to0$ by \eqref{spec:beta-leading}.
Conditions (i) and (iii) follow from \eqref{intro:strong-moment-limit}
at orders one through four. Condition (ii) follows from
\eqref{multi:fifth-moment}.
Since $\widehat\mu^\sigma_{N;s,t}=\mathcal Z^{q,\sigma}_{N;s,t}$,
the joint convergence for both endpoint conventions proves
Theorem~\ref{conj:main}.
\end{proof}

\paragraph{Bounded continuous initial data.}
\label{sub:initial-section}
It remains to remove the cutoff on the initial position.

\begin{proposition}\label{sub:bounded-initial}
Fix $q>0$ and use $\beta_N(q)$ from \eqref{eq:tuning}.
Let $F=X_0\otimes f$ with $X_0\in C_b(\R^2)$ and $f\in C_c(\R^2)$.
For $0\le s\le t<\infty$ and $\sigma\in\{+,-\}$,
\[
  \bigl(\widehat\mu^\sigma_{N;s,t}(F),\mu^\sigma_{N;s,t}(F)\bigr)
  \Rightarrow
  \bigl(\mathscr Z^{\log q}_{s,t}(F),\mathscr Z^{\log q}_{s,t}(F)\bigr).
\]
All integrals are almost surely absolutely convergent. Convergence holds
jointly for both signs and any finite collection of intervals and tests.
\end{proposition}
\begin{proof}
For the cell kernels, symmetry and preservation of constants by
the mean kernel give
\begin{equation}\label{sub:initial-first}
 \E\mu_{N;s,t}(|X_0|\otimes|f|)
 \le\|X_0\|_\infty\|f\|_{L^1(\R^2)}.
\end{equation}
The heat-kernel mean gives the same bound for the limit.
For atomic kernels, replace the last norm by
$(4/N)\sum_{w\in E}|f(d_Nw)|$, which is uniformly bounded.
This proves absolute integrability in each case.

Take $0\le\chi_R\le1$ in $C_c(\R^2)$ equal to one on $B_R$.
By symmetry we can start the free walk at the terminal cell meeting
$\supp f$. To reach a cell meeting $B_R^c$ the scaled walk must
move at least $R/2$ for large $R$, since cell diameters are $O(N^{-1/2})$.
Its mean squared displacement is $2(m_N(t)-m_N(s))/N\le2(t-s)+4$.
Markov's inequality gives
\begin{equation}\label{sub:initial-tail}
 \sup_N\E\mu_{N;s,t}
       (|X_0|(1-\chi_R)\otimes|f|)
 \le C\|X_0\|_\infty R^{-2}.
\end{equation}
The same argument applies to the atomic kernels and to Brownian
motion. For fixed $R$, Theorem~\ref{conj:main} and
\eqref{bridge:atomic-error} give joint convergence on
$(X_0\chi_R)\otimes f$ for the atomic and cell measures with both signs.
Summing \eqref{sub:initial-tail} over finitely many intervals and tests
removes the cutoffs in $L^1$, uniformly in $N$.
\end{proof}

\section{The full window and its dependence on the covariance}
\label{sec:stability}

\subsection{Moving the inverse temperature across the window}\label{sec:window-motion}

\begin{proof}[Proof of Theorem~\ref{thm:trichotomy}]
Fix $s<t$ and $F=f\otimes g$ with $f,g\in C_c(\R^2)$ nonnegative.
Let $X_N^\sigma(b)$ denote $\mu^\sigma_{N;s,t}(F)$ at inverse
temperature $b$. Its mean is independent of $b$ and $\sigma$.

\emph{Gaussian coupling.}
For $0\le b\le B$ with $B>0$, take an independent copy $\omega'$
of $\omega$ and set $\omega_B=(b/B)\omega+\sqrt{1-b^2/B^2}\,\omega'$.
Then $\omega_B$ has the law of $\omega$. Use the same pair of fields
for all intervals and tests. Averaging each normalized path weight
over the independent time layers of $\omega'$ replaces $B$ by $b$.
Thus
\[
 \E\!\left[X_N^\sigma(B;\omega_B)\mid\omega\right]
 =X_N^\sigma(b;\omega).
\]
By orthogonality of conditional expectation,
\begin{equation}\label{eq:coupled-variance}
 \E\!\left[|X_N^\sigma(B;\omega_B)-X_N^\sigma(b;\omega)|^2\right]
 =\Var X_N^\sigma(B)-\Var X_N^\sigma(b).
\end{equation}
In particular, the variance is nondecreasing in the inverse
temperature. For $\Psi(x)=1-e^{-x}$, conditional Jensen's inequality
shows that $\E\Psi(X_N^\sigma(b))$ is nonincreasing in $b$.

Write $b_N(r)=\beta_{h,N}(e^r)$ for $r\in\R$. By
\eqref{spec:beta-window}, the coordinate \eqref{eq:window-coordinate}
of $b_N(r)$ tends to $r$. At this inverse temperature, applying
Theorem~\ref{conj:main} with each interval listed twice, once for each
sign, and using \eqref{bridge:atomic-error} gives joint convergence
of all four measures to the same $\mathscr Z^r$.
By \eqref{intro:tested-moment} at orders one and two,
\[
 V_N(b_N(r))\longrightarrow V(r),\qquad
 V_N(b)=\Var X_N^+(b),\qquad V(r)=\Var\!\left(\mathscr Z^r_{s,t}(F)\right).
\]
The function $V$ is continuous by
Lemma~\ref{gaussnew:parameter-continuity} at $k=2$ and the mean
formula \eqref{heat-kernel}.

\emph{Inside the window.}
Suppose $\tau_N\to\eta\in\R$. For each $\varepsilon>0$,
$\beta_N$ and $b_N(\eta)$ eventually lie between
$b_N(\eta-\varepsilon)$ and $b_N(\eta+\varepsilon)$.
Apply the coupling with $b=\min\{\beta_N,b_N(\eta)\}$ and
$B=\max\{\beta_N,b_N(\eta)\}$. Under this coupling,
\eqref{eq:coupled-variance} and monotonicity give
\[
 \limsup_{N\to\infty}
 \E\!\left[|X_N^+(\beta_N)-X_N^+(b_N(\eta))|^2\right]
 \le V(\eta+\varepsilon)-V(\eta-\varepsilon).
\]
Letting $\varepsilon\downarrow0$ and using continuity of $V$ gives
convergence of the difference to zero in $L^2$.
Both inverse temperatures tend to zero by \eqref{eq:window-coordinate} and
\eqref{spec:beta-leading}, so \eqref{bridge:atomic-error} and
\eqref{bridge:endpoint-error} give convergence of the difference to
zero in $L^1$ for all four measures.

\emph{Below the window.}
If $\tau_N\to-\infty$, then for each fixed $M>0$ we eventually have
$\beta_N\le b_N(-M)$. Hence
\[
 \limsup_{N\to\infty}V_N(\beta_N)\le V(-M).
\]
Write $T=t-s$ and $\mathsf H_u f=g_u*f$. In the moment expansion
of \cite[(2.5a), (2.5c) and (2.11)--(2.13)]{Tsai2026}, consecutive
pairs must be distinct. For two particles there is only one pair,
so subtracting the square of the mean leaves a single interaction term,
\[
 V(-M)=4\pi\!\int_{\substack{u,v>0\\u+v<T}}\!
 j_{-M}(v)\,
 \big\langle (\mathsf H_u f)^2,\,
 \mathsf H_{v/2}\big[(\mathsf H_{T-u-v}g)^2\big]\big\rangle\,du\,dv .
\]
By Cauchy--Schwarz and contractivity of the heat semigroup on $L^2$ and $L^4$,
\[
 V(-M)\le 4\pi T\|f\|_4^2\|g\|_4^2\int_0^T j_{-M}(v)\,dv
 \le \frac{4\pi T e^T}{M}\|f\|_4^2\|g\|_4^2,
\]
where the last inequality uses $\one_{[0,T]}(v)\le e^{T-v}$ and the
Laplace transform following \eqref{intro:jeta} with $z=1$.
Thus $V(-M)\to0$ as $M\to\infty$. The mean tends to $P_{s,t}(F)$, so
$X_N^+(\beta_N)\to P_{s,t}(F)$ in $L^2$. The same holds for
$X_N^-(\beta_N)$ by conditioning out the last time layer.

\emph{Above the window.}
If $\tau_N\to+\infty$, then $\beta_N\ge b_N(M)$ eventually for
each fixed $M>0$. We apply the comparison for $\Psi$ separately
to each sign, since $\beta_N$ need not tend to zero.
Since $\Psi$ is bounded and continuous on $[0,\infty)$,
\[
 \limsup_{N\to\infty}\E\Psi(X_N^\sigma(\beta_N))
 \le \E\Psi\!\left(\mathscr Z^M_{s,t}(F)\right).
\]
For this fixed interval, \cite[Corollary~1.4]{CT2025} gives
$\mathscr Z^M_{s,t}\Rightarrow 0$ in the vague topology as $M\to\infty$.
Hence the right-hand side tends to zero. Since
$\Psi(x)\ge\Psi(\varepsilon)\one_{\{x\ge\varepsilon\}}$ for
$x\ge0$ and $\varepsilon>0$, we obtain $X_N^\sigma(\beta_N)\to0$
in probability.

In both outer regimes \eqref{bridge:atomic-error} applies uniformly
in $\beta_N$. The countable tensor family used to prove \eqref{sub:ck}
determines vague convergence.

The estimates hold simultaneously for finitely many intervals and tests.
Inside the window, Slutsky's theorem gives the same joint limit as
at $b_N(\eta)$. In both outer regimes convergence holds in probability.
\end{proof}

\subsection{Perturbing the spatial covariance}
\label{auditnew:spectral-stability-section}

Let $h,h'$ be potentials on $E$ satisfying \eqref{spec:h} with the
same exponent $a>-1$. We use $\Delta$ and, for summable $\Delta$,
$D$ as in Section~\ref{sec:covariance-comparison}. For $g\in\{h,h'\}$,
let $\beta_{g,N}(q)$ solve \eqref{spec:tuning} for $g$ and set
\[
 H_{\lambda,g}=M_{\sqrt g}R_\lambda M_{\sqrt g},
 \qquad b_g(\lambda)=\|H_{\lambda,g}\|.
\]
For each fixed $q>0$, applying \eqref{spec:nonlinear-root} to both
potentials gives
\begin{equation}\label{covnew:roots}
 \frac{\beta_{h',N}(q)^2}{\beta_{h,N}(q)^2}
 =\frac{b_h(q/N)}{b_{h'}(q/N)}
  \bigl(1+O((\log N)^{-a-2})\bigr).
\end{equation}
We first compare the two eigenvalues at $\lambda=1/N$,
allowing real $N\ge2$ as in Section~\ref{spec:section}. Write
\[
 R=R_{1/N},\qquad b_g=b_g(1/N),\qquad
 u_r=\frac{2\log(|r|\vee1)}{\log N},\qquad t_r=1+\log(1+|r|).
\]
Extend $\phi$ from \eqref{spec:phi} by zero on $(1,\infty)$ to
obtain $\Phi$, and set $I=\int_0^1u^a\phi(u)^2\,du$.
Let $e_g$ be the nonnegative unit principal eigenvector of $H_{1/N,g}$.
To make the dependence on $g$ linear, set $C_g=R^{1/2}M_{\sqrt g}$
and reverse the order of the factors,
\[
 H_{1/N,g}=C_g^*C_g,\qquad
 A_g=C_gC_g^*=R^{1/2}M_gR^{1/2}.
\]
Thus $v_g=b_g^{-1/2}C_ge_g$ is a unit principal eigenvector of $A_g$.
Put $w_g=R^{1/2}v_g=b_g^{-1/2}RM_{\sqrt g}e_g$.
Testing $A_{h'}$ at $v_h$ and $A_h$ at $v_{h'}$ yields
\begin{equation}\label{covnew:rayleigh}
 \sum_{r\in E}\Delta(r)|w_h(r)|^2
 \le b_{h'}-b_h
 \le\sum_{r\in E}\Delta(r)|w_{h'}(r)|^2.
\end{equation}
Both sums converge absolutely for bounded $\Delta$, since
$w_g\in\ell^2(E)$ for each $N$.

\begin{lemma}\label{covnew:profile}
For every $g$ satisfying \eqref{spec:h}, as $N\to\infty$,
\begin{equation}\label{covnew:uniform}
 \sup_{r\in E}\left|
 \frac{w_g(r)}{\sqrt{\log N}}-\frac{\Phi(u_r)}{\sqrt{\pi\kappa_a I}}
 \right|\longrightarrow0.
\end{equation}
In particular,
\begin{equation}\label{auditnew:fixed-coordinate}
 \frac{w_g(r)}{\sqrt{\log N}}\longrightarrow
 \frac1{\sqrt{\pi\kappa_a I}}\qquad (r\in E\text{ fixed}).
\end{equation}
For all sufficiently large $N$ and all $r\in E$,
\begin{equation}\label{covnew:increments}
 |w_g(r)|^2\le C\log N,\qquad
 \big||w_g(r)|^2-|w_g(0)|^2\big|\le C\min\{\log N,t_r\}.
\end{equation}
\end{lemma}

\begin{proof}
On the ball $\mathcal D_N$ in \eqref{spec:radial-measures} and
its complement, \eqref{spec:measure-limit} and \eqref{spec:h} give
\[
 \sum_{y\in\mathcal D_N}g(y)=O((\log N)^{a+1}),\qquad
 \sup_{y\notin\mathcal D_N}g(y)=O\bigl(N^{-1}(\log N)^a\bigr).
\]
Also $\sum_y R(y)^2=\sum_{n\ge2}(n-1)e^{-n/N}p_{2n}(0)=O(N)$
by \eqref{spec:lclt}. Thus \eqref{spec:green-log} gives
\begin{equation}\label{covnew:row}
 \sup_{r\in E}\sum_{y\in E}g(y)R(r-y)^2
 \le C(\log N)^2\sum_{y\in\mathcal D_N}g(y)
     +\frac{C(\log N)^a}{N}\sum_yR(y)^2
 =O((\log N)^{a+3}).
\end{equation}
Since $b_g=\frac{(\log N)^{a+2}}{2^{a+1}\kappa_a}(1+o(1))$ by \eqref{spec:b-leading},
Proposition~\ref{spec:eigenpairs} and Cauchy--Schwarz allow us to
replace $e_g$ in $w_g/\sqrt{\log N}$ by
\[
 e_g^\circ(y)=
 \frac{\sqrt{g(y)}\Phi(u_y)}
      {\big(\sum_{x\in\mathcal D_N}g(x)\phi(u_x)^2\big)^{1/2}}
\]
with an $o(1)$ error uniform in $r$.

As in the proof of Proposition~\ref{spec:eigenpairs}, let
\[
 \nu_N=\frac{2^{a+1}}{\pi(\log N)^{a+1}}
 \sum_{y\in\mathcal D_N}g(y)\delta_{u_y}.
\]
By \eqref{spec:measure-limit}, $\nu_N$ converges weakly to $u^a\,du$
on $[0,1]$. For fixed $\varepsilon>0$, if $|u_r-u_y|>\varepsilon$
and $y\in\mathcal D_N$, the smaller of $|r|\vee1$ and $|y|\vee1$
is at most $N^{-\varepsilon/2}$ times the larger.
Hence \eqref{spec:green-log} gives, uniformly on this set,
\[
 \frac{\pi R(r-y)}{\log N}=(1-\max\{u_r,u_y\})_++O(1/\log N).
\]
On $|u_r-u_y|\le\varepsilon$ both kernels are uniformly bounded.
Since the limit of $\nu_N$ has no atoms, the mass of these intervals
vanishes uniformly in $r$ as $N\to\infty$ and then $\varepsilon\downarrow0$.

The functions $v\mapsto(1-\max\{u,v\})_+\phi(v)$, $u\ge0$, form a
compact family in $C([0,1])$. Thus weak convergence gives
\[
 \sup_{r\in E}\left|
 \frac{2^{a+1}}{(\log N)^{a+2}}
 \sum_{y\in\mathcal D_N}R(r-y)g(y)\phi(u_y)
 -\frac{\Phi(u_r)}{\kappa_a}\right|\longrightarrow0,
\]
where we used \eqref{spec:limit-operator} and \eqref{spec:phi}.
Combining this with $\int\phi^2\,d\nu_N\to I$ and the asymptotic
for $b_g$ proves \eqref{covnew:uniform}.

For the first bound in \eqref{covnew:increments}, use
$|w_g(r)|^2\le\|R^{1/2}\delta_r\|_2^2=R(0)\le C\log N$.
By the triangle inequality, the ratio
$(1+|r-y|^2)/(1+|y|^2)$ and its reciprocal are bounded by
$2(1+|r|^2)$. Consequently \eqref{spec:green-log} implies
$|R(r-y)-R(-y)|\le Ct_r$. Splitting the sum as in \eqref{covnew:row},
we obtain
\[
 \begin{aligned}
 |w_g(r)-w_g(0)|^2
 &\le b_g^{-1}\sum_y g(y)|R(r-y)-R(-y)|^2\\
 &\le \frac{C}{b_g}\bigl(t_r^2(\log N)^{a+1}+(\log N)^a\bigr)
 \le \frac{Ct_r^2}{\log N}.
 \end{aligned}
\]
Multiplication by the bound on $|w_g(r)|+|w_g(0)|$ gives the
second assertion of \eqref{covnew:increments}.
\end{proof}

\begin{proposition}\label{auditnew:finite-center}
Let $h,h'$ satisfy \eqref{spec:h} on $E$ with the same exponent $a>-1$.
Suppose $\Delta=h'-h\in\ell^1(E)$ and write $D=\sum_{r\in E}\Delta(r)$.
As $\lambda\downarrow0$,
\[
 b_{h'}(\lambda)-b_h(\lambda)
 =\frac{D}{\pi\kappa_a I}\log(1/\lambda)+o(\log(1/\lambda)).
\]
For every fixed $q>0$,
\begin{equation}\label{auditnew:finite-beta}
 \frac{\beta_{h',N}(q)^2}{\beta_{h,N}(q)^2}
 =1-\frac{2^{a+1}D}{\pi I}(\log N)^{-a-1}
       +o((\log N)^{-a-1}).
\end{equation}
If $-1<a<0$, $D=0$ and
the weighted summability condition \eqref{covnew:logmoment} holds,
then the ratio in \eqref{auditnew:finite-beta} is $1+o(1/\log N)$.
\end{proposition}
\begin{proof}
Divide \eqref{covnew:rayleigh} by $\log N$. By
\eqref{auditnew:fixed-coordinate} and \eqref{covnew:increments},
dominated convergence gives the first assertion with $\lambda=1/N$.
Since $N$ is real, this covers all $\lambda\downarrow0$.
Replacing $N$ by $N/q$ and using \eqref{covnew:roots} and
\eqref{spec:b-leading} gives \eqref{auditnew:finite-beta}.
If $D=0$, replace $|w_g(r)|^2$ in each sum in
\eqref{covnew:rayleigh} by $|w_g(r)|^2-|w_g(0)|^2$.
For $-1<a<0$,
\[
 \frac{\min\{\log N,t_r\}}{(\log N)^{a+1}}\le t_r^{-a},
 \qquad
 \frac{\min\{\log N,t_r\}}{(\log N)^{a+1}}\longrightarrow0
 \quad (r\text{ fixed}).
\]
By \eqref{covnew:increments} and \eqref{covnew:logmoment},
dominated convergence now yields $b_{h'}-b_h=o((\log N)^{a+1})$.
The last assertion follows from \eqref{covnew:roots}.
\end{proof}

\begin{proof}[Proof of Theorem~\ref{auditroot:common-temperature}]
Return to the admissible covariances $h,h'$ and use the coordinates
$\tau_N^g$ of Remark~\ref{rem:window-displacement}.
By \eqref{spec:beta-window}, $\tau_N^h\to\log q$.
In the identity for $\tau_N^{h'}-\tau_N^h$ in that remark, the
first factor tends to one by \eqref{spec:beta-leading}.
Substituting $q=1$ in \eqref{auditnew:finite-beta} gives
\[
 \tau_N^{h'}-\tau_N^h
 =\left(\frac{2^{a+1}D}{\pi(a+2)I}+o(1)\right)(\log N)^{-a}.
\]
For $a=0$, $\phi(u)=\cos(\pi u/2)$ and $I=1/2$, so the shift tends
to $2D/\pi$. For $-1<a<0$ and $D=0$, the last assertion of
Proposition~\ref{auditnew:finite-center} gives
$\tau_N^{h'}-\tau_N^h\to0$ under \eqref{covnew:logmoment}.
Applying Theorem~\ref{thm:trichotomy} to each covariance separately
now gives all the stated limits.
\end{proof}

\subsection{Constructing a zero-mass perturbation}\label{sec:tail-motion}

\begin{proof}[Proof of Theorem~\ref{thm:tail-shift}]
Fix $-1<a<0$. We vary the weights of a Gaussian mixture at large
scales to prescribe the shift. Two fixed kernels will enforce
$h'(0)=1$ and $D=0$.

\emph{The reference covariance.}
For $x\in\Z^2$ and $v\ge1$, put
\[
 K_v(x)=e^{-v}\exp(-e^{-v}|x|^2),\qquad
 B(x)=2^{-a}\int_{v_0}^\infty v^a K_v(x)\,dv ,
\]
where $v_0>1$ is large enough that $B(0)<1$.
With $G_j(x)=e^{-j|x|^2}$ for $j=1,2$, set
\[
 m=\frac{1-B(0)}2,\qquad h=B+m(G_1+G_2).
\]
Then $h$ is nonnegative and positive definite, with $h(0)=1$.
Writing $s=|x|$ and substituting $z=s^2e^{-v}$ gives, as $s\to\infty$,
\[
 B(x)=\frac{2^{-a}}{s^2}\int_0^{s^2e^{-v_0}}
 e^{-z}(2\log s-\log z)^a\,dz
 =\frac{(\log s)^a}{s^2}\bigl(1+o(1)\bigr).
\]
Indeed, on $z\le s$ the ratio $(1-\log z/(2\log s))^a$
is bounded and tends to one for each fixed $z>0$. The integral
over $z>s$ is at most $v_0^a e^{-s}$. Thus $h$ is admissible.
The limit for $h$ follows from \eqref{spec:beta-window} and
Theorem~\ref{thm:trichotomy}. For $\delta=0$ take $h'=h$.

\emph{The perturbation.}
Fix $\delta\ne0$ and $\varepsilon>0$. At $v=u\log N$ for fixed $u>0$,
the relative change $a\delta/v$ has order $1/\log N$, the relative
width of the critical window. For $T>\max\{v_0,|a\delta|\}$, put
\[
 F_T(x)=2^{-a}a\delta\int_T^\infty v^{a-1}K_v(x)\,dv .
\]
The new weight is positive since $1+a\delta/v>0$ for $v\ge T$.
Since this factor tends to one and every bounded
interval of $v$ contributes an exponentially small term as
$|x|\to\infty$, we have $F_T(x)=o(B(x))$.

For $p\ge0$, the change of scale $y=e^{-v/2}r$ gives
\begin{equation}\label{eq:mixture-bound}
 \sum_{r\in E}K_v(r)t_r^p\le C_p v^p,\qquad v\ge1.
\end{equation}
Indeed, $t_r=1+\log(1+|r|)\le 1+v/2+|y|$, and the Gaussian
Riemann sums for $(1+|y|)^p e^{-|y|^2}$ are uniformly bounded.
Hence for every $0\le p<-a$,
\[
 \sum_{r\in E}|F_T(r)|t_r^p
 \le C_{p,\delta}\int_T^\infty v^{a-1+p}\,dv
 \longrightarrow0\qquad(T\to\infty).
\]
Write $M_j=\sum_{r\in E}G_j(r)$ and choose $c_1,c_2$ so that
\[
 c_1+c_2=-F_T(0),\qquad M_1c_1+M_2c_2=-\sum_{r\in E}F_T(r).
\]
Since $M_1>M_2$, the bound at $p=0$ gives $c_1,c_2\to0$.
Choose $T$ large enough that $m+c_j>0$ for $j=1,2$ and
$\|F_T\|_{\ell^1(E)}+M_1|c_1|+M_2|c_2|<\varepsilon$.
Then
\[
 h'=B+F_T+(m+c_1)G_1+(m+c_2)G_2
\]
is admissible, and $\Delta$ has zero mass and satisfies all the
required summability bounds.

\emph{The shift.}
Fix this $h'$. Since $D=0$, we may replace $|w_g(r)|^2$ in
\eqref{covnew:rayleigh} by $W_g(r)=|w_g(r)|^2-|w_g(0)|^2$
for $g=h,h'$.
By \eqref{covnew:increments}, the two terms $c_jG_j$ contribute
only $O(1)$ to each sum. Substituting $v=u\log N$ in $F_T$ gives
\[
 \frac{\sum_{r\in E}\Delta(r)W_g(r)}{(\log N)^{a+1}}
 =\frac{a\delta}{2^a}\int_{T/\log N}^\infty u^{a-1}H_{g,N}(u)\,du+o(1),
\]
where, by \eqref{covnew:increments} and \eqref{eq:mixture-bound} at $p=0,1$,
\[
 H_{g,N}(u)=\sum_{r\in E}K_{u\log N}(r)\frac{W_g(r)}{\log N},
 \qquad |H_{g,N}(u)|\le C\min\{1,u\}\quad (u\ge T/\log N).
\]
For fixed $u>0$, write $y=N^{-u/2}r$. On each compact annulus
away from zero, $u_r=u+2\log|y|/\log N$ for large $N$. Thus
\eqref{covnew:uniform} gives uniform convergence there of
$W_g(r)/\log N$ to $(\Phi(u)^2-1)/(\pi\kappa_a I)$.
The bound $|W_g(r)|\le C\log N$ and the Gaussian weight allow us to
let the inner radius decrease to zero and the outer radius increase
to infinity. Since $E$ has density $1/2$, the Riemann sums give
\[
 H_{g,N}(u)\longrightarrow
 \frac{\Phi(u)^2-1}{\pi\kappa_a I}\,
 \frac12\int_{\R^2}e^{-|y|^2}\,dy
 =\frac{\Phi(u)^2-1}{2\kappa_a I}.
\]
As $u^{a-1}\min\{1,u\}$ is integrable, dominated convergence in
both Rayleigh bounds yields
\[
 \frac{b_{h'}-b_h}{(\log N)^{a+1}}\longrightarrow
 \frac{a\delta}{2^{a+1}\kappa_a I}
 \int_0^\infty u^{a-1}\bigl(\Phi(u)^2-1\bigr)\,du .
\]
The boundary terms in integration by parts vanish since
$\phi(u)-1=O(u^{a+2})$ at zero by \eqref{spec:ODE} and
$u^a\to0$ at infinity. By \eqref{spec:ODE} and \eqref{spec:pohozaev},
\[
 a\int_0^\infty u^{a-1}\bigl(\Phi(u)^2-1\bigr)\,du
 =-2\int_0^1u^a\phi(u)\phi'(u)\,du
 =\frac{\phi'(1)^2}{\kappa_a}=(a+2)I .
\]
By \eqref{spec:b-leading} and \eqref{covnew:roots} at $q=1$,
we obtain
\[
 1-\frac{\beta_{h',N}(1)^2}{\beta_{h,N}(1)^2}
 =\frac{b_{h'}-b_h}{b_{h'}}+o(1/\log N)
 =\frac{(a+2)\delta}{\log N}+o(1/\log N).
\]
At the common inverse temperature $\beta_{h,N}(q)$,
Remark~\ref{rem:window-displacement} now gives
$\tau_N^{h'}-\tau_N^h\to\delta$. Since $\tau_N^h\to\log q$,
Theorem~\ref{thm:trichotomy} gives the claimed joint limit for $h'$.
\end{proof}

\bibliographystyle{alpha}
\bibliography{references}
\end{document}